\documentclass[a4paper,10pt]{article}
\usepackage{latexsym,bm}
\usepackage{amssymb,amsmath,amsthm}
\usepackage[english,german]{babel}
\usepackage{mathtools}
\usepackage{array}
\usepackage{tabularx}
\usepackage[colorlinks=true]{hyperref}
\usepackage{color}
\usepackage{mathtools}
\usepackage{times}
\allowdisplaybreaks[4]

\newtheorem{theorem}{Theorem}[section]
\newtheorem{lemma}[theorem]{Lemma}
\newtheorem{example}{Example}[section]
\newtheorem{remark}[theorem]{Remark}
\newtheorem{proposition}[theorem]{Proposition}
\newtheorem{definition}[theorem]{Definition}
\newtheorem{corollary}[theorem]{Corollary}
\numberwithin{equation}{section}
\hypersetup{linkcolor=blue,urlcolor=red,citecolor=red}
\title{Invariance of observability for linear backward stochastic evolution equations\thanks{This work was partially supported by National Key R\&D Program of China under grant no. 2024YFA1013101, and  National Natural Science Foundation of China
  under grant nos. 12131008, 12571483 and U23B2033.}}
\author{Bao-Zhu Guo\thanks{Academy of Mathematics and Systems Science, Academia Sinica, Beijing 100190, China (bzguo@iss.ac.cn).}\and Huaiqiang Yu\thanks{School of Mathematics, Tianjin University, Tianjin 300354, China (huaiqiangyu@yeah.net,  huaiqiangyu@tju.edu.cn).}}
\date{}
\begin{document}
\selectlanguage{english}
\maketitle

\begin{abstract}
        In this paper, we study the invariance of exact observability for linear backward stochastic evolution equations in Hilbert spaces.
     For fixed deterministic coefficients and noise covariance, we prove that exact observability and every admissible
      observability constant are invariant under changes of probabilistic realization and time shifts, within the
      framework of augmented natural Wiener filtrations. No topological assumption is imposed on the original
     sample space. The proof combines a transfer of terminal data, solutions,
      and stochastic integrals to the canonical Wiener space with a conditional argument based on common
      non-anticipative representations and countable dense approximation.
       This also closes a gap in an earlier finite-dimensional time-shift argument.
       Some applications are presented.
\end{abstract}



\section{Introduction}\label{yu-sect-intro}

\subsection{Notation and probabilistic framework}

    Throughout this paper, all Hilbert spaces are assumed to be real and separable and are identified with their duals. We write
$\mathbb{N}^+ := \{1,2,\ldots\}$. For a topological space $X$, we denote its Borel $\sigma$-algebra by $\mathcal{B}(X)$. Given a family of sets $\mathcal{S}$, we write $\sigma(\mathcal{S})$ for the $\sigma$-algebra generated by $\mathcal{S}$. For two $\sigma$-algebras $\mathcal{G}_1$ and $\mathcal{G}_2$, we use the notation $
\mathcal{G}_1 \vee \mathcal{G}_2 := \sigma(\mathcal{G}_1 \cup \mathcal{G}_2)$. Lebesgue measure is denoted by $\lambda$. For any set $E$, we denote by $I_E$ its characteristic function.

For Hilbert spaces $K$ and $H$, let $\mathcal{L}(K;H)$ and $\mathcal{L}_2(K;H)$ denote the spaces of bounded linear operators and Hilbert--Schmidt operators from $K$ to $H$, respectively. We abbreviate $\mathcal{L}(K;K)$ by $\mathcal{L}(K)$. The space of trace--class operators on $K$ is denoted by $\mathcal{L}_1(K)$.

Let $X$ be a Banach space. For a compact interval $I$, we denote by $C(I;X)$ the Banach space of continuous functions from
$I$ into $X$, endowed with the supremum norm. For each $T>0$, let $C_0([0,T];X):=\{\gamma\in C([0,T];X):\gamma(0)=0\}$, a closed subspace of $C([0,T];X)$ endowed with the supremum norm.

\vskip 5pt

Let $K$ be an infinite-dimensional Hilbert space, and let $Q\in\mathcal{L}_1(K)$ be a fixed, nonzero, nonnegative, self-adjoint operator. Let
$\{f_j\}_{j\in\mathbb{N}^+}$  be an orthonormal basis of $K$ consisting of eigenvectors of $Q$, with corresponding eigenvalues $\{\lambda_j\}_{j\in\mathbb{N}^+}$. Thus,
 $$
 Qf_j=\lambda_jf_j,\;\;
    \lambda_j\geq0,\;\;\mbox{and}\;\;
    \sum_{j=1}^{\infty}\lambda_j=\mbox{Tr}Q<\infty.
$$
Finite-dimensional noise is also allowed, in which case $Q$ may have finite rank. Set
 \begin{equation*}\label{yu-11-15-1}
    \Lambda_Q:=\{j\in\mathbb{N}^+:\lambda_j>0\}\;\;\mbox{and}\;\; K_Q:=Q^{1/2}(K).
\end{equation*}
We equip $K_Q$ with the inner product
 \begin{equation*}\label{yu-7-18-50}
    \langle k,k'\rangle_{K_Q}:=\sum_{j\in\Lambda_Q}\lambda_j^{-1}\langle k,f_j\rangle_K\langle k',f_j\rangle_K,
    \;\; k,k'\in K_Q.
\end{equation*}
Then $K_Q$ is a separable Hilbert space with orthonormal basis $\{\sqrt{\lambda_j}f_j\}_{j\in\Lambda_Q}$.
For every $L\in\mathcal{L}(K;H)$, the restriction of $L$ to $K_Q$ belongs to $\mathcal{L}_2(K_Q;H)$, and
 $$
    \|L|_{K_Q}\|_{\mathcal{L}_2(K_Q;H)}^2 =\|LQ^{1/2}\|_{\mathcal{L}_2(K;H)}^2=
    \mbox{Tr}(LQL^*)\leq
    \|L\|_{\mathcal{L}(K;H)}^2\mbox{Tr}Q.
$$

Let $(\Omega,\mathcal{F},\mathbb{P})$ be a complete probability space carrying a $K$-valued $Q$-Wiener process
$W=\{W_t\}_{t\geq0}$ with continuous sample paths. Let $\{\mathcal{F}_t^W\}_{t\geq0}$ denote its usual augmented natural filtration, and write
 \begin{equation*}\label{{yu-11-15-2}}
    \mathfrak{P}_{\mathbb{P}}^W
    :=(\Omega,\mathcal{F},\mathbb{P},\{\mathcal{F}_t^W\}_{t\geq0}).
\end{equation*}
Throughout this paper, all driving $Q$-Wiener processes are assumed to have the same covariance operator $Q$, and each filtration is understood to be the usual augmentation of the natural filtration of the corresponding process. We allow the process to be defined either on $[0,\infty)$ or on a finite interval $[0,L]$ ($L>0)$. In the latter case, all time intervals under consideration are assumed to be contained in $[0,L]$.
Expectation and conditional expectation with respect to $\mathbb{P}$ are denoted by $E_{\mathbb{P}}$ and
$E_{\mathbb{P}}(\cdot|\mathcal{G})$, respectively.

\vskip 5pt
\noindent\textbf{Spaces of random variables and processes.}
    Let $X$ be a separable Hilbert space and $\mathcal{G}\subset\mathcal{F}$ be a $\sigma$-algebra. We denote by $L^2_{\mathcal{G}}(\Omega;X)$ the space of $\mathcal{G}$-measurable random variables $\xi$ satisfying $E_{\mathbb{P}}\|\xi\|_X^2<\infty$, identified up to $\mathbb{P}$-a.s. equality, with norm
$$
    \|\xi\|_{L^2_{\mathcal{G}}(\Omega;X)}:=
    \left(E_{\mathbb{P}}\|\xi\|_X^2\right)^{1/2}.
$$
    For $0\leq a<b<\infty$, let $L^2_{\mathfrak{P}_{\mathbb{P}}^W}((a,b)\times\Omega;X)$
   be the space of $\{\mathcal{F}^W_t\}_{t\in[a,b]}$-progressively measurable
processes $\varphi$ satisfying
$$
    \|\varphi\|_{L^2_{\mathfrak{P}_{\mathbb{P}}^W}
        ((a,b)\times\Omega;X)}:=
    \left(
        E_{\mathbb{P}}\int_a^b\|\varphi(t)\|_X^2dt
    \right)^{1/2}<\infty.
$$
    Processes in this space are identified up to
    $\lambda\otimes\mathbb{P}$-a.e. equality.
    We denote by $L^2_{\mathfrak{P}_{\mathbb{P}}^W}(\Omega;C([a,b];X))$
   the space of adapted processes with continuous $X$-valued paths and finite norm
$$
    \|\varphi\|_{L^2_{\mathfrak{P}_{\mathbb{P}}^W}
        (\Omega;C([a,b];X))}:=
    \left(
        E_{\mathbb{P}}\sup_{t\in[a,b]}\|\varphi(t)\|_X^2
    \right)^{1/2},
$$
    where processes are identified up to indistinguishability. Finally, $C_{\mathfrak{P}_{\mathbb{P}}^W}([a,b];L^2(\Omega;X))$
   denotes the space of continuous maps $\varphi:[a,b]\to L^2(\Omega;X)$ such that $\varphi(t)\in L^2_{\mathcal{F}^W_t}(\Omega;X)$ for every
    $t\in[a,b]$, equipped with the norm
$$
    \|\varphi\|_{C_{\mathfrak{P}_{\mathbb{P}}^W}
        ([a,b];L^2(\Omega;X))}:=
    \sup_{t\in[a,b]}
    \left(E_{\mathbb{P}}\|\varphi(t)\|_X^2\right)^{1/2}.
$$
    Equality in this space means $\mathbb{P}$-a.s. equality at each fixed time. Both spaces are Banach spaces, and
\begin{equation}\label{yu-11-18-1}
    L^2_{\mathfrak{P}_{\mathbb{P}}^W}
        (\Omega;C([a,b];X))\hookrightarrow
    C_{\mathfrak{P}_{\mathbb{P}}^W}
        ([a,b];L^2(\Omega;X))
\end{equation}
continuously.

\subsection{Observability problem formulation and motivations}

Let $H$, $K$, and $U$ be real separable Hilbert spaces, and let $A:D(A)\subset H\to H$ generate a $C_0$-semigroup $\{e^{At}\}_{t\geq0}$ on $H$.
 Suppose that $B\in \mathcal{L}(\mathcal{L}_2(K_Q;H);H)$, $C\in \mathcal{L}(H;U)$ and $D\in\mathcal{L}(\mathcal{L}_2(K_Q;H);U)$.

\par
   Fix a filtered probability space
$\mathfrak{P}_{\mathbb{P}}^W
:=(\Omega,\mathcal{F},\mathbb{P},
\{\mathcal{F}^W_t\}_{t\geq0})$
and $T>0$.
Consider the following backward stochastic differential
equation (BSDE) on $\mathfrak{P}_{\mathbb{P}}^W$:
\begin{equation}\label{yu-7-18-12}
\begin{cases}
     dy(t)=\left(-Ay(t)+BY(t)\right)dt+Y(t)dW_t,&t\in[0,T),\\
     y(T)=\xi_T\in L^2_{\mathcal{F}_T^W}(\Omega;H).
\end{cases}
\end{equation}

\begin{remark}\label{yu-remark-7-18-1}
Let $\xi_T\in L^2_{\mathcal F_T^W}(\Omega;H)$. By \cite[Theorem 4.10, Chapter 4]{Lv-Zhang}, with $K_Q$ taken as the noise space, equation \eqref{yu-7-18-12} admits a unique mild solution
 $$
    (y(\cdot),Y(\cdot))=(y(\cdot;\xi_T),Y(\cdot;\xi_T))
    \in L^2_{\mathfrak{P}_{\mathbb P}^W}(\Omega;C([0,T];H))\times L^2_{\mathfrak P_{\mathbb P}^W}\left((0,T)\times\Omega;\mathcal L_2(K_Q;H)\right).
$$
Indeed, \cite[Theorem 4.10, Chapter 4]{Lv-Zhang} applies because the associated cylindrical Wiener process on $K_Q$ generates the same augmented natural filtration as $W$ and yields the same stochastic integral. For every $t\in[0,T]$, the solution satisfies
$$
    y(t)=e^{A(T-t)}\xi_T -\int_t^T e^{A(r-t)}BY(r)dr -\int_t^T e^{A(r-t)}Y(r)dW_r, \;\;\mathbb P\mbox{-a.s.}
$$
For the first component, we only use the mean-square continuity implied by the embedding \eqref{yu-11-18-1}. In particular, the estimate established in \cite[Theorem 4.10, Chapter 4]{Lv-Zhang} yields
$$
    \|y\|_{C_{\mathfrak{P}_{\mathbb{P}}^W}([0,T];L^2(\Omega;H))} + \|Y\|_{L^2_{\mathfrak{P}_{\mathbb{P}}^W}
   ((0,T)\times\Omega;\mathcal{L}_2(K_Q;H))} \leq C(T)\|\xi_T\|_{L^2_{\mathcal{F}_T^W}(\Omega;H)}
$$
for some constant $C(T)>0$. We shall use the following observation when transferring mild solutions between probability spaces. Let $I=[a,b]$, let $g\in L^2_{\mathfrak{P}_{\mathbb{P}}^W}(\Omega;C(I;H))$, and let $\widetilde{g}$ be an adapted process on another filtered probability space 
$\mathfrak{P}_{\widetilde{\mathbb{P}}}^{\widetilde{W}}:=(\widetilde{\Omega},\widetilde{\mathcal{F}},\widetilde{\mathbb{P}},
\{\widetilde{\mathcal{F}}^{\widetilde{W}}_t\}_{t\geq0})$ satisfying the usual conditions. Suppose that $\widetilde{g}$ is mean-square continuous and has the same finite-dimensional distributions as $g$. Then $\widetilde{g}$ admits an adapted modification in $L^2(\widetilde{\Omega};C(I;H))$. Indeed, on a countable dense subset $D$ of $I$ containing the endpoints, the families $(g(q))_{q\in D}$ and $(\widetilde{g}(q))_{q\in D}$ have the same joint law. Hence, almost surely, the latter family extends to a continuous path with a square-integrable supremum. For each fixed $t\in I$, mean-square continuity gives $\widetilde{g}(q)\to\widetilde{g}(t)$ in probability as $D\ni q\to t$. Thus the continuous extension agrees with $\widetilde{g}(t)$ almost surely and is adapted by completeness of the filtration. Whenever uniqueness is invoked after such a transfer, it is applied to this continuous modification, with the stochastic integrand unchanged.

   Throughout this paper, when it is necessary to specify the underlying filtered probability space, we write
$$
(y(\cdot;\xi_T),Y(\cdot;\xi_T))_{\mathfrak P_{\mathbb P}^W}.
$$
\end{remark}

Let $T_0\in[0,T)$. For each $\xi_T\in L^2_{\mathcal{F}T^W}(\Omega;H)$, define the corresponding output process on $[T_0,T]$ by
\begin{equation}\label{yu-7-18-13-b}
    z(t;\xi_T):=Cy(t;\xi_T)+DY(t;\xi_T),
    \;\;
    \lambda\otimes\mathbb{P}\mbox{-a.e. on }
    [T_0,T]\times\Omega.
\end{equation}
 It follows from Remark \ref{yu-remark-7-18-1} and the boundedness of $C$ and $D$ that
$$
    z(\cdot;\xi_T)\in
    L^2_{\mathfrak{P}_{\mathbb{P}}^W}
    ((T_0,T)\times\Omega;U).
$$

\begin{remark}\label{yu-remark-7-18-2}
The equation \eqref{yu-7-18-12}, together with the output system
\eqref{yu-7-18-13-b}, defines an input-output system
whose input is the terminal datum $\xi_T$.
This system is determined by the operators $A,B,C,D$,
the time interval $[T_0,T]$, and the filtered probability
space $\mathfrak{P}_{\mathbb{P}}^W$.
We denote this system by
$[A,B,C,D,\mathfrak{P}_{\mathbb{P}}^W]_{[T_0,T]}$,
or simply by $[A,B,C,D]_{[T_0,T]}$ when the underlying
filtered probability space is not explicitly specified.
\end{remark}

\begin{definition}\label{yu-definition-7-18-1}
   Let $0\leq T_0<T$ and $M>0$, and fix a filtered probability space $\mathfrak{P}_{\mathbb{P}}^W$.
The system $[A,B,C,D,\mathfrak{P}_{\mathbb{P}}^W]_{[T_0,T]}$ is said to be exactly observable with observability constant $M$ if
\begin{equation*}\label{yu-7-19-1}
    E_{\mathbb{P}}\|y(T_0;\xi_T)\|_H^2\leq ME_{\mathbb{P}}\int_{T_0}^T\|z(t;\xi_T)\|_U^2dt
    \;\;\mbox{for any}\;\;\xi_T \in L^2_{\mathcal{F}_T^W}(\Omega;H).
\end{equation*}
 The system is said to be exactly observable if it is exactly observable with some observability constant $M>0$.
\end{definition}

\vskip 5pt
The main problems addressed in this paper are formulated as follows:
\begin{enumerate}
\item [(P1)] For a fixed $T>0$, does the choice of the underlying filtered probability space $\mathfrak{P}_{\mathbb{P}}^W$ affect the exact observability of the system $[A,B,C,D,\mathfrak{P}_{\mathbb{P}}^W]_{[0,T]}$?
\item [(P2)] For $T_0>0$, $T>0$  and  a filtered probability space $\mathfrak{P}_{\mathbb{P}}^W$,
is the exact observability of $[A,B,C,D,\mathfrak{P}_{\mathbb{P}}^W]_{[T_0,T_0+T]}$ equivalent to that of $[A,B,C,D,\mathfrak{P}_{\mathbb{P}}^W]_{[0,T]}$?
\end{enumerate}
\begin{remark}\label{yu-remark-10-17-1}
Problem (P1) concerns whether the exact observability of the system defined by \eqref{yu-7-18-12} and \eqref{yu-7-18-13-b}, with the deterministic coefficients and the noise covariance $Q$ fixed, is independent of the underlying probabilistic realization. Problem (P2) concerns whether exact observability is invariant under time shifts.
\end{remark}

     Our motivations for studying Problems (P1) and (P2) are threefold:
\begin{itemize}
\item Exact observability is formulated in terms of expectations, adapted-progressively measurable solutions, and terminal random variables defined on a given filtered probability space. Moreover, the construction of BSDE solutions relies on the martingale representation property of the driving Wiener filtration. Consequently, even when the coefficients are deterministic, the independence of exact observability from the underlying probabilistic realization is not immediate. Problem (P1) addresses whether this dependence is merely an artifact of the formulation or has a genuine impact on observability itself. Establishing such an invariance result would make it possible to transfer observability estimates obtained on one filtered probability space to another that is more convenient for a given application.
\item The autonomous nature of the system suggests that observability should depend on the length of the observation interval rather than on its initial time. However, when the initial time is positive, the filtration contains the Wiener history up to that time, whereas the initial $\sigma$-algebra of the augmented natural Wiener filtration is trivial up to null sets. Thus, a simple change of time variables does not suffice to establish the desired equivalence. Problem (P2) aims to justify the reduction to observation intervals starting at zero while properly accounting for the difference in the information available at the initial time.
\item A further motivation stems from a gap in the proof of \cite{Guo-Yu-Zhang}, where stabilizability for finite-dimensional stochastic control systems was characterized in terms of weak observability. The time-shift argument used in that work relies on regular conditional probabilities and implicitly assumes that the underlying sample space is Polish. However, this assumption is not included in the stated hypotheses and need not hold on a general probability space. Consequently, the proof does not fully justify the claimed result in its stated generality. This gap motivates us to revisit the invariance questions and develop an alternative approach that also applies to infinite-dimensional systems. Specifically, we aim to avoid imposing additional topological assumptions on the original sample space by transferring the problem to the canonical Wiener space, where regular conditional probabilities are available. Thus, Problems (P1) and (P2) are motivated both by the extension to infinite-dimensional systems and by the need to address the aforementioned gap in \cite{Guo-Yu-Zhang}.
\end{itemize}

\subsection{Main results}

The main theorem of this paper is stated as follows:
\begin{theorem}\label{yu-theorem-9-8-1}
Let $M>0$ and $T>0$. The following statements are equivalent:
\begin{enumerate}
\item [$(i)$] There exists a filtered probability space $\mathfrak{P}_{\mathbb{P}}^W$ such that the system $[A,B,C,D,\mathfrak{P}_{\mathbb{P}}^W]_{[0,T]}$
is exactly observable with observability constant $M$.
\item [$(ii)$] For every filtered probability space $\mathfrak{P}_{\mathbb{P}}^W$, the system $[A,B,C,D,\mathfrak{P}_{\mathbb{P}}^W]_{[0,T]}$ is exactly observable with observability constant $M$.
\item [$(iii)$] There exist a filtered probability space $\mathfrak{P}_{\mathbb{P}}^W$ and $T_0\geq 0$ such that the system $[A,B,C,D,\mathfrak{P}_{\mathbb{P}}^W]_{[T_0,T+T_0]}$
is exactly observable with observability constant $M$.
\item [$(iv)$] For every filtered probability space $\mathfrak{P}_{\mathbb{P}}^W$ and every $T_0\geq 0$, the system $[A,B,C,D, \mathfrak{P}_{\mathbb{P}}^W]_{[T_0,T+T_0]}$ is exactly observable with observability constant $M$.
\end{enumerate}
\end{theorem}

\begin{remark}
We make the following remarks concerning Theorem \ref{yu-theorem-9-8-1}.
\begin{enumerate}
\item [$(i)$] Theorem \ref{yu-theorem-9-8-1} answers Problems (P1) and (P2) and establishes the stronger conclusion that every admissible observability constant is preserved. Consequently, the optimal observability constant depends only on the deterministic system, the fixed noise covariance, and the length of the observation interval, and is independent of the probabilistic realization and the initial time.
\item [$(ii)$] By the observability-controllability duality (see, for instance, \cite[Chapter 7]{Lv-Zhang}), the same invariance property carries over to the optimal uniform null controllability cost. In particular, allowing the filtered probability space to be chosen as part of the control problem neither enlarges the class of null controllable systems nor reduces their optimal uniform control costs. This also yields the equivalence between weak null controllability and null controllability on every fixed filtered probability space.
\item [$(iii)$] The invariance holds for each admissible deterministic observation configuration separately. Thus, it preserves the entire objective function in configuration optimization problems, rather than merely its infimum. In particular, whenever the optimal value is finite, the optimal values, minimizing configurations, and minimizing sequences are all independent of the probabilistic realization and the initial time. These consequences are further developed in the applications section.
\item [$(iv)$] Our results cover both finite-dimensional Wiener noise and cylindrical Wiener processes. The former is covered directly, while the latter can be handled by means of a Hilbert-Schmidt embedding into a larger Hilbert space, together with the corresponding identification of stochastic integrands (see, for instance, \cite[Chapter 4]{Prato-Zabczyk}).
\item[$(v)$] The present results are established under the assumption that $B$, $C$, and $D$ are bounded operators. Extending Theorem \ref{yu-theorem-9-8-1} to unbounded operators, including those arising in boundary control and observation, would require additional analysis concerning well-posedness, admissibility, and the estimates needed for the transfer arguments. Such extensions are beyond the scope of the present paper.
\end{enumerate}
\end{remark}
\subsection{Related works and main difficulties}

      Over the past three decades, substantial progress has been made in the study of controllability, observability, and stabilizability of stochastic control systems. For a systematic treatment of stochastic evolution equations and stochastic PDEs, we refer to the monograph \cite{Lv-Zhang}. Representative contributions include \cite{Liu-2014, Lv-2011, Tang-Zhang-2009, Zhang-2008} and the references therein. Nevertheless, despite the well-developed theory of stochastic optimal control (see, for example, \cite{Fabbri-Gozzi-Swiech-2017, Fleming-Soner-2006, Yong-Zhou}), the structural theory of stochastic control systems remains comparatively less developed. Even for systems with deterministic coefficients, several fundamental questions remain open. One such question is whether controllability and observability are determined entirely by the deterministic operators, the noise covariance, and the time interval, or whether they also depend on the underlying probabilistic realization.
\par
     These difficulties already arise in finite-dimensional settings. As discussed in \cite[Chapter~6]{Lv-Zhang}, algebraic characterizations of controllability are more delicate for stochastic systems than for their deterministic counterparts. Existing Kalman-type criteria are available only for certain classes of stochastic systems and require additional structural assumptions on the coefficients or on the way controls enter the system (see, for example, \cite{Wang-Yang-Yong-Yu-2017,Wang-Yu-2020}). However, the existence of such criteria is a separate issue from the invariance of controllability under changes in the probabilistic realization. Even in the absence of an algebraic characterization, it is natural to ask whether controllability is determined solely by the deterministic coefficients, the noise covariance, and the time horizon, within the class of probabilistic realizations under consideration. Through observability-controllability duality, Problem (P1) addresses this question for the associated backward observation system.
\vskip 5pt
\noindent\textbf{Problem (P1): comparison across
probabilistic realizations.}
     A natural point of comparison is the weak-solution theory for forward stochastic differential equations, in which uniqueness in law allows solutions defined on different probability spaces to be compared in distribution. The Yamada-Watanabe theorem and its extensions clarify the relationships among weak existence, pathwise uniqueness, and strong solvability (see \cite{Kurtz-2014, Yamada-Watanabe}). Related questions concerning backward and forward--backward stochastic differential equations have also been investigated (see \cite{Buckdahn-Engelbert-Rascanu, Ma-Zhang-Zheng}). These works highlight the importance of specifying the joint law of the stochastic inputs and their compatibility with the underlying filtration when comparing solutions across different probability spaces.
\par
         For a BSDE, the marginal law of the terminal datum alone does not determine the law of the solution; its dependence on the driving Wiener process and the underlying filtration also plays a role. For example, consider the scalar equation  $dy(t)=Y(t)dB(t)$ on $[0,T]$, with the augmented natural filtration of a standard one-dimensional Brownian motion $\{B(t)\}_{t\geq 0}$. The terminal data $B(T)$ and  $\sqrt{2}B(T/2)$ have the same distribution, but the corresponding first components of the solutions are
$$
y_1(t)=B(t),
\;\;\mbox{and}\;\;
y_2(t)=\sqrt{2}B(t\wedge(T/2)).
$$
     These processes have different laws, as evidenced by the fact that $E|y_1(T/2)|^2=T/2$, whereas $E|y_2(T/2)|^2=T$. Thus, uniqueness on each fixed filtered probability space does not, by itself, establish the cross-space comparison required by Problem (P1).

A further issue concerns the stochastic integrand. In the natural solution space, $Y(\cdot)$ is defined only up to $\lambda\otimes\mathbb{P}$-almost everywhere equality. Consequently, its distribution at an arbitrarily prescribed time is not intrinsic to its equivalence class. A comparison based solely on the distributions of the first solution components is therefore insufficient when the observation includes the term $DY(\cdot)$. One must compare the terminal data, both solution components, and the observation energy in a manner consistent with their respective measurability and equivalence properties.

%

\vskip 5pt
\noindent\textbf{Problem (P2): time shifts and conditional
probability spaces.}
 Although the coefficients are time-independent, a time shift changes the information available at the initial time. For $T_0>0$, the increments $W_{T_0+t}-W_{T_0}$ describe the future noise, whereas the shifted original filtration also retains the Wiener history up to time $T_0$. Since the terminal datum may depend on both sources of randomness, the shifted BSDE cannot simply be viewed as evolving with respect to the natural filtration of the shifted Wiener process.

Conditioning on the past provides a natural way to separate these two sources of randomness. However, as discussed in our motivation, the argument in \cite{Guo-Yu-Zhang} implicitly assumes that the sample space is Polish when invoking regular conditional probabilities. Such a structure is not guaranteed by the stated hypotheses, and regular conditional probabilities need not exist on a general probability space. To overcome this difficulty, we first transfer the problem to the canonical Wiener space. The Polish structure of its path space allows us to construct regular conditional probabilities on the Borel $\sigma$-algebra (see, for instance,  \cite[Chapter 6]{Kallenberg2002}), without imposing any additional topological assumptions on the original sample space. We then equip the shifted Wiener process with its usual augmented natural filtration under each conditional measure.

The remaining difficulty is to ensure that the solution representations are compatible with this conditioning. We construct common non-anticipative representatives and verify that the stochastic integrals are preserved under the transfer to the conditional spaces. A further issue is that the exceptional null set in a conditional observability inequality may depend on the terminal datum. We eliminate this dependence by using a countable dense family of terminal functionals together with BSDE stability, thereby establishing observability for all admissible terminal data outside a single exceptional set. Conversely, linearity, the independence of future increments from the past, and a density argument allow us to recover the unconditional inequality. This establishes the equivalence between conditional and unconditional observability with the same constant, thereby completing the time-shift argument left unresolved in \cite{Guo-Yu-Zhang}.

\subsection{Methodology  and main contributions of this paper}
 The proof of Theorem \ref{yu-theorem-9-8-1} consists of two steps.
\begin{itemize}
\item First, Lemma \ref{yu-lemma-9-16-1} provides
canonical representatives of terminal data, adapted processes and progressively measurable
processes,
while Lemma \ref{yu-corollary-9-20-1} establishes the compatibility of stochastic integration
with the Wiener path map. Together with uniqueness of mild
solutions, these results yield the invariance of observability under
transfer to the canonical Wiener space, with the same observability constant
(Theorem \ref{yu-theorem-9-21-13-b}).
\item Second, we condition on the Wiener history at the initial time.
Lemma \ref{yu-lemma-10-15-1} shows that the shifted increments form a $Q$-Wiener
process under the conditional measures, while Lemma \ref{yu-lemma-9-28-1} provides
common non-anticipative representations of the solutions.
Localization, a countable density argument, and BSDE stability
then establish the equivalence between conditional and
unconditional observability (Theorem \ref{yu-theorem-9-24-1}).
Combining Theorems \ref{yu-theorem-9-24-1} and \ref{yu-theorem-9-21-13-b} yields the main result,
namely, Theorem \ref{yu-theorem-9-8-1}, whose proof is presented in Section \ref{sec-11-16-1}.
\end{itemize}

\noindent The main contributions of this paper are threefold.

\begin{itemize}
\item
We establish the invariance of exact observability for linear
backward stochastic evolution equations under changes in
probabilistic realization and time shifts.
The results hold in infinite-dimensional Hilbert spaces
with fixed noise covariance, without requiring a
Polish structure on the original sample space.
They also resolve the gap in the time-shift argument
of \cite{Guo-Yu-Zhang}.

\item
We develop a transfer argument that treats both solution
components and their stochastic integrals in a compatible
manner.
By constructing non-anticipative representatives on the
canonical Wiener space, we compare solutions under the
original and conditional measures.
A countable density argument eliminates the dependence of
exceptional null sets on individual terminal data, thereby ensuring
that the conditional observability inequality holds for all
admissible terminal data outside a single exceptional set.

\item
The invariance preserves every admissible observability
constant and, consequently, the optimal observability constant.
By duality, it also preserves the optimal uniform
null-controllability cost.
Further consequences include the invariance of
budget-constrained minimal times and deterministic
sensor and actuator configuration problems.
\end{itemize}

\subsection{Organization}
  This paper is organized as follows. Section \ref{yu-sec-22-1} introduces the canonical Wiener space and presents some preliminary results. Sections \ref{yu-sec-11-17-1} and \ref{yu-sec-11-17-2} address probability-space invariance and time-shift invariance of observability, respectively. Section \ref{sec-11-16-1} is devoted to the proof of the main theorem, while Section \ref{sec-applications-invariance} discusses its applications.

\section{Canonical Wiener space}\label{yu-sec-22-1}

 Fix the filtered probability space $\mathfrak{P}_{\mathbb{P}}^{W}$. We first introduce the associated canonical Wiener space. Let $T>0$ and define
\begin{equation*}\label{yu-9-15-5-bbb}
    \mathcal{C}_T:=C_0([0,T];K).
\end{equation*}
       Let $\mathcal{B}(\mathcal{C}_T)$ denote the $\sigma$-algebra generated by the Borel subsets of $\mathcal{C}_T$. We define a $K$-valued random process
     $\{W^c_t\}_{t\in[0,T]}$ on $\mathcal{C}_T$ by
\begin{equation}\label{yu-9-16-1}
    W^c_t(\gamma):=\gamma(t)\;\;\mbox{for all}\;\;\gamma\in \mathcal{C}_T\;\;\mbox{and}\;\;t\in[0,T].
\end{equation}
    Since $\{W_t\}_{t\in[0,T]}$ is a $Q$-Wiener process with continuous sample paths that start at zero almost surely, there exists a $\mathbb P$-null set $\mathcal{N}$ outside which all its paths belong to $\mathcal{C}_T$. By redefining $W_t(\omega)=0$ for every $t\in[0,T]$ and $\omega\in \mathcal{N}$, we obtain an indistinguishable version of the original process whose paths all belong to $\mathcal C_T$. Since $\mathcal{N}\in\mathcal{F}_0^W$, the modified process remains adapted to $\{\mathcal{F}_t^W\}_{t\in[0,T]}$. Throughout the sequel, we work with this version of  $\{W_t\}_{t\in[0,T]}$.

We now define the path map $\mathcal{W}:\Omega\to \mathcal{C}_T$ by
\begin{equation}\label{yu-9-16-2}
    \mathcal{W}(\omega)(t)=W_t(\omega)\;\;\mbox{for all}\;\;\omega\in \Omega\;\;\mbox{and}\;\;t\in[0,T].
\end{equation}
         By \cite[Lemma~16.1]{Kallenberg2002}, the map $\mathcal{W}$ is $\mathcal{F}^W_T/ \mathcal{B}(\mathcal{C}_T)$-measurable. Clearly,
\begin{equation*}\label{yu-9-16-3}
    \sigma(\mathcal{W})=\sigma(\{W_t\}_{t\in[0,T]}).
\end{equation*}
  Moreover, it follows directly from \eqref{yu-9-16-1} and \eqref{yu-9-16-2} that
\begin{equation}\label{yu-9-16-6}
    W_t^c\circ \mathcal{W}=W_t\;\;\mbox{for each}\;\;t\in[0,T].
\end{equation}
    We denote the probability measure induced by $\mathcal{W}$ by $\mathbb{P}^T_{\mathcal{W}}$, that is,
\begin{equation}\label{yu-9-16-5}
     \mathbb{P}^T_{\mathcal{W}}(A):=(\mathbb{P}\circ \mathcal{W}^{-1})(A)(=\mathbb{P}(\{\omega\in\Omega:\mathcal{W}(\omega)\in A\}))\;\;\mbox{for all}\;\;A\in\mathcal{B}(\mathcal{C}_T).
\end{equation}
     Then $\mathbb{P}_{\mathcal W}^T$ is the $Q$-Wiener measure on $\mathcal{C}_T$. For each $t\in[0,T]$, define
\begin{equation*}\label{yu-11-5-20}
    \mathcal{F}^{W,o}_t:=\sigma(W_s:s\in[0,t])\;\;\mbox{and}\;\;
    \mathcal{G}^{c,o}_t:=\sigma(W_s^c:s\in[0,t]),
\end{equation*}
       where $\{\mathcal{F}_t^{W,o}\}_{t\in[0,T]}$ and $\{\mathcal{G}_t^{c,o}\}_{t\in[0,T]}$ are the raw filtrations generated by $\{W_t\}_{t\in[0,T]}$ and $\{W^c_t\}_{t\in[0,T]}$, respectively. It follows readily from \eqref{yu-9-16-2} and \eqref{yu-9-16-6} that
\begin{equation}\label{yu-9-17-9}
    \mathcal{F}_t^{W,o}=\mathcal{W}^{-1}(\mathcal{G}^{c,o}_t)\;\;\mbox{for all}\;\;t\in[0,T].
\end{equation}
    Consequently, for every $A\in \mathcal{F}_t^{W,o}$, there exists $B\in\mathcal{G}^{c,o}_t$ such that
$A=\mathcal{W}^{-1}(B)$.
\par
    Next, let
\begin{equation*}\label{yu-9-16-8}
\mathcal{G}^c:=\mathcal{B}(\mathcal{C}_T)\bigvee\mathcal{N}^T_{\mathbb{P}^T_{\mathcal{W}}}
    \;\;\mbox{and}\;\;\mathcal{G}^c_t:=
    \begin{cases}
        \bigcap_{t< s\leq T}\left[\mathcal{G}^{c,o}_s\bigvee\mathcal{N}^T_{\mathbb{P}^T_{\mathcal{W}}}\right],&t\in[0,T),\\
        \mathcal{G}^c,&t=T.
    \end{cases}
\end{equation*}
     where  $\mathcal{N}_{\mathbb{P}^T_{\mathcal{W}}}^T:=\{N_0\subset \mathcal{C}_T:\exists N\in \mathcal{B}(\mathcal{C}_T)\;\mbox{s.t.}\; \mathbb{P}^T_{\mathcal{W}}(N)=0,\;N_0\subset N\}$.  We use the same notation $\mathbb P_{\mathcal W}^T$ for its completion on $\mathcal{G}^c$. Thus, $(\mathcal{C}_T,\mathcal{G}^c,\mathbb{P}^T_{\mathcal{W}})$  is a complete probability space, which we call the canonical Wiener space associated with $\mathbb{P}_{\mathcal W}^T$.

By \eqref{yu-9-16-6} and \eqref{yu-9-16-5}, the coordinate process $\{W^c_t\}_{t\in[0,T]}$ is a $K$-valued $Q$-Wiener process under $\mathbb{P}_{\mathcal W}^T$. Moreover, it remains a $Q$-Wiener process with respect to the usual augmentation $(\mathcal G_t^c)_{t\in[0,T]}$  of its natural filtration. Consequently,
\begin{equation}\label{yu-10-15-bbb-111}
    \mathfrak{P}_{\mathbb{P},\mathcal{W}}^{W,T}:=\left(\mathcal{C}_T,\mathcal{G}^c,\mathbb{P}^T_{\mathcal{W}},\{\mathcal{G}^c_t\}_{t\in[0,T]}\right)
\end{equation}
       is a filtered probability space satisfying the usual conditions. We refer to it as the filtered canonical Wiener space induced by $\mathfrak{P}_{\mathbb{P}}^{W}$ through the path map $\mathcal{W}$.

In what follows, $L^2_{\mathcal{F}_T^{W,o}}(\Omega;H)$ and $L^2_{\mathcal{G}_T^{c,o}}(\mathcal C_T;H)$ denote the subspaces of $L^2(\Omega;H)$ and $L^2(\mathcal{C}_T;H)$, respectively, consisting of equivalence classes that admit $\mathcal{F}_T^{W,o}$-measurable and $\mathcal G_T^{c,o}$-measurable representatives.
\begin{remark}
     Although the filtered canonical Wiener space $\mathfrak{P}_{\mathbb{P},\mathcal{W}}^{W,T}$ is constructed from $\mathfrak{P}_{\mathbb{P}}^{W}$ via the path map $\mathcal W$, it depends only on $K$, $Q$, and $T$. In particular, different realizations of a $K$-valued $Q$-Wiener process give rise to the same filtered canonical Wiener space. The only difference lies in the path maps from the respective original probability spaces to the canonical Wiener space.
\end{remark}

    Throughout this section, $\mbox{Pred}(\mathcal{F}^{W}_T)$ and $\mbox{Pred}(\mathcal{F}^{W,o}_T)$ denote the predictable $\sigma$-algebras associated with the filtrations $\{\mathcal{F}^{W}_t\}_{t\in[0,T]}$ and $\{\mathcal{F}^{W,o}_t\}_{t\in[0,T]}$, respectively; that is,
\begin{equation*}\label{yu-9-17-6-bbb}
    \mbox{Pred}(\mathcal{F}^{W}_T):=\sigma(\{\{0\}\times A,\;(s,t]\times B: A\in\mathcal{F}_0^{W},\;B\in\mathcal{F}_s^{W},
    \;0\leq s<t\leq T\}),
\end{equation*}
    and
\begin{equation}\label{yu-9-17-6-bbbb}
    \mbox{Pred}(\mathcal{F}^{W,o}_T):=\sigma(\{\{0\}\times A,\;(s,t]\times B: A\in\mathcal{F}_0^{W,o},\;B\in\mathcal{F}_s^{W,o},
    \;0\leq s<t\leq T\}).
\end{equation}
\begin{lemma}\label{yu-lemma-10-3-1}
    The following equality holds:
\begin{equation*}\label{yu-10-3-1}
\mbox{Pred}(\mathcal{F}_T^W)\bigvee \mathcal{N}_{\lambda\otimes\mathbb{P}}
=
\mbox{Pred}(\mathcal{F}_T^{W,o})\bigvee\mathcal{N}_{\lambda\otimes\mathbb{P}},
\end{equation*}
where $\mathcal{N}_{\lambda\otimes\mathbb{P}}:=\{N_0\subset [0,T]\times \Omega:\exists N\in \mathcal{B}([0,T])\otimes\mathcal{F}\;\mbox{s.t.}\;\lambda\otimes\mathbb{P}(N)=0,\;N_0\subset N\}$.
    \end{lemma}
\begin{proof}
       By \cite[Proposition 4.35]{Pikkarainen}, the completed natural filtration of $\{W_t\}_{t\in[0,T]}$ is right-continuous. Consequently,
\begin{equation}\label{yu-10-3-2}
    \mathcal{F}_t^{W}=
    \mathcal{F}_t^{W,o}\bigvee\mathcal N_{\mathbb P}\;\;\mbox{for all}\;\;t\in[0,T],
\end{equation}
    where $\mathcal{N}_{\mathbb{P}}:=\{N_0\subset \Omega:\exists N\in \mathcal{F}\;\mbox{s.t.}\;\mathbb{P}(N)=0,\;N_0\subset N\}$.
    We set
\begin{equation*}\label{yu-10-4-1}
    \mathcal{P}:=\mbox{Pred}(\mathcal{F}_T^W)\bigvee \mathcal{N}_{\lambda\otimes\mathbb{P}}\;\;\mbox{and}\;\;\mathcal{P}^o:=
    \mbox{Pred}(\mathcal{F}_T^{W,o})\bigvee\mathcal{N}_{\lambda\otimes\mathbb{P}}.
\end{equation*}
    Since $\mathcal{F}_t^{W,o}\subset \mathcal{F}_t^W$ for all $t\in[0,T]$, it follows that
\begin{equation}\label{yu-10-4-2}
\mathcal{P}^o\subset \mathcal{P}.
\end{equation}

     It remains to prove the reverse inclusion, namely,
\begin{equation}\label{yu-10-4-3}
    \mathcal{P}\subset \mathcal{P}^o.
\end{equation}
     Since $\mathcal{N}_{\lambda\otimes\mathbb{P}}\subset\mathcal{P}^o$, it suffices to show that every generator of $\mbox{Pred}(\mathcal F_T^W)$ belongs to $\mathcal{P}^o$.

First, let $A\in\mathcal{F}^{W}_0$. Since
$\{0\}\times A\subset\{0\}\times \Omega$ and $(\lambda\otimes \mathbb{P})(\{0\}\times \Omega)=0$, we have
\begin{equation}\label{yu-10-4-4}
    \{0\}\times A\in \mathcal{N}_{\lambda\otimes\mathbb{P}}\subset\mathcal{P}^o.
\end{equation}
    Next, let $0\leq s<t\leq T$ and $B\in\mathcal{F}_s^W$. By \eqref{yu-10-3-2}, there exist $B^o\in\mathcal F_s^{W,o}$ and $N\in\mathcal F$ such that
\begin{equation}\label{yu-10-4-5}
    B\triangle B^o\subset N\;\;\mbox{and}\;\;\mathbb{P}(N)=0.
\end{equation}
    It follows from \eqref{yu-10-4-5} that
\begin{equation}\label{yu-11-5-20-b}
    \left((s,t]\times B\right)\triangle\left((s,t]\times B^o\right) =(s,t]\times(B\triangle B^o) \subset(s,t]\times N.
\end{equation}
    By \eqref{yu-9-17-6-bbbb},
$$
    (s,t]\times B^o\in\mbox{Pred}(\mathcal{F}_T^{W,o}) \subset\mathcal{P}^o.
$$
     Furthermore, since $(\lambda\otimes\mathbb P)((s,t]\times N) =(t-s)\mathbb P(N)=0$, we have $(s,t]\times N\in \mathcal N_{\lambda\otimes\mathbb P}\subset\mathcal P^o$. Hence, the symmetric difference in \eqref{yu-11-5-20-b} also belongs to $\mathcal N_{\lambda\otimes\mathbb P}\subset\mathcal P^o$. It therefore follows from \eqref{yu-11-5-20-b} that $(s,t]\times B\in\mathcal{P}^o$.

Combining this with \eqref{yu-10-4-4}, we conclude that every generator of $\mbox{Pred}(\mathcal{F}_T^W)$ belongs to $\mathcal P^o$. Thus, \eqref{yu-10-4-3} follows. Together with the inclusion established in \eqref{yu-10-4-2}, this yields the desired equality and completes the proof.
\end{proof}

\begin{lemma}\label{yu-lemma-9-22-1}
     Let $0\leq T_0<T_1\leq T$, and let $X$ be a separable Hilbert space. Suppose that $\varphi\in C_{\mathfrak{P}_{\mathbb{P}}^{W}}([T_0,T_1];L^2(\Omega;X))$.
Then $\varphi$ admits a modification $\widetilde{\varphi}$ that is progressively measurable with respect to the raw filtration $\{\mathcal{F}_t^{W,o}\}_{t\in[T_0,T_1]}$ and belongs to $C([T_0,T_1];L^2(\Omega;X))$.
More precisely, for each $t\in[T_0,T_1]$,
\begin{equation}\label{yu-9-22-50}
    \varphi(t)=\widetilde{\varphi}(t),\;\;\mathbb{P}\mbox{-a.s.}
\end{equation}
\end{lemma}

\begin{proof}
     Since $\varphi:[T_0,T_1]\to L^2(\Omega;X)$ is continuous on a compact interval, it is uniformly continuous. Thus, for every
$n\in\mathbb{N}^+$, there exists $\delta_n>0$ such that
\begin{equation}\label{yu-9-22-51}
    E_{\mathbb{P}}\|\varphi(t)-\varphi(s)\|_{X}^2\leq 2^{-n}\;\;\mbox{for any}\;\;s,t\in[T_0,T_1]\;\;\mbox{with}\;\;|t-s|\leq \delta_n.
\end{equation}
    For each $n\in\mathbb{N}^+$, choose a partition $\pi_n:T_0=t_0^n<\cdots<t^n_{N_n}=T_1$ with mesh $|\pi_n|\leq \delta_n$.
For each $j\in\{0,1,\ldots,N_n\}$, the random variable $\varphi(t_j^n)$ is $\mathcal{F}_{t_j^n}^W$-measurable. Since
$\mathcal{F}_{t_j^n}^W=\mathcal{F}_{t_j^n}^{W,o}\bigvee\mathcal{N}_{\mathbb{P}}$ (see \eqref{yu-10-3-2}),
it admits an $\mathcal{F}_{t_j^n}^{W,o}$-measurable version $\xi_j^n$. Consequently,
\begin{equation}\label{yu-9-22-52}
    \xi_j^n=\varphi(t_j^n),\;\;\mathbb{P}\mbox{-a.s.}
\end{equation}
   Define
\begin{equation}\label{yu-9-22-53}
    \varphi_n(t):=\sum_{j=0}^{N_n-1}\xi_j^nI_{[t^n_j,t^n_{j+1})}(t)+\xi_{N_n}^nI_{\{T_1\}}(t)\;\;\mbox{for all}\;\;t\in[T_0,T_1].
\end{equation}
    Then $\varphi_n$ is progressively measurable with respect to $\{\mathcal{F}^{W,o}_t\}_{t\in[T_0,T_1]}$. For each $t\in[T_0,T_1]$, define
\begin{equation*}\label{yu-11-6-1}
   q_n(t):=
\begin{cases}
t^n_j&\mbox{if}\;\;t\in[t_j^n,t_{j+1}^n),\\
T_1&if\;\; t=T_1.
\end{cases}
\end{equation*}
     It follows from \eqref{yu-9-22-52} and \eqref{yu-9-22-53} that, outside a single $\mathbb{P}$-null set,
\begin{equation*}\label{yu-11-6-2}
    \varphi_n(t)=\varphi(q_n(t))\;\;\mbox{for
   all}\;\;t\in[T_0,T_1].
\end{equation*}
     Since $|t-q_n(t)|\leq |\pi_n|\leq \delta_n$, we obtain from \eqref{yu-9-22-51} that
\begin{equation}\label{yu-9-22-54}
    \sup_{t\in[T_0,T_1]}E_{\mathbb{P}}\|\varphi_n(t)-\varphi(t)\|_{X}^2\leq 2^{-n}.
\end{equation}
     Now fix an arbitrary $t\in[T_0,T_1]$. By \eqref{yu-9-22-54} and Chebyshev's inequality, for any $\varepsilon>0$,
\begin{equation*}\label{yu-9-22-55}
    \mathbb{P}(\{\omega\in\Omega:\|\varphi_n(t,\omega)-\varphi(t,\omega)\|_{X}>\varepsilon\})\leq \varepsilon^{-2}2^{-n}.
\end{equation*}
    Summing over $n$, we obtain
\begin{equation}\label{yu-9-22-56}
    \sum_{n=1}^{+\infty}\mathbb{P}(\{\omega\in\Omega:\|\varphi_n(t,\omega)-\varphi(t,\omega)\|_{X}>\varepsilon\})\leq \varepsilon^{-2}\sum_{n=1}^{+\infty}2^{-n}<+\infty.
\end{equation}
Applying the Borel-Cantelli lemma to \eqref{yu-9-22-56} with $\varepsilon=1/m$, $m\in\mathbb N^+$, and using the arbitrariness of $t$, we obtain
\begin{equation}\label{yu-9-22-57}
    \lim_{n\to+\infty}\varphi_n(t)=\varphi(t),\;\;\mathbb{P}\mbox{-a.s., for every}\;\;t\in[T_0,T_1].
\end{equation}
    Define
 $\mathcal{A}:=\{(t,\omega)\in[T_0,T_1]\times\Omega:\lim_{n\to+\infty}\varphi_n(t,\omega)\;\mbox{exists in}\;X\}$.
By the completeness of $X$,
\begin{equation*}\label{yu-9-23-1}
    \mathcal{A}=\bigcap_{m=1}^{+\infty}\bigcup_{N=1}^{+\infty}\bigcap_{p,q\geq N}\left\{(t,\omega)\in[T_0,T_1]\times \Omega:\|\varphi_p(t,\omega)-\varphi_q(t,\omega)\|_{X}<\frac{1}{m}\right\}.
\end{equation*}
    Since each $\varphi_n$ is progressively measurable with respect to $\{\mathcal{F}_t^{W,o}\}_{t\in[T_0,T_1]}$, the set $\mathcal A$ belongs to the corresponding progressive $\sigma$-algebra. Consequently, the process
    \begin{equation}\label{yu-11-6-3}
\psi_n(\cdot):=I_{\mathcal A}\varphi_n(\cdot)
\end{equation}
is progressively measurable with respect to the same filtration.
    We now define $\widetilde{\varphi}:[T_0,T_1]\times \Omega\to X$ by
\begin{equation*}\label{yu-9-23-3}
    \widetilde{\varphi}(t,\omega):=
\begin{cases}
    \lim_{n\to+\infty}\varphi_n(t,\omega)&\mbox{if}\;\;(t,\omega)\in \mathcal{A},\\
    0&\mbox{if}\;\;(t,\omega)\notin \mathcal{A}.
\end{cases}
\end{equation*}
       It follows from \eqref{yu-11-6-3} that $\lim_{n\to+\infty}\psi_n(t,\omega)=\widetilde{\varphi}(t,\omega)$  for every $(t,\omega)\in[T_0,T_1]\times\Omega$. Therefore, as the pointwise limit of progressively measurable processes, $\widetilde{\varphi}$ is progressively measurable with respect to $\{\mathcal{F}_t^{W,o}\}_{t\in[T_0,T_1]}$.

Fix an arbitrary $t\in[T_0,T_1]$. By \eqref{yu-9-22-57}, there exists a $\mathbb{P}$-null set $\mathcal{N}_t$ such that
\begin{equation*}\label{yu-11-6-4}
    \lim_{n\to\infty}\varphi_n(t,\omega)=\varphi(t,\omega)
    \;\;\mbox{for every}\;\;\omega\in\Omega\setminus\mathcal{N}_t.
\end{equation*}
     Consequently,   $\{t\}\times(\Omega\setminus\mathcal{N}_t)\subset\mathcal{A}$, and the definition of $\widetilde{\varphi}$ yields
\begin{equation*}\label{yu-11-6-5}
    \widetilde\varphi(t,\omega)=\varphi(t,\omega)
    \;\;\mbox{for every}\;\;\omega\in\Omega\setminus\mathcal N_t.
\end{equation*}
     This establishes \eqref{yu-9-22-50}. Since $\widetilde{\varphi}(t)$ and $\varphi(t)$ represent the same element of $L^2(\Omega;X)$ for every $t$, the continuity of $\varphi$ in $L^2(\Omega;X)$ implies that $\widetilde\varphi\in C([T_0,T_1];L^2(\Omega;X))$. This completes the proof.
\end{proof}

\begin{lemma}\label{yu-lemma-9-16-1}
    Let $T>0$ and $X$ be a separable Hilbert space. The following statements hold:
\begin{enumerate}
  \item [$(i)$] For every $t_0\in[0,T]$ and $\xi \in L^2_{\mathcal{F}^W_{t_0}}(\Omega;X)$, there exists a unique $\xi^c\in L^2_{\mathcal{G}^c_{t_0}}(\mathcal{C}_T;X)$ such that
\begin{equation}\label{yu-9-17-1}
    \xi(\omega)=\xi^c\circ\mathcal{W}(\omega)\;\;\mbox{for}\;\;\mathbb{P}\mbox{-a.s.}\;\;\omega\in\Omega.
\end{equation}
    Furthermore,
\begin{equation}\label{yu-9-17-2}
    \|\xi\|_{L^2_{\mathcal{F}^W_{t_0}}(\Omega;X)}=\|\xi^c\|_{L^2_{\mathcal{G}^c_{t_0}}(\mathcal{C}_T;X)}.
\end{equation}
 (Here, the uniqueness is understood in the sense of $\mathbb{P}_{\mathcal W}^T$-equivalence classes.)
  \item [$(ii)$] For every $\varphi(\cdot)\in L^2_{\mathfrak{P}_{\mathbb{P}}^W}((0,T)\times\Omega; X)$, there exists a unique
   $\varphi^c(\cdot)\in L^2_{\mathfrak{P}_{\mathbb{P},\mathcal{W}}^{W,T}}((0,T)\times\mathcal{C}_T; X)$ such that
\begin{equation}\label{yu-9-17-3}
    \varphi(t,\omega)=\varphi^c(t)\circ\mathcal{W}(\omega)\;\;\mbox{for}\;\;\lambda\otimes \mathbb{P}\mbox{-a.e.}\;\;(t,\omega)\in[0,T]\times\Omega.
\end{equation}
     Furthermore,
\begin{equation}\label{yu-9-17-4}
    E_{\mathbb{P}}\int_0^T\|\varphi(t)\|_X^2dt=E_{\mathbb{P}^T_{\mathcal{W}}}\int_0^T\|\varphi^c(t)\|_X^2dt.
\end{equation}
    (Here, the uniqueness is understood in the sense of $\lambda\otimes\mathbb{P}_{\mathcal W}^T$-equivalence classes.) The class $\varphi^c(\cdot)$ admits a representative $\widehat{\varphi}^c(\cdot):[0,T]\times\mathcal{C}_T\to X$ that is predictable with respect to the raw filtration $\{\mathcal{G}_t^{c,o}\}_{t\in[0,T]}$ and satisfies
\begin{equation*}\label{yu-11-6-10}
    \widehat\varphi^c(t,\gamma)=\widehat\varphi^c\left(t,\gamma(\cdot\wedge t)\right)\;\;\mbox{for every}\;\;(t,\gamma)\in[0,T]\times\mathcal{C}_T.
\end{equation*}
    \item [$(iii)$] For every  $\varphi(\cdot)\in C_{\mathfrak{P}_{\mathbb{P}}^W}([0,T];L^2(\Omega; X))$, there exists a unique $\varphi^c(\cdot)\in C_{\mathfrak{P}_{\mathbb{P},\mathcal{W}}^{W,T}}([0,T];L^2(\mathcal{C}_T; X))$ such that, for every $t\in[0,T]$,
\begin{equation}\label{yu-9-17-3-bb}
    \varphi(t,\omega)=\varphi^c(t)\circ\mathcal{W}(\omega)\;\;\mbox{for}\;\; \mathbb{P}\mbox{-a.s.}\;\;\omega\in\Omega.
\end{equation}
    Furthermore,
\begin{equation}\label{yu-9-17-4-bb}
    E_{\mathbb{P}}\|\varphi(t)\|_X^2=E_{\mathbb{P}^T_{\mathcal{W}}}\|\varphi^c(t)\|_X^2\;\;\mbox{for all}\;\;t\in[0,T].
\end{equation}
    (Here, the uniqueness is understood in the sense of $\mathbb{P}_{\mathcal W}^T$-equivalence classes.) The process $\varphi^c(\cdot)$ admits a modification $\widehat{\varphi}^c(\cdot):[0,T]\times\mathcal{C}_T\to X$ that is progressively measurable with respect to $\{\mathcal{G}_t^{c,o}\}_{t\in[0,T]}$ and satisfies
\begin{equation*}\label{yu-11-6-11}
    \widehat\varphi^c(t,\gamma)=\widehat\varphi^c\bigl(t,\gamma(\cdot\wedge t)\bigr)\;\;\mbox{for every}\;\;(t,\gamma)\in[0,T]\times\mathcal C_T.
\end{equation*}
\end{enumerate}
\end{lemma}

\begin{proof}
Define the pullback operator $\mathcal{J}$ on $L^2_{\mathcal{G}^{c,o}_T}(\mathcal{C}_T; X)$
    by
\begin{equation*}\label{yu-9-19-1}
    \mathcal{J}\eta=\eta\circ \mathcal{W}\;\;\mbox{for all}\;\;\eta\in L^2_{\mathcal{G}^{c,o}_T}(\mathcal{C}_T; X).
\end{equation*}
    Since $\mathcal F_T^{W,o}=\mathcal W^{-1}(\mathcal G_T^{c,o})$ (see \eqref{yu-9-17-9}), this composition is $\mathcal{F}_T^{W,o}$-measurable. We next  show that
\begin{equation}\label{yu-9-19-30}
    \mathcal{J}\;\;\mbox{is bijective from}\;\;L^2_{\mathcal{G}^{c,o}_T}(\mathcal{C}_T; X)\;\;\mbox{to}\;\;L^2_{\mathcal{F}^{W,o}_T}(\Omega; X),
\end{equation}
    Indeed, since $\mathbb{P}_{\mathcal W}^T$ is the pushforward of $\mathbb{P}$ under $\mathcal W$, we have
\begin{equation}\label{yu-9-20-1}
    E_{\mathbb{P}}\|\mathcal{J}\eta\|_X^2=E_{\mathbb{P}}\|\eta\circ\mathcal{W}\|_X^2= E_{\mathbb{P}^T_{\mathcal{W}}}\|\eta\|_X^2\;\;\mbox{for all}\;\;\eta\in L^2_{\mathcal{G}^{c,o}_T}(\mathcal{C}_T; X).
\end{equation}
     Applying this identity to the difference of two representatives shows that $\mathcal J$ is well defined on equivalence classes. Thus, $\mathcal J$ is a linear isometry from $L^2_{\mathcal{G}_T^{c,o}}(\mathcal{C}_T;X)$ into $L^2_{\mathcal{F}_T^{W,o}}(\Omega;X)$ and is therefore injective.

To prove surjectivity, let $\xi\in L^2_{\mathcal{F}_T^{W,o}}(\Omega;X)$ and choose an $\mathcal{F}_T^{W,o}$-measurable representative. Since
$\mathcal F_T^{W,o}=\mathcal W^{-1}(\mathcal G_T^{c,o})$, the Doob-Dynkin factorization lemma yields a $\mathcal G_T^{c,o}$-measurable map $\eta:\mathcal C_T\to X$ such that
\begin{equation*}\label{yu-9-20-2}
    \xi=\eta\circ\mathcal{W}\;\;\mathbb{P}\mbox{-a.s}.
\end{equation*}
    By \eqref{yu-9-20-1},
$$
    E_{\mathbb P_{\mathcal W}^T}\|\eta\|_X^2=E_{\mathbb P}\|\xi\|_X^2<\infty.
$$
    Hence $\eta\in L^2_{\mathcal{G}_T^{c,o}}(\mathcal{C}_T;X)$ and $\mathcal{J}\eta=\xi$. Therefore $\mathcal{J}$ is a surjective linear isometry and \eqref{yu-9-19-30} follows. We denote its inverse by $\mathcal{J}^{-1}$.

%
%
%
    Next, we prove that
\begin{equation}\label{yu-9-20-3}
    \mathcal{J}^{-1}(L^2_{\mathcal{F}^{W,o}_t}(\Omega; X))=L^2_{\mathcal{G}^{c,o}_t}(\mathcal{C}_T; X)\;\;\mbox{for all}\;\;t\in[0,T].
\end{equation}
    Fix $t\in[0,T]$. By \eqref{yu-9-17-9}, $\mathcal{F}_t^{W,o}=\mathcal{W}^{-1}(\mathcal{G}_t^{c,o})$. Hence, for every $\eta\in L^2_{\mathcal{G}_t^{c,o}}(\mathcal{C}_T;X)$, its pullback
    $\mathcal{J}\eta=\eta\circ\mathcal{W}$ belongs to $L^2_{\mathcal{F}_t^{W,o}}(\Omega;X)$. Thus,
\begin{equation*}\label{yu-11-6-15}
    L^2_{\mathcal{G}_t^{c,o}}(\mathcal{C}_T;X)\subset\mathcal{J}^{-1}\left(L^2_{\mathcal{F}_t^{W,o}}(\Omega;X)\right).
\end{equation*}
    Conversely, let $\xi\in L^2_{\mathcal{F}_t^{W,o}}(\Omega;X)$. By \eqref{yu-9-17-9} and the Doob-Dynkin factorization lemma, there exists a $\mathcal{G}_t^{c,o}$-measurable map $\eta:\mathcal{C}_T\to X$ such that $\xi=\eta\circ\mathcal{W}$, $\mathbb{P}$-a.s. By \eqref{yu-9-20-1}, we have
\begin{equation*}\label{yu-11-6-16}
    E_{\mathbb{P}_{\mathcal{W}}^T}\|\eta\|_X^2=E_{\mathbb{P}}\|\xi\|_X^2<\infty.
\end{equation*}
    Therefore, $\mathcal{J}^{-1}\xi=\eta\in L^2_{\mathcal{G}_t^{c,o}}(\mathcal{C}_T;X)$.  This establishes the reverse inclusion and completes the proof of \eqref{yu-9-20-3}.

    We now prove assertions $(i)$-$(iii)$ in order. Before doing it, for each $t\in[0,T]$, we define the stopped-path map $\pi_t:\mathcal{C}_T\to\mathcal{C}_T$ by
\begin{equation*}\label{yu-10-1-1}
    \pi_t:\mathcal{C}_T\to \mathcal{C}_T,\;\;\pi_t(\gamma)=\gamma(\cdot\wedge t)\;\;\mbox{for all}\;\;\gamma\in\mathcal{C}_T.
\end{equation*}
    Then
\begin{equation}\label{yu-10-1-3}
    \mathcal{G}_t^{c,o}=\sigma(\pi_t)\;\;\mbox{for all}\;\;t\in[0,T].
\end{equation}
     Indeed, since $W_s^c=W_s^c\circ\pi_t$ for every $s\leq t$, we have $\mathcal G_t^{c,o}\subset\sigma(\pi_t)$. Conversely, since $\mathcal{B}(\mathcal{C}_T)$ is generated by the coordinate maps at times in $D:=\mathbb Q\cap[0,T]$, it follows that
$$
    \sigma(\pi_t)=\sigma\left(W_r^c\circ\pi_t:r\in D\right)=\sigma\left(W_{r\wedge t}^c:r\in D\right)\subset\mathcal{G}_t^{c,o}.
$$
\vskip 5pt
    \emph{The proof of $(i)$.}
    Fix $t_0\in[0,T]$ and let $\xi\in L^2_{\mathcal{F}_{t_0}^W}(\Omega;X)$. By \eqref{yu-10-3-2}, $\xi$ admits an $\mathcal{F}_{t_0}^{W,o}$-measurable version $\widehat\xi$. Set $\xi^c:=\mathcal{J}^{-1}\widehat\xi$. By \eqref{yu-9-20-3},
\begin{equation*}\label{yu-11-6-20}
    \xi^c\in L^2_{\mathcal{G}_{t_0}^{c,o}}(\mathcal{C}_T;X)
    \subset L^2_{\mathcal{G}_{t_0}^{c}}(\mathcal{C}_T;X).
\end{equation*}
By the definition of $\mathcal J$, we have
\begin{equation*}\label{yu-11-6-21}
\xi^c\circ\mathcal W=\widehat\xi=\xi,\;\;\mathbb{P}\mbox{-a.s.}
\end{equation*}
      This identity, together with \eqref{yu-9-20-1}, yields \eqref{yu-9-17-2}.

    To prove uniqueness, let $\eta^c\in L^2_{\mathcal{G}_{t_0}^{c}}(\mathcal{C}_T;X)$ also satisfy \eqref{yu-9-17-1}. Since $\mathbb{P}_{\mathcal{W}}^T$ is the law of $\mathcal{W}$, we have
    \begin{equation*}\label{yu-11-6-22}
    E_{\mathbb{P}_{\mathcal{W}}^T}\|\xi^c-\eta^c\|_X^2=E_{\mathbb{P}}\|\xi^c\circ\mathcal W-\eta^c\circ\mathcal W\|_X^2=0.
\end{equation*}
    Thus, $\xi^c=\eta^c$, $\mathbb{P}_{\mathcal{W}}^T$-a.s.,  which establishes uniqueness and completes the proof of $(i)$.

    \emph{The proof of $(ii)$.}
     Fix an arbitrary $\varphi\in L^2_{\mathfrak{P}_{\mathbb{P}}^W}((0,T)\times\Omega; X)$. For every $n\in\mathbb{N}^+$, define
\begin{equation*}\label{yu-11-6-23}
    \varphi_n(t):=n\int_{(t-1/n)\vee 0}^{t}\varphi(s)ds,
    \;\;t\in[0,T].
\end{equation*}
    Since $\varphi$ is progressively measurable, each $\varphi_n$ is adapted. Moreover, the paths of $\varphi$ are integrable $\mathbb{P}$-a.s. By setting $\varphi_n$ equal to zero on the exceptional $\mathbb{P}$-null set, which belongs to $\mathcal F_0^W$, we obtain a continuous adapted process. Hence, $\varphi_n(\cdot)$ is predictable for each $n\in\mathbb{N}^+$.
Extending $\varphi(\cdot)$ by zero outside $[0,T]$, the continuity of translations in $L^2(\mathbb{R}\times\Omega;X)$ yields
\begin{equation*}\label{yu-11-6-24}
    \varphi_n(\cdot)\to\varphi(\cdot)\;\;\mbox{in}\;\;L^2((0,T)\times\Omega;X)\;\;\mbox{as}\;\;n\to+\infty.
\end{equation*}
     Consequently, there exists a subsequence $\{\varphi_{n_k}(\cdot)\}_{k\in\mathbb{N}^+}$ of
$\{\varphi_{n}(\cdot)\}_{n\in\mathbb{N}^+}$ that converges to $\varphi(\cdot)$, $\lambda\otimes\mathbb{P}$-a.e. Define $\widehat{\varphi}(\cdot)$ as the point-wise limit of this subsequence wherever the limit exists, and set it equal to zero elsewhere. Since each $\varphi_{n_k}(\cdot)$ is predictable and the set on which the subsequence converges is predictable by the Cauchy criterion, $\widehat{\varphi}(\cdot)$ is predictable and satisfies
\begin{equation}\label{yu-9-17-5}
    \varphi(\cdot)=\widehat{\varphi}(\cdot),\;\;\lambda\otimes \mathbb{P}\mbox{-a.e.}
\end{equation}
    By Lemma \ref{yu-lemma-10-3-1}, $\widehat{\varphi}$ admits a $\mbox{Pred}(\mathcal F_T^{W,o})$-measurable representative $\widetilde{\varphi}:[0,T]\times\Omega\to X$. Thus,
\begin{equation}\label{yu-9-17-7}
    \widehat{\varphi}(\cdot)=\widetilde{\varphi}(\cdot),\;\;\lambda\otimes \mathbb{P}\mbox{-a.e.}
\end{equation}

  Let
\begin{equation*}\label{yu-9-17-6-b}
    \mbox{Pred}(\mathcal{G}^{c,o}_T):=\sigma(\{\{0\}\times A,\;(s,t]\times B: A\in\mathcal{G}_0^{c,o},\;B\in\mathcal{G}_s^{c,o},
    \;0\leq s<t\leq T\}),
\end{equation*}
    which is the predictable $\sigma$-algebra associated with the raw filtration $\{\mathcal{G}_t^{c,o}\}_{t\in[0,T]}$ of $\{W^c_t\}_{t\in[0,T]}$.
We now construct a function $\varphi^c(\cdot):[0,T]\times \mathcal{C}_T\to X$ satisfying the following properties:
       \begin{enumerate}
         \item [$(a)$] $\varphi^c$ is $\mbox{Pred}(\mathcal{G}^{c,o}_T)$-measurable;
         \item [$(b)$] $\widetilde{\varphi}(t,\omega)=\varphi^c(t,\mathcal{W}(\omega))$ for $\lambda\otimes \mathbb{P}$-a.e. $(t,\omega)\in[0,T]\times\Omega$.
       \end{enumerate}
     To this end, define
\begin{equation*}\label{yu-11-6-30}
    \Theta:[0,T]\times\Omega\rightarrow[0,T]\times\mathcal{C}_T,\;\;\Theta(t,\omega):=(t,\mathcal{W}(\omega)).
\end{equation*}
         By \eqref{yu-9-17-9}, $\mathcal{F}_s^{W,o}=\mathcal{W}^{-1}(\mathcal{G}_s^{c,o})$ for every $s\in[0,T]$. Moreover, since
\begin{equation*}\label{yu-11-6-31}
    \Theta^{-1}(\{0\}\times B)=\{0\}\times\mathcal{W}^{-1}(B),\;\;
    \Theta^{-1}((s,t]\times B)=(s,t]\times\mathcal{W}^{-1}(B),
\end{equation*}
     the inverse images under $\Theta$ of the generators of $\mbox{Pred}(\mathcal G_T^{c,o})$ are precisely the generators of $\mbox{Pred}(\mathcal F_T^{W,o})$. It follows that
\begin{equation*}\label{yu-11-6-32}
    \mbox{Pred}(\mathcal F_T^{W,o})=\Theta^{-1}\left(\mbox{Pred}(\mathcal G_T^{c,o})\right).
\end{equation*}
     Since $\widetilde{\varphi}(\cdot)$ is $\mbox{Pred}(\mathcal F_T^{W,o})$-measurable, the Doob-Dynkin factorization lemma yields a function $\varphi^c(\cdot):[0,T]\times\mathcal{C}_T\to X$ satisfying properties $(a)$ and $(b)$.
By \eqref{yu-9-17-5}, \eqref{yu-9-17-7}, and property $(b)$, we obtain
\begin{equation*}\label{yu-11-6-33}
    \varphi(t,\omega)=\varphi^c(t,\mathcal W(\omega))
    \;\;\mbox{for}\;\;\lambda\otimes\mathbb{P}\mbox{-a.e.}\;\;(t,\omega)\in[0,T]\times\Omega,
\end{equation*}
     which establishes \eqref{yu-9-17-3}. By property $(a)$, $\varphi^c(\cdot)$ is predictable, and hence progressively measurable, with respect to the raw filtration $\{\mathcal G_t^{c,o}\}_{t\in[0,T]}$.

 By \eqref{yu-9-17-3}, the pushforward identity \eqref{yu-9-16-5}, and Tonelli's theorem, we have
\begin{equation*}\label{yu-9-18-1}
    E_{\mathbb{P}}\int_0^T\|\varphi(t)\|_X^2dt=E_{\mathbb{P}}\int_0^T\|\varphi^c(t,\cdot)\circ\mathcal{W}\|_X^2dt
    =E_{\mathbb{P}^T_{\mathcal{W}}}\int_0^T\|\varphi^c(t)\|_X^2dt,
\end{equation*}
    so \eqref{yu-9-17-4} holds. To establish uniqueness, suppose that $\psi^c(\cdot)$ also satisfies \eqref{yu-9-17-3}. Applying the pushforward identity \eqref{yu-9-16-5}, we obtain
\begin{equation*}\label{yu-11-6-34}
   E_{\mathbb{P}_{\mathcal{W}}^T}\int_0^T\|\varphi^c(t)-\psi^c(t)\|_X^2dt=E_{\mathbb{P}}\int_0^T
   \|\varphi^c(t,\mathcal{W}(\omega))-\psi^c(t,\mathcal{W}(\omega))\|_X^2dt=0.
\end{equation*}
     Thus, $\varphi^c(\cdot)=\psi^c(\cdot)$, $\lambda\otimes\mathbb{P}_{\mathcal W}^T$-a.e.

We now show that the predictable representative $\varphi^c(\cdot)$ constructed in $(a)$ and $(b)$ is non-anticipative. Define the continuous map
\begin{equation*}\label{yu-10-1-2}
    \Upsilon:[0,T]\times \mathcal{C}_T\to [0,T]\times \mathcal{C}_T,\;\;\Upsilon(t,\gamma):=(t,\pi_t(\gamma))
    \;\;\mbox{for all}\;\;(t,\gamma)\in[0,T]\times \mathcal{C}_T.
\end{equation*}
     Let $0\leq s<t\leq T$ and $A\in\mathcal{G}_s^{c,o}$. By \eqref{yu-10-1-3}, there exists some $B\in\mathcal{B}(\mathcal{C}_T)$ such that $A=\pi_s^{-1}(B)$. Since $\pi_s\circ\pi_r=\pi_s$ for $r\in(s,t]$, we have
\begin{equation*}\label{yu-11-6-35}
    \Upsilon^{-1}\left((s,t]\times A\right)=(s,t]\times A.
\end{equation*}
    Similarly, we can show that, for every $A\in\mathcal G_0^{c,o}$,
\begin{equation*}\label{yu-11-6-36}
    \Upsilon^{-1}(\{0\}\times A)=\{0\}\times A.
\end{equation*}
     Thus, each generator of $\mbox{Pred}(\mathcal{G}_T^{c,o})$ is the inverse image under $\Upsilon$ of a Borel set. Consequently,
\begin{equation*}\label{yu-11-6-37}
    \mbox{Pred}(\mathcal{G}_T^{c,o})\subset\sigma(\Upsilon).
\end{equation*}
     Since $X$ is separable, the Doob-Dynkin factorization lemma yields a Borel measurable function $F:[0,T]\times\mathcal{C}_T\to X$ such that
\begin{equation*}\label{yu-11-6-38}
    \varphi^c(t,\gamma)=F(t,\pi_t(\gamma))
    \;\;\mbox{for all}\;\;(t,\gamma)\in[0,T]\times\mathcal{C}_T.
\end{equation*}
     Therefore, using the identity $\pi_t\circ\pi_t=\pi_t$, we obtain
\begin{equation*}\label{yu-11-6-39}
    \varphi^c(t,\pi_t(\gamma))=F\left(t,\pi_t(\pi_t(\gamma))\right)=F(t,\pi_t\gamma)=\varphi^c(t,\gamma)
\end{equation*}
for every $(t,\gamma)\in[0,T]\times\mathcal{C}_T$.   This completes the proof of $(ii)$.

\vskip 5pt
     \emph{The proof of $(iii)$.}  Fix an arbitrary $\varphi\in C_{\mathfrak{P}_{\mathbb{P}}^W}([0,T];L^2(\Omega; X))$.
For each $t\in [0,T]$, $\varphi(t)$ is $\mathcal{F}^W_t$-measurable. By \eqref{yu-10-3-2}, it admits an $\mathcal{F}_t^{W,o}$-measurable version $\widetilde\varphi(t)$. Define
\begin{equation}\label{yu-9-20-11}
    \widehat{\varphi}(t,\cdot)=\mathcal{J}^{-1}\widetilde{\varphi}(t,\cdot).
\end{equation}
     By \eqref{yu-9-20-3}, $\widehat{\varphi}(t)\in L^2_{\mathcal{G}_t^{c,o}}(\mathcal{C}_T;X)$. By the definition of $\mathcal{J}$, we have, for every $t\in[0,T]$,
\begin{equation}\label{yu-9-20-9}
    \varphi(t,\cdot)=\widehat{\varphi}(t,\mathcal{W}(\cdot)),\;\;\mathbb{P}\mbox{-a.s.}
\end{equation}
    Moreover, by \eqref{yu-9-20-1}, we have
\begin{equation}\label{yu-9-20-12}
    E_{\mathbb{P}^T_{\mathcal{W}}}\|\widehat{\varphi}(t)\|_X^2=E_{\mathbb{P}}\|\varphi(t)\|_X^2
    \;\;\mbox{for all}\;\;t\in[0,T],
\end{equation}
   and
\begin{equation}\label{yu-9-20-13}
    E_{\mathbb{P}^T_{\mathcal{W}}}\|\widehat{\varphi}(t)-\widehat{\varphi}(s)\|_X^2
    =E_{\mathbb{P}}\|\varphi(t)-\varphi(s)\|_X^2
    \;\;\mbox{for all}\;\;s, t\in[0,T].
\end{equation}
     Since $\varphi$ is continuous as an $L^2(\Omega;X)$-valued function, \eqref{yu-9-20-13} implies that $\widehat{\varphi}$ is continuous as an $L^2(\mathcal{C}_T;X)$-valued function. Furthermore, by \eqref{yu-9-20-11}, $\widehat{\varphi}(t)$ is $\mathcal{G}_t^{c,o}$-measurable for each $t\in[0,T]$. Hence,
\begin{equation*}\label{yu-11-6-40}
    \widehat{\varphi}\in C_{\mathfrak{P}_{\mathbb{P},\mathcal{W}}^{W,T}}([0,T];L^2(\mathcal C_T;X)).
\end{equation*}
     Setting $\varphi^c(\cdot):=\widehat{\varphi}(\cdot)$, we obtain \eqref{yu-9-17-3-bb} and \eqref{yu-9-17-4-bb} from \eqref{yu-9-20-9} and \eqref{yu-9-20-12}, respectively.
To prove uniqueness, suppose that $\psi^c(\cdot)$ also satisfies \eqref{yu-9-17-3-bb}. For each $t\in[0,T]$, the isometry of $\mathcal{J}$ gives
\begin{equation*}
    \|\varphi^c(t)-\psi^c(t)\|_{L^2(\mathcal{C}_T;X)}=\|\mathcal{J}\varphi^c(t)-\mathcal{J}\psi^c(t)\|_{L^2(\Omega;X)}=0.
\end{equation*}
Thus, $\varphi^c(t)$ is unique in $L^2(\mathcal{C}_T;X)$ for every $t\in[0,T]$.

    We now show that $\varphi^c(\cdot)$ admits a progressively measurable and non-anticipative representative with respect to the raw filtration ${\mathcal G_t^{c,o}}_{t\in[0,T]}$. Applying Lemma \ref{yu-lemma-9-22-1} on the canonical Wiener space with $T_0=0$ and $T_1=T$, we obtain a progressively measurable process $\widehat\varphi^c(\cdot)$ satisfying, for every $t\in[0,T]$,
\begin{equation*}\label{yu-11-6-41}
    \widehat\varphi^c(t,\cdot)=\varphi^c(t,\cdot),\;\;\mathbb{P}_{\mathcal{W}}^T\mbox{-a.s.}
\end{equation*}
    In particular, $\widehat\varphi^c$ is jointly measurable.

    To verify its non-anticipativity, fix $t\in[0,T]$. Since $\widehat{\varphi}^c(t,\cdot)$ is $\mathcal{G}_t^{c,o}$-measurable and $\mathcal{G}_t^{c,o}=\sigma(\pi_t)$, the Doob-Dynkin factorization lemma yields a Borel measurable map $g_t:\mathcal{C}_T\to X$ such that
\begin{equation*}\label{yu-11-6-42}
    \widehat{\varphi}^c(t,\gamma)=g_t(\pi_t(\gamma))
    \;\;\mbox{for all}\;\;\gamma\in\mathcal{C}_T.
\end{equation*}
    Since $\pi_t\circ\pi_t=\pi_t$,  we obtain
\begin{equation*}\label{yu-11-6-43}
    \widehat\varphi^c(t,\pi_t(\gamma))=g_t(\pi_t(\pi_t(\gamma)))=g_t(\pi_t\gamma)=\widehat\varphi^c(t,\gamma)
\end{equation*}
    for all $(t,\gamma)\in[0,T]\times\mathcal{C}_T$.   This completes the proof of $(iii)$.
\end{proof}

\begin{lemma}\label{yu-corollary-9-20-1}
    Suppose that $\Phi\in L^2_{\mathfrak{P}_{\mathbb{P}}^{W}}((0,T)\times\Omega;\mathcal{L}_2(K_Q;H))$ and $\Phi^c\in L^2_{\mathfrak{P}_{\mathbb{P},\mathcal{W}}^{W,T}}((0,T)\times \mathcal{C}_T;\mathcal{L}_2(K_Q;H))$ satisfy
\begin{equation}\label{yu-9-21-30}
    \Phi^c\circ\mathcal{W}=\Phi,\;\;\lambda\otimes\mathbb{P}\mbox{-a.e.}\;\;\mbox{on}\;\;[0,T]\times\Omega.
\end{equation}
    Then
\begin{equation}\label{yu-9-20-15}
    \int_0^t\Phi^c(s)dW^c(s)\circ\mathcal{W}=\int_0^t\Phi(s)dW(s)\;\;\mbox{for all}\;\;t\in[0,T],\;\;\mathbb{P}\mbox{-a.s}.
\end{equation}
\end{lemma}
\begin{proof}
      It is well known that there exists a sequence of elementary processes $\{\Phi_k\}_{k\in\mathbb{N}^+}$ of the following form:
\begin{equation*}\label{yu-9-21-1}
    \Phi_k(t):=\sum_{j=0}^{n_k-1}\xi_{j,k}I_{(t^k_j,t^k_{j+1}]}(t)\;\;\mbox{for all}\;\;t\in[0,T]
\end{equation*}
    such that
\begin{equation}\label{yu-9-21-2}
    E_{\mathbb{P}}\int_0^T\| \Phi_k(t)-\Phi(t)\|^2_{\mathcal{L}_2(K_Q;H)}dt\to 0\;\;\mbox{as}\;\;k\to+\infty,
\end{equation}
       where $\xi_{j,k}\in L^2_{\mathcal{F}^W_{t_j^k}}(\Omega;\mathcal{L}_2(K_Q;H))$
and $0=t^k_0<t^k_1<\cdots<t^k_{n_k}=T$. Here, we choose the random coefficients $\{\xi_{j,k}\}_{k\in\mathbb{N}^+, j\in\{0,1,\ldots,n_k-1\}}$ to take values in finite-dimensional spaces spanned by restrictions to $K_Q$ of finite-rank bounded operators from $K$ to $H$. We use the corresponding operators on $K$ when applying these coefficients to the $K$-valued Wiener increments in the elementary stochastic integral. Such restrictions form a dense subspace of $\mathcal{L}_2(K_Q;H)$, as can be seen by expanding operators with respect to an eigenbasis of $Q$ and an orthonormal basis of $H$. Therefore, finite-dimensional orthogonal projections yield the required approximation while preserving the measurability of the coefficients.

By the definition of the It\^{o} integral, we have
\begin{equation*}\label{yu-9-21-3}
    \int_0^t\Phi_k(s)dW_s=\sum_{j=0}^{n_k-1}\xi_{j,k}(W_{t\wedge t^k_{j+1}}-W_{t\wedge t^k_j})\;\;\mbox{for all}\;\;t\in[0,T].
\end{equation*}
    Moreover, by the It\^{o} isometry formula, for each $t\in[0,T]$,
\begin{equation*}\label{yu-9-21-4}
\int_0^t\Phi_k(s)dW_s\to \int_0^t\Phi(s)dW_s\;\;\mbox{in}\;\;L^2_{\mathcal{F}^W_{t}}(\Omega;H)\;\;\mbox{as}\;\;k\to+\infty.
\end{equation*}
     By $(i)$ in Lemma \ref{yu-lemma-9-16-1} (applied with $\mathcal{L}_2(K_Q;H)$ in place of $X$), for each $k\in\mathbb{N}^+$ and $j\in \{0,1,\ldots,n_k-1\}$, there exists $\xi^c_{j,k}\in L^2_{\mathcal{G}^c_{t^k_j}}(\mathcal{C}_T;\mathcal{L}_2(K_Q;H))$ such that
\begin{equation}\label{yu-9-21-5}
    \xi_{j,k}^c\circ\mathcal{W}=\xi_{j,k}\;\;\mbox{and}\;\;E_{\mathbb{P}^T_{\mathcal{W}}}\|\xi_{j,k}^c\|_{\mathcal{L}_2(K_Q;H)}^2
    =E_{\mathbb{P}}\|\xi_{j,k}\|^2_{\mathcal{L}_2(K_Q;H)}.
\end{equation}
         Here, we choose these canonical coefficients to take values in the same finite-dimensional operator spaces as the corresponding original coefficients. For each $k\in\mathbb{N}^+$, define $\Phi_k^c$ by
\begin{equation*}\label{yu-9-21-6}
    \Phi^c_k(t):=\sum_{j=0}^{n_k-1}\xi^c_{j,k}I_{(t^k_j,t^k_{j+1}]}(t)\;\;\mbox{for all}\;\;t\in[0,T].
\end{equation*}
     By \eqref{yu-9-21-5}, we have, $\mathbb{P}$-a.s.,
\begin{equation}\label{yu-9-21-7}
    \Phi^c_k(t)\circ\mathcal{W}=\Phi_k(t)\;\;\mbox{for all}\;\;t\in[0,T].
\end{equation}
    It follows from \eqref{yu-9-16-6} and the elementary stochastic integral formula that, $\mathbb{P}$-a.s.,
\begin{equation}\label{yu-9-21-8}
    \int_0^t\Phi^c_k(s)dW^c_s\circ\mathcal{W}=\int_0^t\Phi_k(s)dW_s\;\;\mbox{for all}\;\;t\in[0,T].
\end{equation}
    We next show that
 \begin{equation}\label{yu-9-21-9}
    \lim_{k\to+\infty}E_{\mathbb{P}^T_{\mathcal{W}}}\int_0^T\|\Phi_k^c(t)-\Phi^c(t)\|_{\mathcal{L}_2(K_Q;H)}^2dt=0.
\end{equation}
     Indeed, by the pushforward identity \eqref{yu-9-16-5}, together with \eqref{yu-9-21-30}, \eqref{yu-9-21-2} and \eqref{yu-9-21-7}, we obtain
\begin{eqnarray*}\label{yu-9-21-10}
\lim_{k\to+\infty}E_{\mathbb{P}^T_{\mathcal{W}}}\int_0^T\|\Phi_k^c(t)-\Phi^c(t)\|_{\mathcal{L}_2(K_Q;H)}^2dt
=\lim_{k\to+\infty}E_{\mathbb{P}}\int_0^T\|(\Phi^c_k(t)-\Phi^c(t))\circ\mathcal{W}\|_{\mathcal{L}_2(K_Q;H)}^2dt\nonumber\\
=\lim_{k\to+\infty}E_{\mathbb{P}}\int_0^T\|\Phi_k(t)-\Phi(t)\|_{\mathcal{L}_2(K_Q;H)}^2dt=0.
\end{eqnarray*}
    Thus, \eqref{yu-9-21-9} follows.
   %
    By \eqref{yu-9-21-9} and the Burkholder-Davis-Gundy inequality, we have
\begin{equation*}\label{yu-9-21-10-bb}
        E_{\mathbb{P}_{\mathcal{W}}^T}\sup_{t\in[0,T]}\left\|\int_0^t\left(\Phi_k^c(s)-\Phi^c(s)\right)dW_s^c\right\|_H^2\to 0
    \;\;\mbox{as}\;\;k\to\infty.
\end{equation*}
      Similarly, by \eqref{yu-9-21-2} and the Burkholder-Davis-Gundy inequality, we obtain
\begin{equation*}\label{yu-9-21-10-bbbb}
    E_{\mathbb{P}}\sup_{t\in[0,T]}\left\|\int_0^t\left(\Phi_k(s)-\Phi(s)\right)dW_s\right\|_H^2\to 0\;\;\mbox{as}\;\;k\to\infty.
\end{equation*}
    Thus, by the pushforward identity \eqref{yu-9-16-5} and \eqref{yu-9-21-8}, we obtain
\begin{eqnarray*}\label{yu-11-8-0-bb}
    &\;&E_{\mathbb{P}}\sup_{t\in[0,T]}\left\|\left(\int_0^t\Phi^c(s)\,dW_s^c\right)\circ\mathcal W-\int_0^t\Phi(s)dW_s\right\|_H^2\nonumber\\
    &\leq&2E_{\mathbb{P}_{\mathcal{W}}^T}\sup_{t\in[0,T]}\left\|\int_0^t\left(\Phi^c(s)-\Phi_k^c(s)\right)dW_s^c\right\|_H^2+
    2E_{\mathbb{P}}\sup_{t\in[0,T]}\left\|\int_0^t\left(\Phi_k(s)-\Phi(s)\right)dW_s\right\|_H^2
    \to 0
\end{eqnarray*}
    as $k\to +\infty$. Consequently, $\mathbb{P}$-a.s.,
$$
    \left(\int_0^t\Phi^c(s)dW_s^c\right)\circ\mathcal{W}=\int_0^t\Phi(s)dW_s
    \;\;\mbox{for all}\;\;t\in[0,T].
$$
     Hence, \eqref{yu-9-20-15} holds, and the proof is complete.
\end{proof}
\section{Invariance of observability under transfer to canonical Wiener space}\label{yu-sec-11-17-1}

In this section, we establish the invariance of observability under the transfer to the canonical Wiener space.

\begin{theorem}\label{yu-theorem-9-21-13-b}
       Let $0\leq T_0<T_1\leq T$ and $M>0$.  Then the system $[A,B,C,D,\mathfrak{P}_{\mathbb{P}}^{W}]_{[T_0,T_1]}$  is exactly observable with observability constant $M$ if and only if the system $[A,B,C,D,\mathfrak{P}_{\mathbb{P},\mathcal{W}}^{W,T}]_{[T_0,T_1]}$  is exactly observable with the same observability constant $M$. Here, the filtered probability space $\mathfrak{P}_{\mathbb{P},\mathcal{W}}^{W,T}$ is defined by
    \eqref{yu-10-15-bbb-111}.
\end{theorem}

\begin{proof}
  We first prove the necessity. Suppose that $[A,B,C,D,\mathfrak{P}_{\mathbb{P}}^{W}]_{[T_0,T_1]}$
  is exactly observable with observability constant $M$. Fix $\xi^c_{1}\in L^2_{\mathcal{G}^c_{T_1}}(\mathcal{C}_T;H)$ arbitrarily.
   Since $\mathcal{G}^c_{T_1}=\mathcal{G}^{c,o}_{T_1}\bigvee\mathcal{N}^T_{\mathbb{P}^T_{\mathcal{W}}}$,  there exists
     $\widetilde{\xi}^c_1\in L^2_{\mathcal{G}^{c,o}_{T_1}}(\mathcal{C}_T;H)$ such that
\begin{equation}\label{yu-9-21-39}
\xi^c_1=\widetilde{\xi}^c_1,\;\;\mathbb{P}_{\mathcal{W}}^T\mbox{-a.s.}
\end{equation}
    Define
\begin{equation}\label{yu-9-21-40}
    \xi_1:=\widetilde{\xi}_1^c\circ\mathcal{W}.
\end{equation}
    By \eqref{yu-9-16-6}, \eqref{yu-9-16-5} and \eqref{yu-9-17-9}, we have
\begin{equation*}\label{yu-9-26-1}
    \xi_1\in L^2_{\mathcal{F}^{W,o}_{T_1}}(\Omega;H) \subset L^2_{\mathcal{F}^W_{T_1}}(\Omega;H)\;\;\mbox{and}\;\;E_{\mathbb{P}}\|\xi_1\|^2_H=E_{\mathbb{P}_{\mathcal{W}}^T}\|\xi_1^c\|_H^2.
\end{equation*}
    Let $(y(\cdot),Y(\cdot)):=(y(\cdot;\xi_1),Y(\cdot;\xi_1))_{\mathfrak{P}_{\mathbb{P}}^W}$. Then
$$
    (y(\cdot),Y(\cdot))\in
    C_{\mathfrak{P}_{\mathbb{P}}^W}([0,T_1];L^2(\Omega;H))\times L^2_{\mathfrak{P}_{\mathbb{P}}^W}(0,T_1;L^2(\Omega;\mathcal{L}_2(K_Q;H))),
$$
    and
\begin{equation}\label{yu-9-26-3}
    y(t)=e^{A(T_1-t)}\xi_1-\int_t^{T_1}e^{A(s-t)}BY(s)ds-\int_t^{T_1}e^{A(s-t)}Y(s)dW_s \;\;\mathbb{P}\mbox{-a.s.}\;\;\mbox{for all}\;\;t\in[0,T_1].
\end{equation}
    By our assumption, we have
\begin{equation}\label{yu-9-26-2}
    E_{\mathbb{P}}\|y(T_0)\|_H^2\leq ME_{\mathbb{P}}\int_{T_0}^{T_1}\|Cy(s)+DY(s)\|_U^2ds.
\end{equation}
      We extend $y(\cdot)$ constantly and $Y(\cdot)$ by zero from $T_1$ to $T$, and then apply assertions $(iii)$ and $(ii)$ of Lemma \ref{yu-lemma-9-16-1}, respectively, before restricting the resulting processes to $[0,T_1]$. Consequently, there exist $y^c\in C_{\mathfrak{P}_{\mathbb{P},\mathcal{W}}^{W,T}}([0,T_1];L^2(\mathcal{C}_T;H))$ and
$Y^c\in L^2_{\mathfrak{P}_{\mathbb{P},\mathcal{W}}^{W,T}}(0,T_1;L^2(\mathcal{C}_T;\mathcal{L}_2(K_Q;H)))$ such that
\begin{equation}\label{yu-9-26-4}
    y^c(t)\circ\mathcal{W}=y(t)\;\;\mathbb{P}\mbox{-a.s.}\;\;\mbox{for all}\;\;t\in[0,T_1],
\end{equation}
    and
\begin{equation}\label{yu-9-26-5}
    Y^c\circ\mathcal{W}=Y\;\;\lambda\otimes\mathbb{P}\mbox{-a.e. on}\;\;[0,T_1]\times\Omega.
\end{equation}
     (Here, we use $\mathcal{L}_2(K_Q;H)$ as the state space $X$ when applying assertion $(ii)$ in Lemma \ref{yu-lemma-9-16-1} to $Y(\cdot)$.)
It follows from \eqref{yu-9-21-39}, \eqref{yu-9-21-40}, \eqref{yu-9-26-3}, \eqref{yu-9-26-4}, \eqref{yu-9-26-5} and Lemma \ref{yu-corollary-9-20-1} that
\begin{equation*}\label{yu-9-26-6}
    y^c(t)=e^{A(T_1-t)}\xi^c_1-\int_t^{T_1}e^{A(s-t)}BY^c(s)ds-\int_t^{T_1}e^{A(s-t)}Y^c(s)dW^c_s\;\;\mathbb{P}^T_{\mathcal{W}}\mbox{-a.s.}\;\;\mbox{for all}\;\;t\in[0,T_1].
\end{equation*}
     Moreover, by \eqref{yu-9-16-6}, \eqref{yu-9-16-5}, \eqref{yu-9-26-4} and \eqref{yu-9-26-5}, we have, for all $t\in[0,T_1]$,
\begin{equation}\label{yu-9-26-7}
    E_{\mathbb{P}_{\mathcal{W}}^T}\|y^c(t)\|_H^2=E_{\mathbb{P}}\|y(t)\|_H^2
\end{equation}
   and
\begin{equation}\label{yu-9-26-8}
    E_{\mathbb{P}_{\mathcal{W}}^T}\int_t^{T_1}\|Cy^c(s)+DY^c(s)\|_{U}^2ds=E_{\mathbb{P}}\int_t^{T_1}\|Cy(s)+DY(s)\|_{U}^2ds.
\end{equation}
    By \eqref{yu-9-16-5} and \eqref{yu-9-26-4}, $y^c(\cdot)$ and $y(\cdot)$ have the same finite-dimensional distributions. Since $y^c(\cdot)$ is mean-square continuous, Remark \ref{yu-remark-7-18-1} provides an adapted modification in $L^2(\mathcal{C}_T,\mathbb{P}_{\mathcal{W}}^T;C([0,T_1];H))$, which we continue to denote by $y^c(\cdot)$. The pair $(y^c(\cdot),Y^c(\cdot))$ satisfies the canonical mild equation with terminal datum $\xi_1^c$. Hence, by uniqueness f the mild solution to the linear BSDE, we have 
$$
(y^c(\cdot),Y^c(\cdot))
=
\left(y(\cdot;\xi_1^c),Y(\cdot;\xi_1^c)\right)_
{\mathfrak{P}_{\mathbb{P},\mathcal{W}}^{W,T}}.
$$
Taking $t=T_0$ in \eqref{yu-9-26-7} and \eqref{yu-9-26-8} and applying \eqref{yu-9-26-2}, we obtain
\begin{equation*}\label{yu-9-26-9}
    E_{\mathbb{P}_{\mathcal{W}}^T}\|y^c(T_0)\|_H^2\leq M E_{\mathbb{P}_{\mathcal{W}}^T}\int_{T_0}^{T_1}\|Cy^c(s)+DY^c(s)\|_{U}^2ds.
\end{equation*}
    Therefore, by the arbitrariness of $\xi_1^c$, we obtain that $[A,B,C,D,\mathfrak{P}_{\mathbb{P},\mathcal{W}}^{W,T}]_{[T_0,T_1]}$ is exactly observable with observability constant $M$. This proves the necessity.

We next prove the sufficiency. Suppose that $[A,B,C,D,\mathfrak{P}_{\mathbb{P},\mathcal{W}}^{W,T}]_{[T_0,T_1]}$ is exactly observable with observability constant $M$. Let $\xi_1\in L^2_{\mathcal{F}^W_{T_1}}(\Omega;H)$ be arbitrary. By $(i)$ in Lemma \ref{yu-lemma-9-16-1}, there exists a unique $\xi^c_1\in L^2_{\mathcal{G}^{c}_{T_1}}(\mathcal{C}_T;H)$ such that
\begin{equation*}\label{yu-9-22-12}
    \xi^c_1\circ\mathcal{W}=\xi_1\;\;\mathbb{P}\mbox{-a.s.},\;\;\mbox{and}\;\; E_{\mathbb{P}^T_{\mathcal{W}}}\|\xi^c_1\|_H^2=E_{\mathbb{P}}\|\xi_1\|_H^2.
\end{equation*}
    Let $(\widetilde{y}^c(\cdot),\widetilde{Y}^c(\cdot)):=(y(\cdot;\xi_1^c),Y(\cdot;\xi_1^c))_{\mathfrak{P}_{\mathbb{P},\mathcal{W}}^{W,T}}$. Then
    $(\widetilde{y}^c(\cdot),\widetilde{Y}^c(\cdot))$ satisfies that
\begin{equation}\label{yu-9-26-10}
\widetilde{y}^c(t)=e^{A(T_1-t)}\xi^c_1-\int_t^{T_1}e^{A(s-t)}B\widetilde{Y}^c(s)ds-\int_t^{T_1}e^{A(s-t)}\widetilde{Y}^c(s)dW^c_s\;\;
\mathbb{P}^T_{\mathcal{W}}\mbox{-a.s.}\;\;\mbox{for all}\;\;t\in[0,T_1].
\end{equation}
     Since $[A,B,C,D,\mathfrak{P}_{\mathbb{P},\mathcal{W}}^{W,T}]_{[T_0,T_1]}$ is exactly observable with observability constant $M$, we have
     \begin{equation}\label{yu-9-26-10-bb}
    E_{\mathbb{P}_{\mathcal{W}}^T}\|\widetilde{y}^c(T_0)\|_H^2\leq M E_{\mathbb{P}_{\mathcal{W}}^T}\int_{T_0}^{T_1}\|C\widetilde{y}^c(s)+D\widetilde{Y}^c(s)\|_{U}^2ds.
\end{equation}
   By Lemma \ref{yu-lemma-9-22-1}, applied on $\mathfrak{P}_{\mathbb{P},\mathcal{W}}^{W,T}$ with $X=H$, there exists a process $\widehat{y}^c\in C([T_0,T_1];L^2(\mathcal{C}_T;H))$ that is progressively measurable with respect to $\{\mathcal{G}^{c,o}_t\}_{t\in[0,T]}$ and satisfies
\begin{equation}\label{yu-9-23-24}
    \widehat{y}^c(t)=\widetilde{y}^c(t)\;\;\mathbb{P}^T_{\mathcal{W}}\mbox{-a.s.}\;\;\mbox{for every}\;\;t\in[T_0,T_1].
\end{equation}
        Moreover, since $\widetilde{Y}^c\in L^2_{\mathfrak{P}_{\mathbb{P},\mathcal{W}}^{W,T}}((T_0,T_1)\times\mathcal{C}_T;\mathcal{L}_2(K_Q;H))$, the same argument used in the proof of assertion $(ii)$ of Lemma \ref{yu-lemma-9-16-1}, now applied on the canonical probability space, yields a process
$\widehat{Y}^c\in L^2((T_0,T_1)\times\mathcal{C}_T;\mathcal{L}_2(K_Q;H))$ that is predictable, and hence progressively measurable, with respect to $\{\mathcal{G}^{c,o}_t\}_{t\in[0,T]}$  and satisfies
\begin{equation}\label{yu-9-23-25}
    \widehat{Y}^c=\widetilde{Y}^c\;\;\lambda\otimes\mathbb{P}^T_{\mathcal{W}}\mbox{-a.e.}
\end{equation}
    By \eqref{yu-9-26-10-bb}, \eqref{yu-9-23-24} and \eqref{yu-9-23-25}, we obtain
\begin{equation}\label{yu-11-9-1}
    E_{\mathbb{P}_{\mathcal{W}}^T}\|\widehat{y}^c(T_0)\|_H^2\leq M E_{\mathbb{P}_{\mathcal{W}}^T}\int_{T_0}^{T_1}\|C\widehat{y}^c(s)+D\widehat{Y}^c(s)\|_{U}^2ds.
\end{equation}
     Define
\begin{equation}\label{yu-9-23-26}
    y(t):=\widehat{y}^c(t)\circ\mathcal{W}\;\;\mbox{for each}\;\;t\in[T_0,T_1]\;\;\mbox{and}\;\;
    Y(\cdot):=\widehat{Y}^c(\cdot)\circ \mathcal{W}.
\end{equation}
           By \eqref{yu-9-17-9}, the raw progressive measurability of $\widehat{y}^c(\cdot)$ and $\widehat Y^c(\cdot)$ implies that $y(\cdot)$ and
     $Y(\cdot)$ are progressively measurable with respect to $\{\mathcal{F}_t^{W,o}\}_{t\in[T_0,T_1]}$. Moreover, by \eqref{yu-9-16-5},
     \eqref{yu-9-26-10} and Lemma \ref{yu-corollary-9-20-1}, we have
\begin{equation*}\label{yu-9-23-27}
    y\in C_{\mathfrak{P}_{\mathbb{P}}^W}([T_0,T_1];L^2(\Omega;H))\;\;\mbox{and}\;\;Y(\cdot)\in L^2_{\mathfrak{P}_{\mathbb{P}}^W}((T_0,T_1)\times\Omega;\mathcal{L}_2(K_Q;H)),
\end{equation*}
    and
\begin{equation*}\label{yu-11-9-2}
    y(t)=e^{A(T_1-t)}\xi_1-\int_t^{T_1}e^{A(s-t)}BY(s)ds-\int_t^{T_1}e^{A(s-t)}Y(s)dW_s \;\;\mathbb{P}\mbox{-a.s.}\;\;\mbox{for all}\;\;t\in[T_0,T_1].
\end{equation*}
   By \eqref{yu-9-16-5}, \eqref{yu-9-23-24}, and \eqref{yu-9-23-26}, $y(\cdot)$ has the same finite-dimensional distributions on $[T_0,T_1]$ as the canonical state $\widetilde y^c(\cdot)$. As in the first part of the proof, $y(\cdot)$ therefore admits an adapted continuous modification with square-integrable supremum. Applying uniqueness on $[T_0,T_1]$ to this modification and $Y(\cdot)$ in the preceding mild equation, we obtain
\begin{equation}\label{yu-11-9-3}
    (y(\cdot),Y(\cdot))=(y(\cdot;\xi_1),Y(\cdot;\xi_1))_{\mathfrak{P}_{\mathbb{P}}^W}|_{[T_0,T_1]}.
\end{equation}
    It remains to transfer the observability estimate \eqref{yu-11-9-1} to the original space. By \eqref{yu-9-16-5} and \eqref{yu-9-23-26}, the pullback preserves both sides of that estimate:
\begin{equation*}\label{yu-9-23-28}
    E_{\mathbb{P}}\|y(t)\|_H^2=E_{\mathbb{P}^T_{\mathcal{W}}}\|\widehat{y}^c(t)\|_H^2 \;\;\mbox{for all}\;\;t\in[T_0,T_1]
\end{equation*}
    and
\begin{equation*}\label{yu-9-26-11}
    E_{\mathbb{P}}\int_{T_0}^{T_1}\|Cy(s)+DY(s)\|_U^2ds = E_{\mathbb{P}_{\mathcal{W}}^T}\int_{T_0}^{T_1}\|C\widehat{y}^c(s)+D\widehat{Y}^c(s)\|_{U}^2ds.
\end{equation*}
         These, together with  \eqref{yu-11-9-1}, \eqref{yu-11-9-3} and the arbitrariness of $\xi_1$, imply that  $[A,B,C,D,\mathfrak{P}_{\mathbb{P}}^W]_{[T_0,T_1]}$ is exactly observable  with observability constant $M$. This proves the sufficiency and completes the proof.
\end{proof}

\section{Shift invariance on the canonical Wiener space}\label{yu-sec-11-17-2}

Fix $T>0$ and $t_0\in (0,T)$. After shifting the time origin to $t_0$, the original filtration still contains the Wiener process history up to time $t_0$, whereas the natural filtration of the shifted Wiener process contains only the subsequent increments. This distinction raises two questions. If the terminal datum depends only on the increments after $t_0$, how does conditioning on the past affect the two components of the mild solution? More generally, what is the relationship between exact observability on $[t_0,T]$ and exact observability on the conditional probability spaces?

To formulate these questions precisely, define the shifted coordinate process $\{\widehat W^{c,t_0}_t\}_{t\in[0,T-t_0]}$ on the canonical Wiener space by
\begin{equation*}\label{yu-9-15-2}
    \widehat{W}^{c,t_0}_t
    :=
    W^c_{t+t_0}-W^c_{t_0}
    \;\;\mbox{for all}\;\; t\in[0,T-t_0]\;\;\mbox{and}\;\;\widehat{W}^{c,t_0}:=\{\widehat{W}_{s}^{c,t_0}\}_{s\in[0,T-t_0]}.
\end{equation*}
    Then $\widehat{W}^{c,t_0}$ is a $K$-valued $Q$-Wiener process with respect to the shifted filtration $\{\mathcal{G}_{t_0+t}^c\}_{t\in[0,T-t_0]}$, and it is independent of $\mathcal{G}_{t_0}^{c,o}$.
    Moreover,
\begin{equation*}\label{yu-9-15-3}
    \mathcal{G}^{c,o}_T=
    \mathcal{G}^{c,o}_{t_0}
    \bigvee
    \sigma(\{\widehat{W}^{c,t_0}_t\}_{t\in[0,T-t_0]}).
\end{equation*}
    Since $\mathcal{G}^c_T$ is the completion of $\mathcal{G}^{c,o}_T$ with respect to $\mathbb{P}_{\mathcal{W}}^T$,
\begin{equation}\label{yu-9-15-4}
    \mathcal{G}^c_T=\mathcal{G}^{c,o}_{t_0}\bigvee\sigma(\{\widehat{W}^{c,t_0}_t\}_{t\in[0,T-t_0]})\bigvee\mathcal{N}_{\mathbb{P}_{\mathcal{W}}^T}^T.
\end{equation}
    Let $\varrho_{t_0}:\mathcal{C}_T\to C_0([0,t_0];K)$ be the restriction map defined by
    $\varrho_{t_0}(\gamma):=\gamma|_{[0,t_0]}$. Then $\mathcal{G}^{c,o}_{t_0}= \sigma(\varrho_{t_0})$.
     Since $\mathcal{C}_T$ and $C_0([0,t_0];K)$ are Polish spaces, the restriction of $\mathbb{P}_{\mathcal W}^T$ to $\mathcal{B}(\mathcal{C}_T)$ admits a regular conditional probability given $\mathcal{G}_{t_0}^{c,o}$. Denote a version of this kernel by
     \begin{equation*}\label{yu-9-15-5}
    \mathbb{P}_{t_0}^{\gamma}(\cdot):=\mathbb{P}_{\mathcal{W}}^T(\cdot\mid\mathcal{G}^{c,o}_{t_0})(\gamma)\;\;\mbox{for all}\;\; \gamma\in\mathcal{C}_T.
\end{equation*}
    For every $\gamma\in\mathcal{C}_T$, $\mathbb{P}_{t_0}^{\gamma}(\cdot)$ is a probability measure on $(\mathcal{C}_T,\mathcal{B}(\mathcal{C}_T))$, and, for every $D\in\mathcal{B}(\mathcal{C}_T)$, the map $\gamma\mapsto\mathbb{P}_{t_0}^{\gamma}(D)$ is $\mathcal{G}^{c,o}_{t_0}$-measurable. Moreover, for every  $D\in\mathcal B(\mathcal{C}_T)$,
    \begin{equation*}\label{yu-9-15-6}
    \mathbb{P}_{t_0}^{\gamma}(D)=\mathbb{E}_{\mathbb{P}_{\mathcal{W}}^T}\left(I_D|\mathcal{G}^{c,o}_{t_0}\right)(\gamma)\;\;
     \mathbb{P}_{\mathcal{W}}^T\mbox{-a.s.}\;\;\gamma\in\mathcal{C}_T.
\end{equation*}
   For each $\gamma\in\mathcal{C}_T$, we let
    $\widehat{\mathcal{G}}^{c,t_0,\gamma}_t:=\bigcap_{s\in(t,T-t_0]}\left[\sigma(\{\widehat{W}^{c,t_0}_r\}_{r\in[0,s]})
    \bigvee
    \mathcal{N}_{\mathbb{P}_{t_0}^{\gamma}}\right]$ for all $t\in[0,T-t_0)$ and $\widehat{\mathcal{G}}^{c,t_0,\gamma}=\widehat{\mathcal{G}}^{c,t_0,\gamma}_{T-t_0}:=\sigma(\{\widehat{W}^{c,t_0}_r\}_{r\in[0,T-t_0]})
    \bigvee
    \mathcal{N}_{\mathbb{P}_{t_0}^{\gamma}}$, where $\mathcal{N}_{\mathbb{P}_{t_0}^{\gamma}}:=\{N:N\subset A,\;A\in \mathcal{B}(\mathcal{C}_T),\;\mathbb{P}_{t_0}^{\gamma}(A)=0\}$.  Here and below, we use the same notation
$\mathbb P_{t_0}^{\gamma}$ for its completion and its
restriction to $\widehat{\mathcal G}^{c,t_0,\gamma}$.

\begin{lemma}\label{yu-lemma-10-15-1}
    For every $\gamma\in \mathcal{C}_T$,
\begin{equation*}\label{yu-9-15-6bbb}
\widehat{\mathfrak{P}}^{c}_{\mathbb{P}_{t_0}^{\gamma}}:=\left(\mathcal{C}_T,\widehat{\mathcal{G}}^{c,t_0,\gamma}, \mathbb{P}_{t_0}^{\gamma},\{\widehat{\mathcal{G}}^{c,t_0,\gamma}_t\}_{t\in[0,T-t_0]}\right)
\end{equation*}
is a filtered probability space. Moreover, there exists a Borel set
$\Gamma_{t_0}\subset\mathcal{C}_T$ with
$\mathbb P_{\mathcal{W}}^T(\Gamma_{t_0})=0$
such that, for every $\gamma\in\mathcal{C}_T\setminus\Gamma_{t_0}$, the process
$\widehat W^{c,t_0}$ is a $K$-valued
$Q$-Wiener process with respect to $\{\widehat{\mathcal{G}}^{c,t_0,\gamma}_t\}_{t\in[0,T-t_0]}$, which is its usual augmented natural filtration.
\end{lemma}

\begin{proof}
The first assertion follows from the construction of the
completed, right-continuous filtration.
Set $S:=T-t_0$, and let $\mu_S$ denote the $Q$-Wiener
measure on $\mathcal C_S:=C_0([0,S];K)$.
Choose a countable $\pi$-system $\mathcal A$ containing
$\mathcal C_S$ and generating $\mathcal B(\mathcal C_S)$.
Since $\widehat W^{c,t_0}$ is independent of
$\mathcal G_{t_0}^{c,o}$ and has law $\mu_S$, the definition
of the regular conditional probabilities gives, for each
$B\in\mathcal A$,
$$
\mathbb P_{t_0}^{\gamma}
\bigl((\widehat W^{c,t_0})^{-1}(B)\bigr)
=\mu_S(B)
\;\;\mbox{for}\;\;\mathbb P_{\mathcal W}^T
\mbox{-a.e.}\;\;\gamma\in\mathcal C_T.
$$
Since $\mathcal{A}$ is countable, there exists a Borel set
$\Gamma_{t_0}\subset\mathcal C_T$ with
$\mathbb P_{\mathcal W}^T(\Gamma_{t_0})=0$
such that these identities hold simultaneously for all
$B\in\mathcal A$ whenever $\gamma\notin\Gamma_{t_0}$.
By the uniqueness of probability measures,
$$
\mathbb{P}_{t_0}^{\gamma}
\circ(\widehat W^{c,t_0})^{-1}
=\mu_S\;\;\mbox{for every}\;\;\gamma\notin\Gamma_{t_0}.
$$
Thus, under each such conditional measure,
$\widehat W^{c,t_0}$ is a $Q$-Wiener process with respect
to its natural filtration. It remains a $Q$-Wiener process
under the usual augmentation, which is precisely
$\{\widehat{\mathcal G}^{c,t_0,\gamma}_t\}_{t\in[0,S]}$.
\end{proof}

    In what follows, we fix such a set $\Gamma_{t_0}$.
\begin{remark}
     One of the main motivations for transferring the original system to the canonical probability space is that the underlying path space is Polish, which guarantees the existence of the regular conditional probabilities needed for the subsequent analysis.
\end{remark}
    Let $S:=T-t_0$ and $\mu_S$ be the law of the $Q$-Wiener process on
$\mathcal{C}_S:=C_0([0,S];K)$.  For each $s\in[0,S]$, we let
\begin{equation*}\label{yu-9-30-1}
    w_s(\eta)=\eta(s)\;\;\mbox{for all}\;\;\eta\in \mathcal{C}_S.
\end{equation*}
    Since $\mu_S$ is a $Q$-Wiener measure on $(\mathcal{C}_S,\mathcal{B}(\mathcal{C}_S))$,
\begin{equation*}\label{yu-9-30-2}
w:=\{w_s\}_{s\in[0,S]}
\end{equation*}
     is a $K$-valued
    $Q$-Wiener process on the probability space $(\mathcal{C}_S,\mathcal{B}(\mathcal{C}_S),\mu_S)$. Let
   $\mathcal{N}_{\mu_S}:=\{N_0\subset \mathcal{C}_S:\exists N\in \mathcal{B}(\mathcal{C}_S)\;\mbox{s.t.}\; \mu_S(N)=0\;\mbox{and}\;N_0\subset N\}$ and define
$$
    \widetilde{\mathcal{F}}:=\mathcal{B}(\mathcal{C}_S)\vee\mathcal{N}_{\mu_S},\;\;\mbox{and}\;\;\widetilde{\mathcal{F}}_s^w
    :=\sigma(\{w_r\}_{r\in[0,s]})\vee\mathcal{N}_{\mu_S},\;\;s\in[0,S].
$$
    We use the same notation \(\mu_S\) for its completion. Then $\{\widetilde{\mathcal{F}}_s^w\}_{s\in[0,S]}$ is the usual augmented natural filtration of $w$ on $(\mathcal C_S,\widetilde{\mathcal{F}},\mu_S)$. In what follows, we set
\begin{equation*}\label{yu-11-9-10}
    \widetilde{\mathfrak P}_{\mu_S}^{w}:=\left(\mathcal C_S,\widetilde{\mathcal F},\mu_S,\{\widetilde{\mathcal F}_s^w\}_{s\in[0,S]}\right).
\end{equation*}
    %
%
%
%
%

\begin{lemma}\label{yu-lemma-9-28-1}
 Suppose that $F\in L^2(\mathcal{C}_S,\mu_S;H)$.  Then
there exist two functions $\Phi\in C([0,T-t_0];L^2(\mathcal{C}_S,\mu_S;H))$ and $\Psi\in L^2((0,T-t_0)\times
\mathcal{C}_S;\lambda\otimes\mu_S;\mathcal{L}_2(K_Q;H))$ satisfying the following properties:
\begin{enumerate}
  \item [$(a)$] $\Phi$ and $\Psi$ admit jointly measurable, non-anticipative representatives that are, respectively, progressively measurable and predictable with respect to the raw canonical filtration $\{\sigma(\{w_r\}_{r\in[0,s]})\}_{s\in[0,S]}$. We fix such representatives and continue to denote them by $\Phi$ and $\Psi$.
  \item [$(b)$] For every $s\in[0,S]$,
\begin{equation*}\label{yu-9-29-1}
    y(t_0+s)=\Phi(s,\widehat{W}^{c,t_0}),\;\;\mathbb{P}_{\mathcal{W}}^T\mbox{-a.s.}
\end{equation*}
    and
\begin{equation*}\label{yu-9-29-2}
    Y(t_0+\cdot)=\Psi(\cdot,\widehat{W}^{c,t_0})\;\;\lambda\otimes\mathbb{P}_{\mathcal{W}}^T\mbox{-a.e. on}\;\;(0,S)\times\mathcal{C}_T,
\end{equation*}
\end{enumerate}
    where $(y(\cdot),Y(\cdot)):=(y(\cdot;F(\widehat{W}^{c,t_0})),
    Y(\cdot;F(\widehat{W}^{c,t_0})))_{\mathfrak{P}_{\mathbb{P},\mathcal{W}}^{W,T}}$, i.e., it is the solution of the equation \eqref{yu-7-18-12} on $\mathfrak{P}_{\mathbb{P},\mathcal{W}}^{W,T}$ with terminal value $F(\widehat{W}^{c,t_0})$ at time $T$.
    Moreover, for every $\gamma\in \mathcal{C}_T\setminus\Gamma_{t_0}$, define
\begin{equation}\label{yu-9-29-3}
    y^\gamma(\cdot):=\Phi(\cdot,\widehat{W}^{c,t_0})\;\;\mbox{and}\;\;Y^\gamma(\cdot):=\Psi(\cdot,\widehat{W}^{c,t_0})
    \;\;\mbox{on}\;\;[0,S].
\end{equation}
    Then
\begin{equation}\label{yu-9-29-3-bb}
    (y^\gamma(\cdot),Y^\gamma(\cdot))=(y(\cdot;F(\widehat{W}^{c,t_0})),
    Y(\cdot;F(\widehat{W}^{c,t_0})))_{\widehat{\mathfrak{P}}^{c}_{\mathbb{P}_{t_0}^{\gamma}}}.
\end{equation}
   In this identity, the first components agree $\mathbb{P}_{t_0}^{\gamma}$-a.s. at each fixed $s\in[0,S]$, and the second components agree $\lambda\otimes\mathbb{P}_{t_0}^{\gamma}$-almost everywhere on $(0,S)\times\mathcal C_T$.


\end{lemma}
\begin{remark}\label{yu-remark-11-9-1}
    Lemma \ref{yu-lemma-9-28-1} gives a restart property at $t_0$ for terminal data of the form $F(\widehat{W}^{c,t_0})$. Once $F$ is fixed, the same pair of non-anticipative functionals $(\Phi_F,\Psi_F)$ of the shifted Wiener process represents both components of the mild solution under the original Wiener measure and under every conditional measure $\mathbb{P}_{t_0}^{\gamma}$ with $\gamma\notin\Gamma_{t_0}$. In particular, since the raw canonical filtration is trivial at time zero, the first component at the restart time is represented on all these spaces by the same deterministic vector.
\end{remark}
\begin{proof}[\normalfont\bfseries Proof of Lemma  \ref{yu-lemma-9-28-1}]
   Let $(\overline{y}(\cdot),\overline{Y}(\cdot))\in C_{\widetilde{\mathfrak{P}}_{\mu_S}^w}([0,S];L^2(\mathcal{C}_S;H))
   \times L^2_{\widetilde{\mathfrak{P}}_{\mu_S}^w}((0,S)\times \mathcal{C}_S;\mathcal{L}_2(K_Q;H))$ be the solution satisfying
\begin{equation}\label{yu-9-30-3}
    \overline{y}(t)= e^{A(S-t)}F(w)-\int_t^Se^{A(r-t)}B \overline{Y}(r)dr-\int_t^S e^{A(r-t)}\overline{Y}(r)dw_r\;\;\mbox{for all}\;\;t\in[0,S].
\end{equation}
    Since the path map associated with the coordinate process $w$ on $\mathcal{C}_S$ is the identity, by $(iii)$ of Lemma \ref{yu-lemma-9-16-1} (applied with time horizon $[0,S]$) there exists a jointly measurable, non-anticipative function $\Phi:[0,S]\times\mathcal{C}_S\to H$
    that is progressively measurable with respect to the raw canonical filtration
    $\{\sigma(\{w_r\}_{r\in[0,s]})\}_{s\in[0,S]}$ and satisfies
\begin{equation}\label{yu-10-4-20}
    \overline{y}(s,\eta)=\Phi(s,\eta)\;\;\mu_S\mbox{-a.s.}\;\;\eta\in\mathcal{C}_S\;\;\mbox{for every}\;\;s\in[0,S],
\end{equation}
    and
\begin{equation*}\label{yu-11-9-11}
    \Phi(s,\eta)=\Phi(s,\eta(\cdot\wedge s))
    \;\;\mbox{for all}\;\;(s,\eta)\in[0,S]\times\mathcal{C}_S.
\end{equation*}
    Moreover, by $(ii)$ of Lemma \ref{yu-lemma-9-16-1} (applied with time horizon $S$ and with $H$ replaced by $\mathcal{L}_2(K_Q;H)$), there exists a jointly measurable, non-anticipative function $\Psi:[0,S]\times\mathcal{C}_S\to\mathcal{L}_2(K_Q;H)$
    that is predictable with respect to the raw canonical filtration $\{\sigma(w_u:0\leq u\leq r)\}_{r\in[0,S]}$ and satisfies
\begin{equation}\label{yu-10-4-21}
    \overline{Y}(r,\eta)=\Psi(r,\eta)\;\;\mbox{for}\;\;\lambda\otimes\mu_S\mbox{-a.e.}\;\;(r,\eta)\in[0,S]\times\mathcal{C}_S,
\end{equation}
    and
\begin{equation*}\label{yu-11-9-12}
    \Psi(r,\eta)=\Psi(r,\eta(\cdot\wedge r))\;\;\mbox{for all}\;\;(r,\eta)\in[0,S]\times\mathcal C_S.
\end{equation*}
    By \eqref{yu-10-4-20} and \eqref{yu-10-4-21}, we have
\begin{equation*}\label{yu-10-4-22}
    \Phi\in C([0,S];L^2(\mathcal{C}_S,\mu_S;H))\;\;\mbox{and}\;\;\Psi \in L^2((0,S)\times \mathcal{C}_S, \lambda\otimes \mu_S;\mathcal{L}_2(K_Q;H)).
\end{equation*}
\par
     Fix an arbitrary filtered probability space
\begin{equation}\label{yu-10-7-1}
        \mathfrak{P}_{\overline{\mathbb{P}}}^{\overline{W}}
        :=(\overline{\Omega},\overline{\mathcal{F}},\overline{\mathbb{P}},\{\overline{\mathcal{F}}^{\overline{W}}_t\}_{t\in[0,S]})
\end{equation}
      where $\overline{W}:=\{\overline{W}_t\}_{t\in[0,S]}$ is a $K$-valued $Q$-Wiener process on this space. Replacing
      $\{\overline{W}_t\}_{t\in[0,S]}$ with an indistinguishable version if necessary, we may assume that all its sample paths belong to  $\mathcal{C}_S$.

Define $\overline{\mathcal{W}}:\overline{\Omega}\to \mathcal{C}_S$ by
\begin{equation}\label{yu-10-4-23}
    \overline{\mathcal{W}}(\omega)(s):=\overline{W}_s(\omega)\;\;\mbox{for all}\;\;(s,\omega)\in[0,S]\times \overline{\Omega}.
\end{equation}
     By \cite[Lemma 16.1]{Kallenberg2002},  $\overline{\mathcal{W}}$ is $\overline{\mathcal{F}}^{\overline{W}}_S/ \mathcal{B}(\mathcal{C}_S)$-measurable. Moreover, $\sigma(\overline{\mathcal{W}})=\sigma(\{\overline{W}_s\}_{s\in[0,S]})$. Since $\overline{W}$ is a $Q$-Wiener process, its path law is $\mu_S$. Hence,
\begin{equation}\label{yu-10-4-24}
    \overline{\mathbb{P}}\circ\overline{\mathcal{W}}^{-1}=\mu_S.
\end{equation}
     Define
\begin{equation}\label{yu-10-4-25}
    U^{\overline{W}}(s):=\Phi(s)\circ\overline{\mathcal{W}}\;\;\mbox{and}\;\;V^{\overline{W}}(s):=\Psi(s)\circ\overline{\mathcal{W}}\;\;\mbox{for all}\;\;s\in[0,S].
\end{equation}
    Since $\Phi$ is progressively measurable and $\Psi$ is predictable with respect to the raw canonical filtration $$\{\sigma(\{w_r\}_{r\in[0,s]})\}_{s\in[0,S]},$$ their pullbacks $U^{\overline{W}}$ and $V^{\overline{W}}$ are, respectively, progressively measurable and predictable with respect to $\{\overline{\mathcal{F}}^{\overline{W}}_s\}_{s\in[0,S]}$. Moreover, by \eqref{yu-10-4-24}, we have
\begin{equation*}\label{yu-10-6-1}
    E_{\overline{\mathbb{P}}}\|U^{\overline{W}}(s)-U^{\overline{W}}(r)\|_H^2=E_{\mu_S}\|\Phi(s)-\Phi(r)\|_H^2\;\;\mbox{for all}\;\;r,s\in[0,S],
\end{equation*}
    and
\begin{equation*}\label{yu-10-6-2}
    E_{\overline{\mathbb{P}}}\int_0^S\|V^{\overline{W}}(r)\|^2_{\mathcal{L}_2(K_Q;H)}dr=E_{\mu_S}\int_0^S\|\Psi(r)\|^2_{\mathcal{L}_2(K_Q;H)}dr.
\end{equation*}
    Therefore,
\begin{equation}\label{yu-10-6-3}
    U^{\overline{W}}\in C_{\mathfrak{P}_{\overline{\mathbb{P}}}^{\overline{W}}}([0,S];L^2(\overline{\Omega};H))\;\;\mbox{and}\;\;
    V^{\overline{W}}\in \mathcal{L}^2_{\mathfrak{P}_{\overline{\mathbb{P}}}^{\overline{W}}}((0,S)\times\overline{\Omega}; \mathcal{L}_2(K_Q;H)).
\end{equation}
    (Here, we note that if a stochastic process is predictable, then it is progressively measurable.) Furthermore, by Lemma \ref{yu-corollary-9-20-1} (replaced
    $\mathfrak{P}_{\mathbb{P}}^W$ and $\mathfrak{P}_{\mathbb{P},\mathcal{W}}^{W,T}$ by $\mathfrak{P}_{\overline{\mathbb{P}}}^{\overline{W}}$
    and $\overline{\mathfrak{P}}_{\mu_S}^w$, respectively), \eqref{yu-10-4-23} and \eqref{yu-10-4-25}, we  have that, for every $s\in[0,S]$,
\begin{equation*}\label{yu-10-6-7}
    \int_s^S e^{A(r-s)}\Psi(r)dw_r\circ\overline{\mathcal{W}}=\int_s^S e^{A(r-s)}V^{\overline{W}}(r)d\overline{W}_r,
    \;\;\overline{\mathbb{P}}\mbox{-a.s.}
\end{equation*}
    This, together with \eqref{yu-9-30-3}, \eqref{yu-10-4-20}, \eqref{yu-10-4-21}, \eqref{yu-10-4-25} and  \eqref{yu-10-4-24}, yields that, for every $s\in[0,S]$,
\begin{equation}\label{yu-10-6-8}
    U^{\overline{W}}(s)=e^{A(S-s)}F(\overline{W})-\int_s^S e^{A(r-s)}B V^{\overline{W}}(r)dr
    -\int_s^S e^{A(r-s)}V^{\overline{W}}(r)d\overline{W}_r,\;\;\overline{\mathbb{P}}\mbox{-a.s.}
\end{equation}
    By \eqref{yu-10-4-20}, \eqref{yu-10-4-24} and \eqref{yu-10-4-25}, $U^{\overline W}(\cdot)$ has the same finite-dimensional distributions as the canonical state $y(\cdot)$ in \eqref{yu-9-30-3}. In view of \eqref{yu-10-6-3}, the argument used in the proof of Theorem 3.1 gives an adapted continuous modification of $U^{\overline W}(\cdot)$ with square-integrable supremum. Applying uniqueness of the mild solution of linear BSDE to this modification and $V^{\overline W}(\cdot)$ in \eqref{yu-10-6-8}, we conclude that the pair defined in \eqref{yu-10-4-25} represents the mild solution of the equation \eqref{yu-7-18-12} with terminal datum $F(\overline{W})$ on the space \eqref{yu-10-7-1}.
\par
Assertion $(a)$ follows from the construction of $\Phi$ and $\Psi$. We now apply this representation to the shifted Wiener process, first under the original Wiener measure and then under each conditional measure. Let $\mathfrak{P}_{\overline{\mathbb{P}}}^{\overline{W}}$ in \eqref{yu-10-7-1} be
    $\mathfrak{P}^{c,T,t_0}_{\mathbb{P},\mathcal{W}}:=
    (\mathcal{C}_T,\mathcal{G}^c,\{\widehat{\mathcal{G}}^c_s\}_{s\in[0,S]},\mathbb{P}_{\mathcal{W}}^T)$, where
    $\widehat{\mathcal{G}}^c_s=\sigma(\{\widehat{W}^{c,t_0}_r\}_{r\in[0,s]})\bigvee\mathcal{N}_{\mathbb{P}_{\mathcal{W}}}^T$.
    Then $\widehat{W}^{c,t_0}:=\{\widehat{W}_s^{c,t_0}\}_{s\in[0,S]}$ is a $K$-valued $Q$-Wiener process with respect to the filtration $\{\widehat{\mathcal{G}}^c_s\}_{s\in[0,S]}$,
    and
\begin{equation}\label{yu-10-7-2}
    \widehat{\mathcal{G}}^c_s\subset \mathcal{G}^c_{t_0+s}\;\;\mbox{for all}\;\;s\in[0,S].
\end{equation}
    Let $U^{\widehat{W}^{c,t_0}}$ and $V^{\widehat{W}^{c,t_0}}$ be defined in \eqref{yu-10-4-25}
    with $\overline{W}=\widehat{W}^{c,t_0}$. By \eqref{yu-10-6-3} and \eqref{yu-10-6-8}, we know that
\begin{equation}\label{yu-10-7-3}
    U^{\widehat{W}^{c,t_0}}\in C_{\mathfrak{P}^{c,T,t_0}_{\mathbb{P},\mathcal{W}}}([0,S];L^2(\mathcal{C}_T;H))\;\;\mbox{and}\;\;
    V^{\widehat{W}^{c,t_0}}\in L^2_{\mathfrak{P}^{c,T,t_0}_{\mathbb{P},\mathcal{W}}}((0,S)\times\mathcal{C}_T; \mathcal{L}_2(K_Q;H)).
\end{equation}
    and
\begin{eqnarray}\label{yu-10-7-4}
    U^{\widehat{W}^{c,t_0}}(s)=e^{A(S-s)}F(\widehat{W}^{c,t_0})-\int_s^S e^{A(r-s)}B V^{\widehat{W}^{c,t_0}}(r)dr
    -\int_s^S e^{A(r-s)}V^{\widehat{W}^{c,t_0}}(r)d\widehat{W}^{c,t_0}_r\nonumber\\
    \;\;\mbox{for all}\;\;s\in[0,S].
\end{eqnarray}
     Define
\begin{equation}\label{yu-10-7-5}
    \widetilde{y}(t):=U^{\widehat{W}^{c,t_0}}(t-t_0)\;\;\mbox{and}\;\;\widetilde{Y}(t):=V^{\widehat{W}^{c,t_0}}(t-t_0),\;\;t\in[t_0,T].
\end{equation}
    By \eqref{yu-10-7-4} and a simple change of variables, we obtain
\begin{equation}\label{yu-10-7-6}
    \widetilde{y}(t)=e^{A(T-t)}F(\widehat{W}^{c,t_0})-\int_t^T e^{A(r-t)}B \widetilde{Y}(r)dr-
    \int_t^Te^{A(r-t)}\widetilde{Y}(r)dW^c_r\;\;\mathbb{P}^T_{\mathcal{W}}\mbox{-a.s.}\;\;\mbox{for all}\;\;t\in[t_0,T].
\end{equation}
    By \eqref{yu-10-7-2}, the time-shifted continuous modification of the state is adapted to the original canonical filtration, and $\widetilde Y(\cdot)$ is predictable with respect to that filtration. Thus, by \eqref{yu-10-7-6} and uniqueness of the mild solution of linear BSDE on $[t_0,T]$, we obtain
\begin{equation}\label{yu-10-7-8}
     (\widetilde{y}(\cdot),\widetilde{Y}(\cdot))=(y(\cdot;F(\widehat{W}^{c,t_0})),
    Y(\cdot;F(\widehat{W}^{c,t_0})))_{\mathfrak{P}_{\mathbb{P},\mathcal{W}}^{W,T}}\;\;\mbox{in}\;\;[t_0,T].
\end{equation}
    Together with \eqref{yu-10-4-25} and \eqref{yu-10-7-5}, identity \eqref{yu-10-7-8} proves $(b)$. 
\par
    Finally, fix $\gamma\in\mathcal{C}_T\setminus\Gamma_{t_0}$. By Lemma \eqref{yu-lemma-10-15-1}, $\widehat W^{c,t_0}$ is a \(Q\)-Wiener process on the conditional space $\widehat{\mathfrak{P}}^{c}_{\mathbb{P}_{t_0}^{\gamma}}$. Applying the representation established above on this space, with the same functions $\Phi$ and $\Psi$, gives \eqref{yu-9-29-3-bb} for the pair defined in \eqref{yu-9-29-3}. This completes the proof.
     \end{proof}
\begin{theorem}\label{yu-theorem-9-24-1}
    Let $t_0\in(0,T)$ and $M>0$. The following two statements are equivalent:
\begin{enumerate}
  \item [$(i)$]
    The system $[A,B,C,D,  \mathfrak{P}_{\mathbb{P},\mathcal{W}}^{W,T}]_{[t_0,T]}$ is exactly observable with observability constant $M$.
  \item [$(ii)$] There exists a Borel set  $\Xi_{t_0}\subset \mathcal{C}_T$ with $\mathbb{P}_{\mathcal{W}}^T(\Xi_{t_0})=0$ such that,
  for every $\gamma\in \mathcal{C}_T\setminus(\Xi_{t_0}\bigcup \Gamma_{t_0})$,  the system $[A,B,C,D, \widehat{\mathfrak{P}}^{c}_{\mathbb{P}_{t_0}^{\gamma}}]_{[0,T-t_0]}$ is exactly observable with observability constant $M$.
\end{enumerate}
\end{theorem}
\begin{proof}
    Let $S:=T-t_0$, let  $\mathcal{C}_S:=C_0([0,S];K)$, and let $\mu_S$ be the $Q$-Wiener measure on $\mathcal{C}_S$.
    Throughout our proof, we write $(y(\cdot;\xi),Y(\cdot;\xi)):=(y(\cdot;\xi),Y(\cdot;\xi))_{\mathfrak{P}_{\mathbb{P},\mathcal{W}}^{W,T}}$ for $\xi\in L^2_{\mathcal{G}^{c}_T}(\mathcal{C}_T;H)$. For each $\gamma\in\mathcal{C}_T\setminus\Gamma_{t_0}$, we also write $(y^\gamma(\cdot;\eta),Y^\gamma(\cdot;\eta)):=(y(\cdot;\eta),Y(\cdot;\eta))_{\widehat{\mathfrak{P}}^{c}_{\mathbb{P}_{t_0}^{\gamma}}}$ for $\eta\in L^2_{\widehat{\mathcal{G}}_{S}^{c,t_0,\gamma}}(\mathcal{C}_T,\mathbb{P}_{t_0}^{\gamma};H)$.
    The proof is divided into two steps.
\vskip 5pt
    \emph{Step 1. We  prove $(i)\Rightarrow(ii)$.} Suppose that $(i)$ holds, i.e.,
\begin{equation}\label{yu-9-27-2}
    E_{\mathbb{P}_{\mathcal{W}}^T}\|y(t_0;\xi)\|_H^2\leq ME_{\mathbb{P}_{\mathcal{W}}^T}\int_{t_0}^T\|Cy(s;\xi)+DY(s;\xi)\|_U^2ds\;\;\mbox{for all}\;\;\xi\in L^2_{\mathcal{G}^c_{T}}(\mathcal{C}_T;H).
\end{equation}
    We will prove that there exists a Borel set $\Xi_{t_0}\subset \mathcal{C}_T$ with $\mathbb{P}_{\mathcal{W}}^T(\Xi_{t_0})=0$ such that for any $\gamma\in\mathcal{C}_T\setminus (\Xi_{t_0}\cup\Gamma_{t_0})$,
\begin{equation}\label{yu-9-27-1}
    E_{\mathbb{P}_{t_0}^\gamma}\|y^\gamma(0;\xi)\|_H^2\leq ME_{\mathbb{P}_{t_0}^\gamma}\int_{0}^{S}\|Cy^\gamma(s;\xi)+DY^\gamma(s;\xi)\|_U^2ds\;\;\mbox{for all}\;\;\xi \in L^2_{\widehat{\mathcal{G}}_{S}^{c,t_0,\gamma}}(\mathcal{C}_T,\mathbb{P}_{t_0}^{\gamma};H).
\end{equation}
    The proof of this implication is divided into two substeps.
\vskip 5pt
    \emph{Sub-step 1.1.
    Let $\xi \in L^2_{\mathcal{G}_{T}^c}(\mathcal{C}_T;H)$ be fixed. We prove that there exists $\Xi^\xi_{t_0}\subset \mathcal{C}_T$
    with $\mathbb{P}^T_{\mathcal{W}}(\Xi_{t_0}^\xi)=0$ such that
\begin{equation}\label{yu-9-28-10}
    \|y(t_0;\xi)(\gamma)\|_H^2\leq ME_{\mathbb{P}^\gamma_{t_0}}
     \int_{t_0}^T\|Cy(s;\xi)+DY(s;\xi)\|_U^2ds\;\;\mbox{for all}\;\;\gamma\in\mathcal{C}_T\setminus
     \Xi^\xi_{t_0}.
\end{equation}}
    By Lemma \ref{yu-lemma-9-22-1} and $(ii)$ of Lemma \ref{yu-lemma-9-16-1}, applied on the canonical probability space, we may choose a progressively measurable version of $y(\cdot;\xi)$ and a predictable version of $Y(\cdot;\xi)$ with respect to the raw canonical filtration. We fix these versions throughout this substep and continue to denote them by the same symbols.

    Take $R\in \mathcal{G}_{t_0}^c$ arbitrarily. Define
$\xi_R:=I_R\xi$.
     It is clear that $I_R$ is $\{\mathcal{G}_{t}^c\}_{t\in[t_0,T]}$-progressively measurable. It follows that
    $\xi_R\in  L^2_{\mathcal{G}_{T}^c}(\mathcal{C}_T;H)$ and
$$
    (I_Ry(\cdot;\xi),I_RY(\cdot;\xi))\in C_{\mathfrak{P}_{\mathbb{P},\mathcal{W}}^{W,T}}([t_0,T];
    L^2(\mathcal{C}_T;H))\times L^2_{\mathfrak{P}_{\mathbb{P},\mathcal{W}}^{W,T}}((t_0,T)\times \mathcal{C}_T;\mathcal{L}_2(K_Q;H)).
$$
   Since $R\in\mathcal{G}_{t_0}^c$, multiplying the mild equation by $I_R$ shows that $(I_Ry(\cdot;\xi),I_RY(\cdot;\xi))$ is a mild solution on $[t_0,T]$ with terminal value $\xi_R$. By the uniqueness of the mild solution for the linear BSDE,
\begin{equation*}\label{yu-9-28-2}
   (y(\cdot;\xi_R),Y(\cdot;\xi_R))= (I_Ry(\cdot;\xi),I_RY(\cdot;\xi))\;\;\mbox{in}\;\;[t_0,T].
\end{equation*}
    This, together with \eqref{yu-9-27-2}, implies that
\begin{equation}\label{yu-9-28-3}
    E_{\mathbb{P}_{\mathcal{W}}^T}\left(I_R\|y(t_0;\xi)\|_H^2\right)\leq ME_{\mathbb{P}_{\mathcal{W}}^T}
    \left(I_R\int_{t_0}^T\|Cy(s;\xi)+DY(s;\xi)\|_U^2ds\right).
\end{equation}
    Since  $R\in \mathcal{G}_{t_0}^c$, it is well known that $E_{\mathbb{P}_{\mathcal{W}}^T}(I_R\eta)=E_{\mathbb{P}_{\mathcal{W}}^T}(I_RE_{\mathbb{P}_{\mathcal{W}}^T}(\eta|\mathcal{G}_{t_0}^c))$.
    Thus, by \eqref{yu-9-28-3}, we have
\begin{equation}\label{yu-9-28-4}
     E_{\mathbb{P}_{\mathcal{W}}^T}\left(I_RZ(\xi)\right)\leq 0\;\;\mbox{for all}\;\;R\in \mathcal{G}_{t_0}^c,
\end{equation}
    where
\begin{equation}\label{yu-9-28-5}
    Z(\xi):=\|y(t_0;\xi)\|_H^2-ME_{\mathbb{P}_{\mathcal{W}}^T}
     \left(\int_{t_0}^T\|Cy(s;\xi)+DY(s;\xi)\|_U^2ds\displaystyle|\mathcal{G}_{t_0}^c\right).
\end{equation}
     Define
\begin{equation}\label{yu-9-28-6}
    \widehat{R}_\xi:=\{\gamma\in\mathcal{C}_T| Z(\xi)(\gamma)>0\}.
\end{equation}
           By \eqref{yu-9-28-5}, we clearly have $\widehat{R}_{\xi}\in \mathcal{G}_{t_0}^c$. Thus, by \eqref{yu-9-28-4}, we obtain
\begin{equation}\label{yu-9-28-7}
    \mathbb{P}^T_{\mathcal{W}}(\widehat{R}_{\xi})=0.
\end{equation}
    Indeed, it is clear that $\widehat{R}_\xi=\bigcup_{n=1}^{+\infty}\widehat{R}_\xi^n$ with $\widehat{R}^n_\xi:=\{\gamma\in\mathcal{C}_T| Z(\xi)(\gamma)\geq \frac{1}{n}\}$. By \eqref{yu-9-28-4}, we have that $n^{-1}\mathbb{P}_{\mathcal{W}}^T(\widehat{R}^n_\xi)\leq  E_{\mathbb{P}_{\mathcal{W}}^T}\left(I_{\widehat{R}^n_{\xi}}Z(\xi)\right)\leq 0$. It follows that
    $\mathbb{P}^T_{\mathcal{W}}(\widehat{R}_\xi)\leq \sum_{n=1}^{+\infty}\mathbb{P}^T_{\mathcal{W}}(\widehat{R}^n_\xi)=0$, i.e., \eqref{yu-9-28-7} is true.
    By \eqref{yu-9-28-6}, we get
\begin{equation*}\label{yu-9-28-8}
    \|y(t_0;\xi)(\gamma)\|_H^2\leq ME_{\mathbb{P}_{\mathcal{W}}^T}
     \left(\int_{t_0}^T\|Cy(s;\xi)+DY(s;\xi)\|_U^2ds\displaystyle|\mathcal{G}_{t_0}^c\right)(\gamma)\;\;\mbox{for all}\;\;\gamma\in\mathcal{C}_T\setminus
     \widehat{R}_{\xi}.
\end{equation*}
    Set
\begin{equation*}\label{yu-11-10-1}
    f_\xi:=\int_{t_0}^T\|Cy(s;\xi)+DY(s;\xi)\|_U^2ds.
\end{equation*}
     By our choice of measurable versions of $y(\cdot;\xi)$ and $Y(\cdot;\xi)$, $f_\xi$ is Borel measurable and integrable. Since
     $\mathcal{G}_{t_0}^c=\mathcal{G}_{t_0}^{c,o}\vee\mathcal{N}_{\mathbb P_{\mathcal W}^T}^{T}$,
    the conditional expectations given $\mathcal{G}_{t_0}^c$ and $\mathcal{G}_{t_0}^{c,o}$ agree almost surely. Therefore, by the defining property of the regular conditional probabilities,
\begin{equation*}\label{yu-11-10-2}
    E_{\mathbb P_{\mathcal W}^T}\left(f_\xi|\mathcal G_{t_0}^c\right)(\gamma)=E_{\mathbb P_{t_0}^{\gamma}}f_\xi\;\;\mbox{for}\;\;\mathbb P_{\mathcal W}^T\mbox{-a.e.}\;\;\gamma.
\end{equation*}
    Let $\widetilde{R}_\xi$ be a null set outside which this equality holds. Choose a Borel null set $\Xi_{t_0}^{\xi}$ containing $\widehat{R}_\xi\cup\widetilde R_\xi$. Then,
\begin{equation*}\label{yu-11-10-3}
    \|y(t_0;\xi)(\gamma)\|_H^2\leq M E_{\mathbb{P}_{t_0}^{\gamma}}\int_{t_0}^T\|Cy(s;\xi)+DY(s;\xi)\|_U^2ds\;\;\mbox{for every}\;\; \gamma\in\mathcal{C}_T\setminus\Xi_{t_0}^{\xi}.
\end{equation*}
     This proves \eqref{yu-9-28-10}.
    %
%
%
\vskip 5pt
    \emph{Sub-step 1.2. We show that $(ii)$ holds.}
     Since
    $\mathcal{C}_S$ is a Polish space and $H$ is separable, we have that $L^2(\mathcal{C}_S,\mu_S;H)$ is a separable Hilbert space. Therefore,
    there exists $\{F_n\}_{n\in\mathbb{N}^+}\subset L^2(\mathcal{C}_S,\mu_S;H)$ such that
\begin{equation}\label{yu-10-7-15}
    \overline{\{F_n\}_{n\in\mathbb{N}^+}}^{\|\cdot\|_{L^2(\mathcal{C}_S,\mu_S;H)}}=L^2(\mathcal{C}_S,\mu_S;H).
\end{equation}
   For each $n\geq1$, we choose a Borel measurable representative of $F_n$ and continue to denote it by $F_n$. For each $n\in\mathbb{N}^+$, we let
\begin{equation*}\label{yu-10-7-16}
    \xi_n:=F_n(\widehat{W}^{c,t_0}).
\end{equation*}
    Since $\widehat{W}^{c,t_0}$ is a $Q$-Wiener process under $\mathbb{P}_{\mathcal{W}}^T$, its law on $\mathcal{C}_S$ is $\mu_S$. Consequently,
\begin{equation*}\label{yu-10-7-17}
    E_{\mathbb{P}^T_{\mathcal{W}}}\|\xi_n\|_H^2=E_{\mathbb{P}^T_{\mathcal{W}}}\|F_n(\widehat{W}^{c,t_0})\|_H^2
    =\int_{\mathcal{C}_S}\|F_n(x)\|_H^2\mu_S(dx)<+\infty,
\end{equation*}
    i.e., $\xi_n\in L^2_{\mathcal{G}^{c}_T}(\mathcal{C}_T;H)$ for all $n\in\mathbb{N}^+$. For each $n\geq1$, let $(\Phi_n,\Psi_n)$ be the functionals provided by Lemma \ref{yu-lemma-9-28-1}, applied with $F=F_n$. When applying \emph{Sub-step 1.1} to $\xi_n$, we use the representatives
\begin{equation*}\label{yu-11-10-00b}
    y(t_0+s;\xi_n)=\Phi_n(s,\widehat W^{c,t_0})\;\;\mbox{and}\;\;
Y(t_0+s;\xi_n)=\Psi_n(s,\widehat W^{c,t_0}),\;\;s\in[0,S].
\end{equation*}
    By the claim in \emph{Sub-step 1.1}, for each $n\in\mathbb{N}^+$, there exists a Borel set $\Xi_{t_0}^n\subset\mathcal{C}_T$ with
    $\mathbb{P}^T_{\mathcal{W}}(\Xi_{t_0}^n)=0$ such that
\begin{equation}\label{yu-10-7-18}
    \|y(t_0;\xi_n)(\gamma)\|_H^2\leq ME_{\mathbb{P}^\gamma_{t_0}}
     \int_{t_0}^T\|Cy(s;\xi_n)+DY(s;\xi_n)\|_U^2ds\;\;\mbox{for all}\;\;\gamma\in\mathcal{C}_T\setminus
     \Xi^n_{t_0}.
\end{equation}
    Define
\begin{equation}\label{yu-10-7-19}
    \widehat{\Xi}_{t_0}:=\left(\bigcup_{n=1}^{+\infty} \Xi_{t_0}^n\right)\bigcup\Gamma_{t_0}.
\end{equation}
    Then $\mathbb{P}_{\mathcal{W}}^T(\widehat{\Xi}_{t_0})=0$. For every $\gamma\in\mathcal{C}_T\setminus\widehat{\Xi}_{t_0}$, the process $\widehat{W}^{c,t_0}$ is a $K$-valued $Q$-Wiener process on $\widehat{\mathfrak{P}}^{c}_{\mathbb{P}_{t_0}^{\gamma}}$. Hence,
\begin{equation}\label{yu-10-17-21}
    \mathbb{P}^\gamma_{t_0}\circ(\widehat{W}^{c,t_0})^{-1}=\mu_S.
\end{equation}

\par
    Fix an arbitrary  $\gamma\in \mathcal{C}_T\setminus\widehat{\Xi}_{t_0}$. Define $\mathcal{J}_\gamma: L^2(\mathcal{C}_S,\mu_S;H)
    \to L^2_{\widehat{\mathcal{G}}_{S}^{c,t_0,\gamma}}(\mathcal{C}_T,\mathbb{P}^\gamma_{t_0};H)$ as follows:
\begin{equation*}\label{yu-10-7-22}
    \mathcal{J}_\gamma(F)=F(\widehat{W}^{c,t_0})\;\;\mbox{for all}\;\;F\in  L^2(\mathcal{C}_S,\mu_S;H).
\end{equation*}
    (Here, we also choose a Borel measurable representative of $F$ and continue to denote it by $F$. By \eqref{yu-10-17-21}, this definition is independent of the choice of the Borel representative.) We can claim that $\mathcal{J}_\gamma$ is a bijective linear isometry. Indeed,
    by \eqref{yu-10-17-21}, we have
\begin{equation*}\label{yu-10-7-23}
    E_{\mathbb{P}^\gamma_{t_0}}\|\mathcal{J}_\gamma F\|_H^2=E_{\mathbb{P}_{t_0}^\gamma}\|F(\widehat{W}^{c,t_0})\|_H^2=
    \int_{\mathcal{C}_S}\|F(x)\|_H^2\mu_S(dx)=\|F\|^2_{L^2(\mathcal{C}_S,\mu_S;H)}
\end{equation*}
    for all $F\in L^2(\mathcal{C}_S,\mu_S;H)$. Thus, $\mathcal{J}_\gamma$ is an isometry and hence injective.
    Moreover, for any $\eta\in L^2_{\widehat{\mathcal{G}}_{S}^{c,t_0,\gamma}}(\mathcal{C}_T,\mathbb{P}^\gamma_{t_0};H)$, since
    $\widehat{\mathcal{G}}^{c,t_0,\gamma}_{S}=\sigma(\{\widehat{W}^{c,t_0}_r\}_{r\in[0,S]})
\bigvee
\mathcal{N}_{\mathbb{P}_{t_0}^{\gamma}}$, there exists  a $\sigma(\{\widehat{W}^{c,t_0}_r\}_{r\in[0,S]})$-measurable random variable $\widehat{\eta}$ such that
\begin{equation}\label{yu-10-7-24}
    \eta=\widehat{\eta},\;\;\mathbb{P}^\gamma_{t_0}\mbox{-a.s.}
\end{equation}
    By the Doob-Dynkin factorization lemma, there exists a Borel-measurable function $F:\mathcal{C}_S\to H$ such that
\begin{equation*}\label{yu-10-7-25}
    \widehat{\eta}=F(\widehat{W}^{c,t_0}).
\end{equation*}
   This, together with \eqref{yu-10-17-21} and \eqref{yu-10-7-24}, yields that $F\in L^2(\mathcal{C}_S,\mu_S;H)$ and $\mathcal{J}_\gamma F=\eta$ in
   $L^2_{\widehat{\mathcal{G}}_{S}^{c,t_0,\gamma}}(\mathcal{C}_T,\mathbb{P}^\gamma_{t_0};H)$. Thus, $\mathcal{J}_\gamma$ is surjective.
    Since $\mathcal{J}_\gamma$ is a bijective linear isometry, by \eqref{yu-10-7-15}, we have
\begin{equation}\label{yu-10-7-26}
    \overline{\{F_n(\widehat{W}^{c,t_0})\}_{n\in\mathbb{N}^+}}^{
    \|\cdot\|_{L^2_{\widehat{\mathcal{G}}_{S}^{c,t_0,\gamma}}(\mathcal{C}_T,\mathbb{P}^\gamma_{t_0};H)}}=
    L^2_{\widehat{\mathcal{G}}_{S}^{c,t_0,\gamma}}(\mathcal{C}_T,\mathbb{P}^\gamma_{t_0};H).
\end{equation}
    Fix $\xi\in L^2_{\widehat{\mathcal{G}}_{S}^{c,t_0,\gamma}}(\mathcal{C}_T,\mathbb{P}^\gamma_{t_0};H)$ arbitrarily. By \eqref{yu-10-7-26}, we may choose indices $n_k\in\mathbb{N}^+$ such that
\begin{equation}\label{yu-10-7-27}
    F_{n_k}(\widehat{W}^{c,t_0})\to \xi\;\;\mbox{as}\;\;k\to+\infty\;\;\mbox{in}\;\;L^2_{\widehat{\mathcal{G}}_{S}^{c,t_0,\gamma}}(\mathcal{C}_T,\mathbb{P}^\gamma_{t_0};H).
\end{equation}
    Let
\begin{equation*}\label{yu-10-7-28}
    (\widehat{y}_k(\cdot),\widehat{Y}_k(\cdot)):=(y^\gamma(\cdot;F_{n_k}(\widehat{W}^{c,t_0})),Y^\gamma(\cdot;F_{n_k}(\widehat{W}^{c,t_0}))).
\end{equation*}
     Since $\Phi_{n_k}(0,\cdot)$ is measurable with respect to the trivial raw canonical $\sigma$-algebra at time zero, it is constant. By Lemma \ref{yu-lemma-9-28-1} and our choice of representatives,
\begin{equation*}\label{yu-11-10-10}
    \|y(t_0;\xi_{n_k})(\gamma)\|_H^2=E_{\mathbb P_{t_0}^{\gamma}}\|\widehat y_k(0)\|_H^2
\end{equation*}
    and
\begin{equation*}\label{yu-11-10-11}
    E_{\mathbb{P}_{t_0}^{\gamma}}\int_{t_0}^{T}\|Cy(s;\xi_{n_k})+DY(s;\xi_{n_k})\|_U^2ds=E_{\mathbb{P}_{t_0}^{\gamma}}\int_0^S\|C\widehat y_k(s)+D\widehat Y_k(s)\|_U^2ds.
\end{equation*}
    Thus, by \eqref{yu-10-7-18} and \eqref{yu-10-7-19}, we have
\begin{equation}\label{yu-10-7-30}
    E_{\mathbb{P}^\gamma_{t_0}}\|\widehat{y}_k(0)\|_H^2\leq ME_{\mathbb{P}^\gamma_{t_0}}
     \int_{0}^S\|C\widehat{y}_k(s)+D\widehat{Y}_k(s)\|_U^2ds.
\end{equation}
    By the stability estimate for the linear BSDE (see Remark \ref{yu-remark-7-18-1}), there exists a constant $\widehat{C}>0$ such that
\begin{eqnarray}\label{yu-10-7-31}
    \sup_{s\in[0,S]}E_{\mathbb{P}^\gamma_{t_0}}\|\widehat{y}_k(s)-y^\gamma(s;\xi)\|_H^2
    +E_{\mathbb{P}^\gamma_{t_0}}\int_0^S\|\widehat{Y}_k(s)-Y^\gamma(s;\xi)\|_{\mathcal{L}_2(K_Q;H)}^2ds\nonumber\\
    \leq \widehat{C}E_{\mathbb{P}^\gamma_{t_0}}\|F_{n_k}(\widehat{W}^{c,t_0})-\xi\|_H^2\;\;\mbox{for all}\;\;k\in\mathbb{N}^+.
\end{eqnarray}
     By \eqref{yu-10-7-27}, the right-hand side of \eqref{yu-10-7-31} converges to zero. Hence,
\begin{equation*}\label{yu-11-10-12}
    \widehat y_k(0)\to y^\gamma(0;\xi)\;\;\mbox{in}\;\;L^2(\mathcal C_T,\mathbb P_{t_0}^{\gamma};H)\;\;\mbox{as}\;\;k\to+\infty.
\end{equation*}
     By the boundedness of $C$ and $D$, we also obtain
\begin{equation*}\label{yu-11-10-13}
    C\widehat y_k+D\widehat Y_k\to Cy^\gamma(\cdot;\xi)+DY^\gamma(\cdot;\xi)\;\;\mbox{in}\;\;L^2((0,S)\times\mathcal C_T,\lambda\otimes\mathbb P_{t_0}^{\gamma};U).
\end{equation*}
    Therefore, by passing to the limit in \eqref{yu-10-7-30}, we obtain
\begin{equation*}\label{yu-10-7-32}
    E_{\mathbb{P}^\gamma_{t_0}}\|y^\gamma(0;\xi)\|_H^2\leq ME_{\mathbb{P}^\gamma_{t_0}}
     \int_{0}^S\|Cy^\gamma(s;\xi)+DY^\gamma(s;\xi)\|_U^2ds.
\end{equation*}
    Define $\Xi_{t_0}:=\bigcup_{n=1}^{\infty}\Xi_{t_0}^n$. Then
     $\mathbb{P}_{\mathcal{W}}^T(\Xi_{t_0})=0$
     and $\widehat{\Xi}_{t_0}=\Xi_{t_0}\cup\Gamma_{t_0}$. Since $\gamma\in\mathcal{C}_T\setminus\widehat{\Xi}_{t_0}$ and
     $\xi\in L^2_{\widehat{\mathcal{G}}_S^{c,t_0,\gamma}}(\mathcal{C}_T,\mathbb{P}_{t_0}^{\gamma};H)$
      were arbitrary, \eqref{yu-9-27-1} holds with
    $\Xi_{t_0}:=\bigcup_{n=1}^{+\infty} \Xi_{t_0}^n$ and then the statement $(ii)$ holds.

\vskip 5pt
    \emph{Step 2. We show $(ii)\Rightarrow (i)$.} Suppose that $(ii)$ holds. We will prove that $(i)$ holds. The proof is split into several sub-steps.
\vskip 5pt
    \emph{Sub-step 2.1. Let $F\in L^2(\mathcal{C}_S,\mu_S;H)$ and set $\xi:=F(\widehat{W}^{c,t_0})$. We prove that
\begin{equation}\label{yu-10-8-1}
    E_{\mathbb{P}^T_{\mathcal{W}}}\|y(t_0;\xi)\|_H^2\leq M E_{\mathbb{P}^T_{\mathcal{W}}}\int_{t_0}^T\|Cy(s;\xi)+DY(s;\xi)\|_U^2ds
\end{equation}
    and $(y(t_0+\cdot;\xi), Y(t_0+\cdot;\xi))$ admits representatives independent of $\mathcal{G}^{c}_{t_0}$.}
    Indeed, by Lemma \ref{yu-lemma-9-28-1}, there exist jointly measurable and non-anticipative functionals $\Phi\in C([0,S];L^2(\mathcal{C}_S;H))$ and $\Psi\in L^2((0,S)\times \mathcal{C}_S,\lambda\otimes \mu_S;\mathcal{L}_2(K_Q;H))$ such that
\begin{equation}\label{yu-11-10-14}
    y(t_0+s;\xi)=\Phi(s,\widehat W^{c,t_0})\;\;\mathbb{P}_{\mathcal{W}}^T\mbox{-a.s. for every}\;\;s\in[0,S],
\end{equation}
    and
\begin{equation}\label{yu-11-10-15}
    Y(t_0+\cdot;\xi)=\Psi(\cdot,\widehat{W}^{c,t_0})\;\;
     \lambda\otimes\mathbb{P}_{\mathcal{W}}^T\mbox{-a.e.}
\end{equation}
   We use the representatives on the right-hand sides of \eqref{yu-11-10-14} and \eqref{yu-11-10-15} when discussing the independence of these processes.
    Moreover, for every $\gamma\in\mathcal{C}_T\setminus\Gamma_{t_0}$,
\begin{equation}\label{yu-11-10-16}
    y^\gamma(s;\xi)=\Phi(s,\widehat{W}^{c,t_0})\;\;\mathbb{P}_{t_0}^{\gamma}\mbox{-a.s. for every}\;\;s\in[0,S],
\end{equation}
    and
\begin{equation}\label{yu-11-10-17}
    Y^\gamma(\cdot;\xi)=\Psi(\cdot,\widehat W^{c,t_0})\;\;\lambda\otimes\mathbb{P}_{t_0}^{\gamma}\mbox{-a.e.}
\end{equation}
    Let $\gamma\in \mathcal{C}_T\setminus(\Xi_{t_0}\bigcup \Gamma_{t_0})$ be fixed. By \eqref{yu-11-10-16}, \eqref{yu-11-10-17} and $(ii)$, we have
\begin{equation}\label{yu-10-8-4}
   E_{\mathbb{P}_{t_0}^\gamma}\|\Phi(0,\widehat{W}^{c,t_0})\|_H^2\leq ME_{\mathbb{P}_{t_0}^\gamma}\int_0^S\|C\Phi(s,\widehat{W}^{c,t_0})+D\Psi(s,\widehat{W}^{c,t_0})\|_U^2ds.
\end{equation}
    Since $\Phi$ is non-anticipative and $\widehat{W}^{c,t_0}(0)=0$, we can conclude that
\begin{equation*}\label{yu-10-8-5}
    \Phi(0,\widehat{W}^{c,t_0})=\Phi(0,0)\;\;\mbox{is deterministic},
\end{equation*}
    where the second $0$ denotes the zero path in $\mathcal{C}_S$. It follows from \eqref{yu-11-10-14} that
\begin{equation}\label{yu-10-8-6}
    E_{\mathbb{P}_{t_0}^\gamma}\|\Phi(0,\widehat{W}^{c,t_0})\|_H^2=\|\Phi(0,0)\|_H^2=E_{\mathbb{P}^T_{\mathcal{W}}}\|y(t_0;\xi)\|_H^2.
\end{equation}
    Furthermore, it is clear that
\begin{equation*}\label{yu-10-8-7}
    \mathbb{P}^\gamma_{t_0}\circ(\widehat{W}^{c,t_0})^{-1}=\mu_S=\mathbb{P}^T_{\mathcal{W}}\circ (\widehat{W}^{c,t_0})^{-1}.
\end{equation*}
    Thus, by \eqref{yu-11-10-14} and \eqref{yu-11-10-15}, we obtain
\begin{eqnarray*}\label{yu-10-8-8}
    &\;&E_{\mathbb{P}_{t_0}^\gamma}\int_0^S\|C\Phi(s,\widehat{W}^{c,t_0})+D\Psi(s,\widehat{W}^{c,t_0})\|_U^2ds
    =\int_{\mathcal{C}_S}\int_0^S\|C\Phi(s,x)+D\Psi(s,x)\|_U^2ds\mu_S(dx)\nonumber\\
    &=&E_{\mathbb{P}^T_{\mathcal{W}}}\int_0^S\|C\Phi(s,\widehat{W}^{c,t_0})+D\Psi(s,\widehat{W}^{c,t_0})\|_U^2ds
    =E_{\mathbb{P}^T_{\mathcal{W}}}\int_{t_0}^T\|Cy(s;\xi)+DY(s;\xi)\|_U^2ds.
\end{eqnarray*}
    This, together with \eqref{yu-10-8-4} and \eqref{yu-10-8-6}, yields that \eqref{yu-10-8-1} holds.
\par
   Finally, $\widehat{W}^{c,t_0}$ is independent of $\mathcal G_{t_0}^c$. Therefore, the processes
   $\Phi(\cdot,\widehat{W}^{c,t_0})$ and $\Psi(\cdot,\widehat{W}^{c,t_0})$
     are jointly independent of \(\mathcal G_{t_0}^c\). This proves the asserted independence.
\vskip 5pt
    \emph{Sub-step 2.2. Let $\xi:=\sum_{j=1}^nI_{A_j}F_j(\widehat{W}^{c,t_0})$, where $F_j\in L^2(\mathcal{C}_S,\mu_S;H)$ and
     $A_j\in \mathcal{G}^c_{t_0}$ for all $j\in\{1,2,\cdots,n\}$ ($n\in\mathbb{N}^+$) with
\begin{equation}\label{yu-10-9-1}
    A_j\bigcap A_i=\emptyset\;\;\mbox{for}\;\;i\neq j.
\end{equation}
     We prove that \eqref{yu-10-8-1} holds for this $\xi$.}
    Let
\begin{equation*}\label{yu-10-9-2}
    (y^j(\cdot),Y^j(\cdot)):=(y(\cdot;F_j(\widehat{W}^{c,t_0})), Y(\cdot;F_j(\widehat{W}^{c,t_0})))_{\mathfrak{P}^{W,T}_{\mathbb{P},\mathcal{W}}}.
\end{equation*}
    We use the representatives provided in \emph{Sub-step 2.1}. By the conclusion in \emph{Sub-step 2.1}, we have that, for each $j\in\{1,2,\ldots,n\}$, $(y^j(t_0+\cdot),Y^j(t_0+\cdot))$ is independent of $\mathcal{G}^{c}_{t_0}$ and
\begin{equation}\label{yu-10-9-3}
     E_{\mathbb{P}^T_{\mathcal{W}}}\|y^j(t_0)\|_H^2\leq M E_{\mathbb{P}^T_{\mathcal{W}}}\int_{t_0}^T\|Cy^j(s)+DY^j(s)\|_U^2ds.
\end{equation}
    Since each $A_j$ belongs to $\mathcal{G}_{t_0}^c$, linearity of the equation and uniqueness of the mild solution of linear BSDE yield
\begin{equation*}\label{yu-10-9-4}
    y(\cdot;\xi)=\sum_{j=1}^nI_{A_j}y^j(\cdot)\;\;\mbox{and}\;\; Y(\cdot;\xi)=\sum_{j=1}^nI_{A_j}Y^j(\cdot)
    \;\;\mbox{in}\;\;[t_0,T].
\end{equation*}
    Since $(y^j(t_0+\cdot),Y^j(t_0+\cdot))$ is independent of $\mathcal{G}^{c}_{t_0}$, by \eqref{yu-10-9-1}, we have
\begin{equation*}\label{yu-10-9-5}
    E_{\mathbb{P}^T_{\mathcal{W}}}\|y(t_0;\xi)\|_H^2=\sum_{j=1}^n\mathbb{P}^T_{\mathcal{W}}(A_j)E_{\mathbb{P}^T_{\mathcal{W}}}\|y^j(t_0)\|_H^2
\end{equation*}
    and
\begin{equation*}\label{yu-10-9-6}
    E_{\mathbb{P}^T_{\mathcal{W}}}\int_{t_0}^T\|Cy(s;\xi)+DY(s;\xi)\|_U^2ds=\sum_{j=1}^n\mathbb{P}^T_{\mathcal{W}}(A_j)
    E_{\mathbb{P}^T_{\mathcal{W}}}\int_{t_0}^T\|Cy^j(s)+DY^j(s)\|_U^2ds.
\end{equation*}
     These facts, together with \eqref{yu-10-9-3}, imply that \eqref{yu-10-8-1} holds.
\vskip 5pt
    \emph{Sub-step 2.3. We prove that $(i)$ holds, i.e., \eqref{yu-10-8-1} holds for all $\xi \in L^2_{\mathcal{G}^c_{T}}(\mathcal{C}_T;H)$.}
    Fix $\xi\in L^2_{\mathcal{G}_T^c}(\mathcal{C}_T;H)$ arbitrarily. Let
\begin{equation*}\label{yu-10-9-7}
    \mathcal{D}:=\left\{\sum_{j=1}^nI_{A_j}F_j(\widehat{W}^{c,t_0}):n\in\mathbb{N}^+,\;
    F_j\in L^2(\mathcal{C}_S,\mu_S;H),\;A_j\in \mathcal{G}_{t_0}^c\;\mbox{with}\;\;A_j\bigcap A_i=\emptyset\;\mbox{for}\;j\neq i\right\}.
\end{equation*}
    One can show that $\mathcal{D}$ is dense in $L^2_{\mathcal{G}_T^c}(\mathcal{C}_T;H)$. Indeed, by \eqref{yu-9-15-4},  the terminal $\sigma$-algebra is generated, up to completion, by the initial $\sigma$-algebra and the shifted Wiener process. Hence, finite linear combinations of functions of the form
$$
    I_A I_{\{\widehat{W}^{c,t_0}\in B\}}h\;\;\mbox{for}\;\;A\in\mathcal{G}_{t_0}^c,\;\;B\in\mathcal{B}(\mathcal{C}_S),\;\; h\in H,
$$
are dense in $L^2_{\mathcal{G}_T^c}(\mathcal{C}_T;H)$. By refining the finitely many initial events into disjoint sets, each such combination can be written as an element of $\mathcal{D}$. Thus, $\mathcal{D}$ is dense in $L^2_{\mathcal{G}_T^c}(\mathcal{C}_T;H)$.
    Therefore, there exists a sequence $\{\xi_n\}_{n\in\mathbb{N}^+}\subset
    \mathcal{D}$ such that
\begin{equation*}\label{yu-10-9-8}
    \xi_n\to \xi\;\;\mbox{as}\;\;n\to+\infty\;\;\mbox{in}\;\; L^2_{\mathcal{G}_T^c}(\mathcal{C}_T;H).
\end{equation*}
    This, together with the stability estimate for the linear BSDE and the boundedness of $C$ and $D$, yields that
\begin{equation}\label{yu-10-9-9}
    E_{\mathbb{P}^T_{\mathcal{W}}}\|y(t_0;\xi_n)\|_H^2\to E_{\mathbb{P}^T_{\mathcal{W}}}\|y(t_0;\xi)\|_H^2
\end{equation}
    and
\begin{equation}\label{yu-10-9-10}
     E_{\mathbb{P}^T_{\mathcal{W}}}\int_{t_0}^T\|Cy(s;\xi_n)+DY(s;\xi_n)\|_U^2ds
     \to E_{\mathbb{P}^T_{\mathcal{W}}}\int_{t_0}^T\|Cy(s;\xi)+DY(s;\xi)\|_U^2ds
\end{equation}
    as $n\to+\infty$. By \emph{Sub-step 2.2}, the following observability inequality holds for each $n$:
    \begin{equation}\label{yu-10-9-11}
    E_{\mathbb{P}^T_{\mathcal{W}}}\|y(t_0;\xi_n)\|_H^2\leq M E_{\mathbb{P}^T_{\mathcal{W}}}\int_{t_0}^T\|Cy(s;\xi_n)+DY(s;\xi_n)\|_U^2ds.
\end{equation}
   By \eqref{yu-10-9-9} and \eqref{yu-10-9-10}, we can let $n\to+\infty$  in \eqref{yu-10-9-11} and get \eqref{yu-10-8-1}. Since $\xi$ was arbitrary, the statement $(i)$ follows. This completes the proof.
\end{proof}

\section{Proof of main theorem}\label{sec-11-16-1}

    We are now in the position to show Theorem \ref{yu-theorem-9-8-1}.
\begin{proof}[\normalfont\bfseries Proof of Theorem \ref{yu-theorem-9-8-1}]
    For each $L>0$, let $\mathfrak P_{Q,L}^c$ denote the canonical filtered probability space constructed in Section \ref{yu-sec-22-1}, with $T$ replaced by $L$, and let $\mu_{Q,L}$ denote its Wiener measure. By Remark 2.1, this space depends only on $K$, $Q$, and $L$, and is independent of the chosen probabilistic realization of the $Q$-Wiener process. Hence, by Theorem \ref{yu-theorem-9-21-13-b}, we have that, for every filtered probability space $\mathfrak{P}_{\mathbb{P}}^W$ under consideration and every $0\leq a<b\leq L$,
\begin{equation}\label{yu-11-16-1}
\begin{aligned}
    &[A,B,C,D,\mathfrak{P}_{\mathbb{P}}^W]_{[a,b]}
    \;\mbox{is exactly observable with observability constant}\;M\\
     &\;\;\;\;\Longleftrightarrow [A,B,C,D,\mathfrak{P}_{Q,L}^c]_{[a,b]}\; \mbox{is exactly observable with observability constant}\;M.
\end{aligned}
\end{equation}
%
%

\vskip 5pt
     \noindent\emph{Step 1. We prove $(i)\Rightarrow(ii)$.}  Suppose that $(i)$ holds. Then there exists a filtered probability space $\mathfrak{P}_{\mathbb{P}_0}^{W^0}$ such that $[A,B,C,D,\mathfrak{P}_{\mathbb{P}_0}^{W^0}]_{[0,T]}$
      is exactly observable with observability constant $M$. By applying \eqref{yu-11-16-1}  to  $\mathfrak{P}_{\mathbb{P}_0}^{W^0}$ with $L=T$, $a=0$, and $b=T$, we deduce that $[A,B,C,D,\mathfrak P_{Q,T}^c]_{[0,T]}$
      is exactly observable with  observability constant $M$.
\par

We next consider an arbitrary filtered probability space $\mathfrak{P}_{\mathbb{P}}^{W}$ under consideration. Since its associated canonical filtered probability space is also $\mathfrak{P}_{Q,T}^c$, applying \eqref{yu-11-16-1} once again, but in the reverse direction, we conclude that
$[A,B,C,D,\mathfrak{P}_{\mathbb{P}}^{W}]_{[0,T]}$
is exactly observable with observability constant $M$. Since $\mathfrak{P}_{\mathbb P}^{W}$ was arbitrary, $(ii)$ follows.

\vskip 5pt

Step 2. We prove \((ii)\Rightarrow(iv)\). Suppose that \((ii)\) holds. Fix an arbitrary filtered probability space \(\mathfrak P_{\mathbb P}^{W}\) and an arbitrary \(T_0\geq0\). We aim to show that
\begin{equation}\label{yu-11-17-1}
    [A,B,C,D,\mathfrak P_{\mathbb P}^{W}]_{[T_0,T_0+T]}\;\;\mbox{is exactly observable with observability constant}\;\; M.
\end{equation}
    The case $T_0=0$ follows directly from $(ii)$. Hence, we assume that $T_0>0$ and set $L:=T_0+T$.
\par
      First, applying $\eqref{yu-11-16-1}$ to $\mathfrak{P}_{\mathbb{P}}^{W}$ with $L=T$, $a=0$, and $b=T$, the claim $(ii)$ implies that $[A,B,C,D,\mathfrak{P}_{Q,T}^c]_{[0,T]}$ is exactly observable with observability constant $M$.
\par
      Next, we consider the canonical filtered probability space $\mathfrak{P}_{Q,L}^c$ and the shifted coordinate process
\begin{equation}\label{yu-11-17-2}
      \widehat W_t:=W^c_{T_0+t}-W^c_{T_0}, \;\;t\in[0,T].
\end{equation}
    By Lemma \ref{yu-lemma-10-15-1}, applied with $(T,t_0)$ replaced by $(L,T_0)$, there exists a Borel set $\Gamma_{T_0}\subset\mathcal C_L$, with $\mu_{Q,L}(\Gamma_{T_0})=0$, such that, for every $\gamma\in\mathcal{C}_L\setminus\Gamma_{T_0}$, the process $\widehat W$ is a $Q$-Wiener process on the conditional filtered probability space $\widehat{\mathfrak P}_{\mathbb P_{T_0}^{\gamma}}^c$.
        Fix such a $\gamma$. Since the law of $\widehat W$ under $\mathbb{P}_{T_0}^{\gamma}$ is $\mu_{Q,T}$, the canonical filtered probability space associated with this conditional realization is $\mathfrak{P}_{Q,T}^c$. Therefore, Theorem \(\ref{yu-theorem-9-21-13-b}\), applied in the reverse direction, transfers the observability established above to
      $[A,B,C,D,\widehat{\mathfrak{P}}_{\mathbb{P}_{T_0}^{\gamma}}^c]_{[0,T]}$  with the same observability constant $M$. Since $\gamma$ was arbitrary, this conclusion holds for every $\gamma\in\mathcal{C}_L\setminus\Gamma_{T_0}$.
    Thus, the statement $(ii)$ of Theorem \ref{yu-theorem-9-24-1}, with $(T,t_0)$ replaced by $(L,T_0)$, is satisfied (no additional exceptional set is needed). Consequently, the implication $(ii)\Rightarrow(i)$ of Theorem \ref{yu-theorem-9-24-1} yields that
    $[A,B,C,D,\mathfrak{P}_{Q,L}^c]_{[T_0,L]}$
     is exactly observable with observability constant $M$.
\par
    Finally, applying \eqref{yu-11-16-1}  with $a=T_0$ and $b=L$, we conclude that \eqref{yu-11-17-1} holds.
 Since both $\mathfrak P_{\mathbb P}^{W}$ and $T_0$ were arbitrary, $(iv)$ follows.

\vskip 5pt
\noindent\emph{Step 3. We prove $(iv)\Rightarrow(iii)$.}
    This implication is immediate.

\vskip 5pt
\noindent\emph{Step 4. We prove $(iii)\Rightarrow(i)$.} Suppose that $(iii)$ holds.
     Then there exist a filtered probability space $\mathfrak{P}_{\mathbb{P}}^{W}$ and a time $T_0\geq0$ such that $[A,B,C,D,\mathfrak{P}_{\mathbb{P}}^{W}]_{[T_0,T_0+T]}$ is exactly observable with observability constant $M$. If $T_0=0$, then $(i)$ follows immediately. Hence, we assume that $T_0>0$ and set $L:=T_0+T$.
\par
    By using \eqref{yu-11-16-1}  with $a=T_0$ and $b=L$, we  deduce that $[A,B,C,D,\mathfrak P_{Q,L}^c]_{[T_0,L]}$
        is exactly observable with the observability constant $M$.
    We consider the shifted coordinate process $\{\widehat{W}_t\}_{t\in[0,T]}$, which is defined by \eqref{yu-11-17-2},
    and let $\Gamma_{T_0}$ be the Borel null set provided by Lemma \ref{yu-lemma-10-15-1}, applied with $(T,t_0)$ replaced by $(L,T_0)$. For every $\gamma\in\mathcal{C}_L\setminus\Gamma_{T_0}$,  the process $\widehat{W}$ is a $Q$-Wiener process on the conditional filtered probability space $\widehat{\mathfrak{P}}_{\mathbb P_{T_0}^{\gamma}}^c$.
    By the implication $(i)\Rightarrow(ii)$ in Theorem \ref{yu-theorem-9-24-1}, with the same replacement of parameters, there exists a Borel set $\Xi_{T_0}\subset\mathcal{C}_L$, with $\mu_{Q,L}(\Xi_{T_0})=0$, such that
    $[A,B,C,D,\widehat{\mathfrak{P}}_{\mathbb{P}_{T_0}^{\gamma}}^c]_{[0,T]}$   is exactly observable with observability constant $M$ for every
    $\gamma\in\mathcal{C}_L\setminus(\Xi_{T_0}\cup\Gamma_{T_0})$.
        This set has full $\mu_{Q,L}$-measure and is therefore nonempty. Fix one such $\gamma$.
    The law of $\widehat{W}$ under $\mathbb{P}_{T_0}^{\gamma}$ is $\mu_{Q,T}$. Hence, the canonical filtered probability space associated with this conditional realization is $\mathfrak{P}_{Q,T}^c$. Applying Theorem \ref{yu-theorem-9-21-13-b} to this conditional space, we obtain that
    $[A,B,C,D,\mathfrak P_{Q,T}^c]_{[0,T]}$ is exactly observable with  observability constant $M$. Finally, \eqref{yu-11-16-1}, applied with $L=T$, $a=0$, and $b=T$, transfers this property to $[A,B,C,D,\mathfrak P_{\mathbb P}^{W}]_{[0,T]}$.
    Thus, the original filtered probability space $\mathfrak P_{\mathbb P}^{W}$ satisfies the requirement in $(i)$.
\par
    In summary, the four statements are equivalent. This completes the proof.
\end{proof}

\section{Applications}
\label{sec-applications-invariance}

    In this section, we present three applications of Theorem \ref{yu-theorem-9-8-1}: the equivalence between weak null controllability and null controllability on a fixed filtered probability space; the invariance of optimal costs and budget-constrained minimal times; and the invariance of optimal sensor and actuator configurations. Finally, we apply these results to control systems governed by stochastic heat and Schr\"{o}dinger equations.

Throughout this section, all filtered probability spaces are assumed to belong to the class considered in Theorem \ref{yu-theorem-9-8-1}, and the operators $A$, $B$, $C$ and $D$ are assumed to satisfy the standing assumptions of that theorem.

    Let $\mathfrak{P}_{\mathbb{P}}^{W}=(\Omega,\mathcal{F},\mathbb{P},\{\mathcal{F}_t^W\}_{t\geq0})$ be such a filtered probability space. Fix $T_0\geq0$ and $T>0$, and set $T_1=T_0+T$. The observability of $[A,B,C,D,\mathfrak{P}_{\mathbb{P}}^{W}]_{[T_0,T_1]}$ is closely related to the null controllability of its dual control system. We first recall this duality.

    Consider the controlled equation
\begin{equation}\label{yu-9-15-1}
\begin{cases}
    dx(t)=\left(A^*x(t)+C^*u(t)\right)dt+\left(-B^*x(t)+D^*u(t)\right)dW_t,& t\in[T_0,T_1],\\
     x(T_0)=x_0\in L^2_{\mathcal F_{T_0}^W}(\Omega;H),
\end{cases}
\end{equation}
    where $u\in L^2_{\mathfrak{P}_{\mathbb P}^{W}}((T_0,T_1)\times\Omega;U)$. Under our assumptions, for every such $x_0$ and $u$, equation \eqref{yu-9-15-1} admits a unique
    mild solution in $C_{\mathfrak{P}_{\mathbb P}^{W}}([T_0,T_1];L^2(\Omega;H))$. We denote this solution by
    $x(\cdot;x_0,u,T_0,\mathfrak{P}_{\mathbb P}^{W})$
and write
\[
    [A^*,B^*,C^*,D^*,\mathfrak{P}_{\mathbb P}^{W}]^d_
    {[T_0,T_1]}
\]
for system \eqref{yu-9-15-1}. The superscript ``$d$''
indicates that it is the dual control system
associated with
$[A,B,C,D,\mathfrak{P}_{\mathbb P}^{W}]_{[T_0,T_1]}$.

\begin{definition}\label{yu-definition-9-15-1}
    Let $M>0$. The system $[A^*,B^*,C^*,D^*,\mathfrak{P}_{\mathbb{P}}^{W}]^d_{[T_0,T_1]}$ is said to be null controllable with cost $M$ if,
    for every $x_0\in L^2_{\mathcal{F}_{T_0}^W}(\Omega;H)$,
     there exists $u\in L^2_{\mathfrak{P}_{\mathbb{P}}^{W}}
    ((T_0,T_1)\times\Omega;U)$ such that
$$
    x(T_1;x_0,u,T_0,\mathfrak{P}_{\mathbb{P}}^{W})
    =0\;\;\mathbb{P}\mbox{-a.s.}
$$
and
$$
    \|u\|_{L^2_{\mathfrak{P}_{\mathbb{P}}^{W}}((T_0,T_1)\times\Omega;U)}
    \leq
    M\|x_0\|_{L^2_{\mathcal{F}_{T_0}^W}(\Omega;H)}.
$$
        The system $[A^*,B^*,C^*,D^*,\mathfrak{P}_{\mathbb P}^{W}]^d_{[T_0,T_1]}$ is said to be null controllable if it is null controllable with cost $M$ for some $M>0$.
\end{definition}

The following lemma relates null controllability of the dual control system to observability of the original system.

\begin{lemma}\label{yu-lemma-9-15-1}
    Let $M>0$. The system $[A^*,B^*,C^*,D^*,\mathfrak{P}_{\mathbb{P}}^{W}]^d_{[T_0,T_1]}$ is null controllable with cost $M$ if and only if
    $[A,B,C,D,\mathfrak{P}_{\mathbb{P}}^{W}]_{[T_0,T_1]}$ is exactly observable with observability constant $M^2$.
\end{lemma}

The equivalence in Lemma \ref{yu-lemma-9-15-1}
follows from the arguments used in the proofs of
Theorems 7.17 and 7.26 in Chapter 7 of
\cite{Lv-Zhang}. We therefore omit its proof.

\subsection{Weak and fixed-space null controllability}
\label{subsec-weak-null-controllability}

 Motivated by the weak formulation of stochastic optimal control problems (see \cite[Section 4.2, Chapter 2]{Yong-Zhou}), we allow the underlying filtered probability space to be chosen as part of the null controllability problem. This leads to the following notion of weak null controllability.

\begin{definition}\label{def-weak-null-controllability}
    Let $T>0$ and $M>0$. The dual control system associated with $[A,B,C,D]_{[0,T]}$ is said to be weakly null controllable in time $T$ with cost $M$ if there exists a filtered probability space $\mathfrak{P}_{\mathbb{P}}^{W}$ such that
    $[A^*,B^*,C^*,D^*,\mathfrak{P}_{\mathbb P}^{W}]^d_{[0,T]}$ is null controllable with cost $M$. It is said to be weakly null controllable in time $T$ if this property holds for some $M>0$.
\end{definition}
\begin{remark}
     In Definition \ref{def-weak-null-controllability}, a single filtered probability space is selected, and the null controllability requirement must be satisfied for every admissible initial state on that space, with the same cost $M$. In particular, the filtered probability space is fixed independently of the initial state.
\end{remark}

     The following theorem establishes that weak null controllability is equivalent to null controllability on every admissible filtered probability space, with the same cost, over any time interval of the same length.

\begin{theorem}\label{yu-theorem-11-12-1}
   Let $M>0$ and $T>0$. The following statements are equivalent:
\begin{enumerate}
    \item[$(i)$] There exists a filtered probability space $\mathfrak{P}_{\mathbb{P}}^{W}$ such that
    $[A^*,B^*,C^*,D^*,\mathfrak{P}_{\mathbb P}^{W}]^d_{[0,T]}$
    is null controllable with cost $M$.

    \item[$(ii)$] For every filtered probability space
    $\mathfrak{P}_{\mathbb{P}}^{W}$, $[A^*,B^*,C^*,D^*,\mathfrak{P}_{\mathbb{P}}^{W}]^d_{[0,T]}$
    is null controllable with cost $M$.

    \item[$(iii)$]
    There exist a filtered probability
    space $\mathfrak{P}_{\mathbb{P}}^{W}$ and $T_0\geq0$
    such that
    $[A^*,B^*,C^*,D^*,\mathfrak{P}_{\mathbb{P}}^{W}]^d_{[T_0,T_0+T]}$
    is null controllable with cost $M$.

    \item[$(iv)$]
    For every  filtered probability space $\mathfrak{P}_{\mathbb{P}}^{W}$ and every $T_0\geq0$,
    $[A^*,B^*,C^*,D^*,\mathfrak{P}_{\mathbb P}^{W}]^d_{[T_0,T_0+T]}$
    is null controllable with cost $M$.
\end{enumerate}
\end{theorem}

\begin{proof}
By Lemma \ref{yu-lemma-9-15-1}, each assertion is
equivalent to the corresponding exact observability
assertion with cost $M^2$. The equivalence therefore
follows from Theorem \ref{yu-theorem-9-8-1}.
\end{proof}
\begin{remark}
    Assertion $(i)$ in Theorem \ref{yu-theorem-11-12-1} is precisely the property of weak null controllability in time $T$ with cost $M$. Thus, allowing the underlying filtered probability space to be chosen does not enlarge the class of null controllable systems or improve the uniform control cost bounds. Moreover, both null controllability and the corresponding cost bounds depend only on the length of the control interval, not on its initial time.
\end{remark}

\subsection{Optimal costs and budget-constrained minimal times}
\label{subsec-optimal-costs-times}

   Fix a filtered probability space $\mathfrak{P}_{\mathbb{P}}^{W}$. For $T>0$ and $T_0\geq0$, we define the optimal
observability constant by
\begin{equation}\label{yu-11-12-20}
    \mathcal{C}_{obs}^{\mathfrak{P}_{\mathbb{P}}^{W}}(T_0,T):=
    \inf\left\{M>0:
    [A,B,C,D, \mathfrak{P}_{\mathbb{P}}^{W}]_{[T_0,T_0+T]}\;\mbox{is exactly observable with observability constant}\;M\right\}.
\end{equation}
Similarly, we define the optimal null-controllability cost by
\begin{equation}\label{yu-11-12-21}
    \mathcal C_{con}^{\mathfrak{P}_{\mathbb{P}}^{W}}(T_0,T)
    :=
    \inf\left\{M>0:
    [A^*,B^*,C^*,D^*, \mathfrak{P}_{\mathbb{P}}^{W}]^d_{[T_0,T_0+T]}\;
    \mbox{is null controllable with cost}\; M\right\}.
\end{equation}
In both definitions, $\inf\emptyset=+\infty$.

\begin{corollary}\label{yu-corollary-11-12-1}
    Let $\mathfrak P$ and $\widetilde{\mathfrak P}$ be two filtered probability spaces. For every $T>0$ and $T_0,S_0\geq0$,
$$
    \mathcal{C}_{obs}^{\mathfrak{P}}(T_0,T)=
    \mathcal{C}_{obs}^{\widetilde{\mathfrak{P}}}(S_0,T)\;\;\mbox{and}\;\;
    \mathcal{C}_{con}^{\mathfrak{P}}(T_0,T)=
    \mathcal{C}_{con}^{\widetilde{\mathfrak{P}}}(S_0,T).
$$
     Moreover, with the convention $\sqrt{+\infty}=+\infty$,
\begin{equation}\label{yu-11-12-22}
    \mathcal{C}_{con}^{\mathfrak{P}}(T_0,T)=
    \sqrt{\mathcal{C}_{obs}^{\mathfrak{P}}(T_0,T)}.
\end{equation}
\end{corollary}

\begin{proof}
 Theorem \ref{yu-theorem-9-8-1} implies that the set of admissible observability bounds $M>0$ is independent of both the probability space and the initial time. Taking the infimum over this set yields the first identity. By Lemma \ref{yu-lemma-9-15-1}, we have \eqref{yu-11-12-22}, which in turn yields the second identity.
\end{proof}
\begin{remark}
     This corollary shows that both the optimal observability constant and the optimal control cost are independent of the choice of the underlying probability space. In particular, let $\mathfrak P_{\mathrm{can}}$ denote the canonical Wiener space equipped with its augmented natural filtration. Then, for every filtered probability space $\mathfrak P$, every $T_0\geq0$, and every $T>0$, we have
$$
    \mathcal{C}_{obs}^{\mathfrak{P}}(T_0,T)=\mathcal{C}_{\mathrm{obs}}^{\mathfrak{P}_{\mathrm{can}}}(0,T)
    \;\;\mbox{and}\;\;
    \mathcal{C}_{con}^{\mathfrak{P}}(T_0,T)
    =\mathcal{C}_{con}^{\mathfrak{P}_{\mathrm{can}}}(0,T).
$$
     Thus, any upper or lower bounds for these optimal costs established on the canonical Wiener space over $[0,T]$ remain valid on every filtered probability space over $[T_0,T_0+T]$.
\end{remark}
 The same argument applies to minimal times under a prescribed performance bound. In the minimal-time statements below, we consider Wiener realizations defined on $[0,+\infty)$. Given $M>0$, define
\begin{equation}\label{yu-11-12-23}
    \tau_{obs}^{\mathfrak P}(T_0;M):=
    \inf\left\{T>0:
   [A,B,C,D, \mathfrak{P}_{\mathbb{P}}^{W}]_{[T_0,T_0+T]}\;\mbox{is exactly observable with observability constant}\;M\right\}
\end{equation}
    and
\begin{equation*}\label{yu-11-12-24}
    \tau_{con}^{\mathfrak P}(T_0;M)
    :=
    \inf\left\{T>0:[A^*,B^*,C^*,D^*, \mathfrak{P}_{\mathbb{P}}^{W}]^d_{[T_0,T_0+T]}\;
    \mbox{is null controllable with cost}\; M\right\}.
\end{equation*}
   Here, we also let $\inf\emptyset=+\infty$.

\begin{corollary}\label{yu-corollary-11-12-21}
For any filtered probability spaces $\mathfrak P$
and $\widetilde{\mathfrak{P}}$, any $T_0,S_0\geq0$,
and any $M,\widetilde{M}>0$,
$$
    \tau_{obs}^{\mathfrak{P}}(T_0;M)
    =
    \tau_{obs}^{\widetilde{\mathfrak{P}}}(S_0;M)\;\;\mbox{and}\;\;
    \tau_{con}^{\mathfrak{P}}(T_0;\widetilde{M})
    =
    \tau_{con}^{\widetilde{\mathfrak{P}}}(S_0;\widetilde{M}).
$$
Moreover,
$$
    \tau_{con}^{\mathfrak{P}}(T_0;M)
    =
    \tau_{obs}^{\mathfrak{P}}(T_0;M^2).
$$
\end{corollary}

\begin{proof}
 For each fixed duration $T>0$, Theorem \ref{yu-theorem-9-8-1} ensures that the corresponding observability assertion is independent of both the probability space and the initial time. Consequently, the sets of admissible durations in \eqref{yu-11-12-23} coincide. The remaining assertions follow from Lemma \ref{yu-lemma-9-15-1}.
\end{proof}

\begin{remark}
\begin{enumerate}
  \item [$(i)$]The preceding results establish the invariance of the infimal times but do not address whether these infima are attained.
  \item [$(ii)$] If no cost bound is prescribed, define
$$
     \tau_{obs}^{\mathfrak{P}}(T_0):=
    \inf\left\{T>0:\mathcal C_{obs}^{\mathfrak{P}}(T_0,T)<+\infty
    \right\}
$$
and
$$
    \tau_{con}^{\mathfrak{P}}(T_0)
    :=\inf\left\{T>0:\mathcal{C}_{con}^{\mathfrak{P}}(T_0,T)<+\infty
    \right\},
$$
    where $\inf\emptyset=+\infty$. The invariance of the optimal costs implies that both minimal times are independent of the underlying
        probability space and the initial time. Moreover, by \eqref{yu-11-12-22}, $\tau_{obs}^{\mathfrak{P}}(T_0)=\tau_{con}^{\mathfrak{P}}(T_0)$.
\end{enumerate}
\end{remark}
\subsection{Optimal sensor and actuator configurations}
\label{subsec-optimal-configurations}

   Let $\Theta$ be a nonempty set of admissible
    deterministic configurations. Let $\mathfrak{P}_{\mathbb{P}}^W$ be a filtered probability space, $T_0\geq 0$ and $T>0$. For each $\theta\in\Theta$,
    let $(C_\theta,D_\theta)\in \mathcal{L}(H;U)\times \mathcal{L}(\mathcal{L}_2(K_Q;H);U)$ describe an observation configuration, and consider
$$
    [A,B,C_\theta,D_\theta,\mathfrak{P}_{\mathbb{P}}^W]_{[T_0,T_0+T]}.
$$
    The corresponding dual control system has control operators $C_\theta^*$ and $D_\theta^*$.
    For every $\theta\in \Theta$, we define the optimal observability constant and optimal null-controllability cost by
\begin{eqnarray*}\label{yu-11-13-1}
    &\;&\mathcal{C}_{obs}^{\mathfrak{P}_{\mathbb{P}}^{W}}
    (T_0,T;\theta)\nonumber\\&:=&
    \inf\left\{M>0:
    [A,B,C_\theta,D_\theta, \mathfrak{P}_{\mathbb{P}}^{W}]_{[T_0,T_0+T]}\;\mbox{is exactly observable with observability constant}\;M\right\}
\end{eqnarray*}
\begin{equation*}\label{yu-11-13-2-bbbb}
    \mathcal{C}_{con}^{\mathfrak{P}_{\mathbb{P}}^{W}}(T_0,T;\theta):=
    \inf\left\{M>0:
    [A^*,B^*,C_\theta^*,D_\theta^*, \mathfrak{P}_{\mathbb{P}}^{W}]^d_{[T_0,T_0+T]}\;
    \mbox{is null controllable with cost}\; M\right\},
\end{equation*}
    respectively. Define
\begin{equation*}\label{yu-11-13-3}
    V_{obs}^{\mathfrak{P}_{\mathbb{P}}^{W}}(T_0,T):=
    \inf_{\theta\in\Theta}
    \mathcal{C}_{obs}^{\mathfrak{P}_{\mathbb{P}}^{W}}(T_0,T;\theta)\;\;\mbox{and}\;\;V_{con}^{\mathfrak{P}_{\mathbb{P}}^{W}}(T_0,T)
    :=
    \inf_{\theta\in\Theta}
    \mathcal{C}_{con}^{\mathfrak{P}_{\mathbb{P}}^{W}}
    (T_0,T;\theta).
\end{equation*}

\begin{corollary}\label{yu-corollary-11-13-1}
    For every fixed $\theta\in\Theta$, $T>0$, $T_0,S_0\geq0$, and any filtered probability spaces $\mathfrak{P}$ and $\widetilde{\mathfrak{P}}$,
\begin{equation*}\label{yu-11-13-5}
    \mathcal{C}_{obs}^{\mathfrak P}
    (T_0,T;\theta)
    =
    \mathcal{C}_{obs}^{\widetilde{\mathfrak P}}
    (S_0,T;\theta)\;\;\mbox{and}\;\;
    \mathcal{C}_{con}^{\mathfrak P}
    (T_0,T;\theta)
    =
    \mathcal{C}_{con}^{\widetilde{\mathfrak P}}
    (S_0,T;\theta).
\end{equation*}
    Consequently, $V_{obs}^{\mathfrak{P}}(T_0,T)$ and $V_{con}^{\mathfrak{P}}(T_0,T)$ are independent of the filtered probability space $\mathfrak{P}$ and initial time $T_0$.
\par
    If the optimal values are finite, then the sets of optimal configurations, which may be empty, and the minimizing sequences are also independent of these choices. Moreover, with the convention $\sqrt{+\infty}=+\infty$,
\begin{equation*}\label{yu-11-13-4}
    V_{con}^{\mathfrak{P}}(T_0,T)=
    \sqrt{V_{obs}^{\mathfrak{P}}(T_0,T)}.
\end{equation*}
     Whenever these values are finite, the observation problem and its dual control problem share the same sets of optimal configurations and the same minimizing sequences.
\end{corollary}

\begin{proof}
         Apply Corollary \ref{yu-corollary-11-12-1} to each fixed tuple $(A,B,C_\theta,D_\theta)$. The corresponding objective functions therefore coincide pointwise on the common admissible set $\Theta$, which establishes the invariance of their infima, minimizers, and minimizing sequences.
\par
     Finally, Lemma \ref{yu-lemma-9-15-1} gives
\begin{equation*}\label{yu-11-13-6}
    \mathcal{C}_{con}^{\mathfrak{P}}
    (T_0,T;\theta)=
    \sqrt{\mathcal{C}_{obs}^{\mathfrak{P}}
    (T_0,T;\theta)}.
\end{equation*}
      The remaining conclusions follow from the continuity and strict monotonicity of the square-root function on $[0,+\infty)$, together with the convention adopted at $+\infty$.
\end{proof}
\par

    We now illustrate the preceding corollary through two spatial design problems. Let $G\subset\mathbb R^n$ be a bounded domain, and set
$H=U=L^2(G;\mathbb R^q)$, where $n,q\in\mathbb{N}^+$. For a deterministic measurable set $\omega\subset G$, define
\begin{equation*}\label{yu-11-13-7}
    C_\omega z=\chi_\omega z
    \;\;\mbox{and}\;\; D_\omega=0.
\end{equation*}
           Thus, the state is observed only on $\omega$. Since $C_\omega^*=C_\omega$ and $D_\omega^*=0$, the control in the dual system acts only through the drift term and is given by $\chi_\omega u$.
\par

     Let $\mathcal O_{ad}$ be a nonempty family of such regions. Assume that $(A,B,C_\omega,D_\omega)$ satisfies the hypotheses of Theorem \ref{yu-theorem-9-8-1} for every $\omega\in\mathcal O_{ad}$. Throughout the following examples, $|\omega|$ denotes the Lebesgue measure of $\omega$.

\begin{example}[Optimal regions under a volume constraint]\label{eyu-exp-11-13-1}
Fix a filtered probability space $\mathfrak{P}_{\mathbb{P}}^W$, $T_0\geq 0$, $T>0$ and $\alpha\in(0,1)$. Let $\mathcal{O}_\alpha
    :=\{\omega\in\mathcal{O}_{ad}:
      |\omega|=\alpha|G|\}$
and assume that $\mathcal{O}_\alpha\neq\emptyset$. Consider
\begin{equation*}\label{yu-11-13-8}
    \mathcal{C}_{obs,\alpha}^{\mathfrak{P}_{\mathbb{P}}^W}
    (T_0,T):=\inf_{\omega\in\mathcal O_\alpha}
    \mathcal{C}_{obs}^{\mathfrak{P}_{\mathbb{P}}^W}
    (T_0,T;\omega).
\end{equation*}
    This problem seeks an observation region of prescribed volume that minimizes the optimal observability constant.
\par
    By Corollary \ref{yu-corollary-11-12-1}, the objective function is independent of $\mathfrak{P}_{\mathbb{P}}^W$ and $T_0$ for each fixed $\omega$.
    Hence the optimal value is independent of these choices. If a finite minimum is attained, the set of minimizing regions is also independent
    of $\mathfrak{P}_{\mathbb{P}}^W$ and $T_0$. Moreover, since for every filtered probability space $\mathfrak{P}_{\mathbb{P}}^W$,
\begin{equation*}\label{yu-11-13-9}
    \mathcal{C}_{con}^{\mathfrak{P}_{\mathbb{P}}^W}
    (T_0,T;\omega)=
    \sqrt{\mathcal{C}_{obs}^{\mathfrak{P}_{\mathbb{P}}^W}
    (T_0,T;\omega)},
\end{equation*}
    minimizing the optimal null-controllability  cost of the dual system over $\mathcal{O}_\alpha$ gives the same minimizing regions.
\end{example}

\begin{example}[Minimal regions under a performance constraint]\label{eyu-exp-11-13-2}
Fix a filtered probability space $\mathfrak{P}_{\mathbb{P}}^W$, $T_0\geq 0$, $T>0$ and $M>0$. In contrast to
Example \ref{eyu-exp-11-13-1}, the measure
of the region is now allowed to vary. Define
\begin{equation*}\label{yu-11-13-10}
    \mathcal F_M^{\mathfrak{P}_{\mathbb{P}}^W}(T_0,T)
    :=
    \left\{\omega\in\mathcal O_{ad}:
    [A,B,C_\omega,D_\omega,\mathfrak{P}_{\mathbb{P}}^W]_{[T_0,T_0+T]}
       \;\mbox{is exactly observable with observability constant}\;M
    \right\}.
\end{equation*}
    Consider the minimum-volume problem
\begin{equation*}\label{yu-11-13-11}
   D_M^{\mathfrak{P}_{\mathbb{P}}^W}(T_0,T):=
    \inf_{\omega\in\mathcal F_M^{\mathfrak{P}_{\mathbb{P}}^W}(T_0,T)}
    |\omega|,
\end{equation*}
    with $\inf\emptyset=+\infty$.  This problem aims to identify an observation region of minimal volume that satisfies the prescribed observability bound over an interval of length $T$. Theorem \ref{yu-theorem-9-8-1} implies that the feasible set is independent of both the filtered probability space and the initial time. Consequently, the infimal volume and the set of minimizing regions, which may be empty, are also independent of these choices. By Lemma \ref{yu-lemma-9-15-1}, the same problem can equivalently be formulated as finding a control region of minimal volume such that the dual control system is null controllable with cost $\sqrt{M}$.
\end{example}
\begin{remark}
     Examples \ref{eyu-exp-11-13-1} and \ref{eyu-exp-11-13-2} establish the invariance of the design problems. However, the existence and geometric properties of minimizing regions require further analysis.
\end{remark}

\subsection{Applications to stochastic heat and Schr\"odinger equations}
\label{subsec-applications-spdes}

 In this subsection, we illustrate the preceding results through stochastic heat and Schr\"odinger control systems. Throughout, the coefficients are assumed to be deterministic and time-independent, while the initial states and controls are assumed to satisfy the measurability and integrability requirements specified above.
%

    \subsubsection{A stochastic heat equation on the torus with spatially dependent noise}
\label{sec-heat-spatial-noise}


  Let $\mathbb{T}=\mathbb R/(2\pi\mathbb Z)$,
and let $e\subset\mathbb T$ be a measurable
set of positive Lebesgue measure. Let $W$ be a
one-dimensional standard Brownian motion on
$\mathfrak{P}_{\mathbb P}^{W}$, equipped with its
augmented natural filtration. Consider
\begin{equation}\label{yu-11-13-30}
\begin{cases}
dy(t,x)=(y_{xx}(t,x)+\chi_e(x) u(t,x))dt
   +(\cos x)y(t,x)dW_t,
& (t,x)\in(0,T)\times\mathbb{T},\\
y(0,x)=y_0(x),&x\in\mathbb{T}.
\end{cases}
\end{equation}
    Here $y_0\in L^2(\mathbb{T};\mathbb{R})$, $u\in L^2_{\mathfrak{P}_{\mathbb P}^{W}}((0,T)\times\Omega;L^2(\mathbb{T};\mathbb{R}))$,
$\chi_e$ is the characteristic function of $e$.
 Periodicity in the spatial variable is encoded by the domain $\mathbb{T}$.
\par
The following result follows from  \cite[Theorem 1.1]{Lv-Wang-2026} with $b(x)=\cos x$. Since the control set $e$ is fixed throughout this example, we write $C(T)$ for $C(T,e)$.

\begin{lemma}\label{yu-lemma-11-13-20}
    For every $T>0$, there exists a constant $C(T)>0$
    such that, for every $y_0\in L^2(\mathbb{T};\mathbb{R})$,
    one can find a progressively measurable control $u\in L^\infty(0,T;L^2(\Omega;L^2(\mathbb{T};\mathbb{R})))$
     for which the solution of \eqref{yu-11-13-30} satisfies $y(T)=0$,
    $\mathbb{P}$-a.s. in $L^2(\mathbb{T};\mathbb{R})$ and
\begin{equation}\label{yu-11-13-32}
    \mbox{ess\,sup}_{t\in(0,T)}
    \left(\mathbb E\|u(t)\|_{L^2(\mathbb{T};\mathbb{R})}^2\right)^{1/2}
    \leq C(T)\|y_0\|_{L^2(\mathbb{T};\mathbb{R})}.
\end{equation}
Consequently,
\begin{equation}\label{yu-11-13-33}
    \left(
    E_{\mathbb{P}}\int_0^T\|u(t)\|_{L^2(\mathbb{T};\mathbb{R})}^2\,dt
    \right)^{1/2}
    \leq \sqrt{T}C(T)\|y_0\|_{L^2(\mathbb{T};\mathbb{R})}.
\end{equation}
\end{lemma}
     The estimate \eqref{yu-11-13-33} follows immediately from \eqref{yu-11-13-32}. Since $\mathcal F_0^W$ is $\mathbb P$-trivial, every square-integrable $\mathcal F_0^W$-measurable initial state is $\mathbb P$-almost surely equal to a deterministic element of $L^2(\mathbb T;\mathbb R)$. Thus, Lemma \ref{yu-lemma-11-13-20} implies that system \eqref{yu-11-13-30} is null controllable with cost $\sqrt{T}C(T)$ in the sense of Definition \ref{yu-definition-9-15-1}.
\par
    To place the system \eqref{yu-11-13-30} in the framework of Theorem \ref{yu-theorem-9-8-1}, set $H=U=L^2(\mathbb{T};\mathbb R)$. Let $K=\ell^2$, let $Q$ be the orthogonal projection onto $\mbox{span}\{e_1\}$, and define the $K$-valued $Q$-Wiener process $\widetilde{W}_t:=W_t e_1$. Then $K_Q=\mbox{span}\{e_1\}$, and the map $Z\mapsto Ze_1$ identifies $\mathcal{L}_2(K_Q;H)$ isometrically with $H$. Under this identification, the operators are
$$
A=\partial_{xx},\;\;D(A)=H^2(\mathbb{T};\mathbb{R}),\;\;
B=-M_{\cos},\;\; C=M_{\chi_e},\;\; D=0,
$$
where $M_{\cos}$ and $M_{\chi_e}$ denote multiplication by $\cos x$ and $\chi_e$, respectively. The periodic Laplacian generates a contraction semigroup on $H$, and the remaining operators are bounded. The corresponding backward observation system is
\begin{equation*}\label{yu-11-13-34}
\begin{cases}
dz=-(z_{xx}+\cos x Z)dt+ZdW_t,
& \text{in }(0,T)\times\mathbb{T},\\
z(T)=z_T,
& \mbox{in}\;\;\mathbb{T},
\end{cases}
\end{equation*}
with observation $\chi_{e}z$. In particular,
there is no direct observation of $Z$.
\par
   By Lemma \ref{yu-lemma-11-13-20} and
Theorem \ref{yu-theorem-11-12-1}, we have the following theorem:

\begin{theorem}\label{yu-theorem-11-13-1}
    Let $T>0$, and let $C(T)$ be the constant in Lemma \ref{yu-lemma-11-13-20}. Then, for every  filtered probability space
    $\mathfrak P_{\mathbb P}^{W}$, every $T_0\geq0$, and every $y_0\in L^2_{\mathcal{F}_{T_0}^W}(\Omega;L^2(\mathbb{T};\mathbb{R}))$,
    there exists a control $u\in L^2_{\mathfrak{P}_{\mathbb{P}}^{W}}((T_0,T_0+T)\times\Omega;L^2(\mathbb{T};\mathbb{R}))$
    such that the solution of
\begin{equation*}\label{yu-11-13-35}
\begin{cases}
    dy(t,x)=(y_{xx}(t,x)+\chi_e(x) u(t,x))dt
   +(\cos x)y(t,x)dW_t,
    & (t,x)\in(T_0,T_0+T)\times\mathbb{T},\\
    y(T_0,x)=y_0(x),&x\in\mathbb{T}
\end{cases}
\end{equation*}
   satisfies $y(T_0+T)=0$, $\mathbb{P}$-a.s., and
$$
    \left(E_{\mathbb{P}}\int_{T_0}^{T_0+T}
    \|u(t)\|_{L^2(\mathbb{T};\mathbb{R})}^2dt\right)^{1/2}
    \leq\sqrt{T}C(T)\|y_0\|_{L^2(\Omega;L^2(\mathbb{T};\mathbb{R}))}.
$$
\end{theorem}

%
%
%

\begin{remark}
    The usual stochastic exponential transformation does not reduce system \eqref{yu-11-13-30} to a deterministic heat equation.  To see this, set
$$
    E(t,x)=\exp\left((\cos x)W_t-\frac{1}{2}(\cos^2x)t\right),
    \;\;
    \phi(t,x)=\ln E(t,x),
$$
and set $y(\cdot,\cdot):=E(\cdot,\cdot)w(\cdot,\cdot)$. Since $dE(t,x)=(\cos x)E(t,x)dW_t$,
the product rule gives the transformed equation
\begin{equation}\label{yu-11-23-36}
    \partial_tw=w_{xx}+2\phi_xw_x+(\phi_{xx}+\phi_x^2)w
    +E^{-1}\chi_e u,
\end{equation}
     where $\phi_x(t,x)=-(\sin x)W_t+t(\sin x)(\cos x)$ and $\phi_{xx}(t,x)=
    -(\cos x)W_t+t(\cos^2x-\sin^2x)$. (Here, the calculation should be understood in the
distributional sense for mild solutions.)
Thus, although the explicit stochastic integral
has disappeared, the coefficients of
\eqref{yu-11-23-36} remain random.
The usual stochastic exponential transformation
therefore produces a random-coefficient parabolic
equation, rather than a deterministic heat equation.

\end{remark}

\subsubsection{A stochastic Schr\"odinger equation with full-domain drift control}
\label{sec-schrodinger-full-control}

    We consider a stochastic Schr\"odinger  equation with spatially dependent multiplicative noise and a single control acting throughout the domain through the drift term. We provide an explicit construction of a null control, together with a uniform estimate of its energy. The construction does not cancel the diffusion term. The result in this subsection is established by a direct argument.
\par
    Let $G\subset\mathbb R^n$ ($n\in\mathbb{N}^+$) be a bounded connected
    domain with a $C^2$ boundary. Set $H=L^2(G;\mathbb{C})$, regarded as a real Hilbert space with inner product
    $$\langle f,g\rangle_H:=\mbox{Re}\int_G f(x)\overline{g(x)}dx,$$
and let $U=H$. All operators below are understood as real-linear operators.
    Let $\Delta_D$ denote the Dirichlet Laplacian with domain $D(\Delta_D)=H^2(G;\mathbb C)\cap H_0^1(G;\mathbb C)$.
    The operator $i\Delta_D$ generates the strongly continuous group $S(\cdot)=e^{i\cdot\Delta_D}$, which acts as a group of orthogonal operators on the real Hilbert space $H$.
    Let $b\in W^{2,\infty}(G;\mathbb{R})$ be nonconstant, and denote multiplication by $b$ by $M_b$. Thus,
$$
    M_b\in\mathcal{L}(H)\;\;\mbox{and}\;\;
    \|M_b\|_{\mathcal{L}(H)}=\|b\|_{L^\infty(G;\mathbb{R})}.$$
    Let $\mathfrak{P}_{\mathbb{P}}^{W}:=(\Omega,\mathcal{F},\mathbb{P},\{\mathcal{F}_t^W\}_{t\geq0})$
   be a filtered probability space carrying a one-dimensional standard Brownian motion $W$.
Fix $T_0\geq0$ and $T>0$, and write $T_1=T_0+T$.
Consider
\begin{equation}\label{yu-11-13-40}
\begin{cases}
    dy(t,x)=(i\Delta y(t,x)+u(t,x))\,dt+b(x)y(t,x)dW_t, &(t,x)\in(T_0,T_1)\times G,\\
   y(t,x)=0, & (t,x)\in (T_0,T_1)\times\partial G,\\
   y(T_0)=y_0, & x\in G,
\end{cases}
\end{equation}
    where $y_0\in L^2_{\mathcal{F}_{T_0}^W}(\Omega;H)$ and $u\in
    L^2_{\mathfrak{P}_{\mathbb{P}}^{W}}((T_0,T_1)\times\Omega;H)$.
For every such $y_0$ and $u$, the system \eqref{yu-11-13-40} admits
a unique mild solution $y(\cdot;u,y_0)$, characterized by
\begin{equation*}\label{yu-11-13-41}
    y(t)
    =S(t-T_0)y_0
    +\int_{T_0}^t S(t-s)u(s)ds+\int_{T_0}^t S(t-s)M_b y(s)dW_s,\;\;t\in[T_0,T_1].
\end{equation*}
    The null controllability of the system \eqref{yu-11-13-40} is presented as follows:
\begin{proposition}\label{yu-prop-11-13-1}
    System \eqref{yu-11-13-40} is null controllable on every interval $[T_0,T_0+T]$.
    More precisely, let $\beta:=\|b\|_{L^\infty(G;\mathbb{R})}$.
     For every initial state $y_0\in  L^2_{\mathcal{F}_{T_0}^W}(\Omega;H)$, there exists a control $u\in L^2_{\mathfrak{P}_{\mathbb{P}}^{W}}((T_0,T_1)\times\Omega;H)$ such that $y(T_1)=0$,
    $\mathbb{P}$-a.s. in $H$ and
\begin{equation}\label{yu-11-13-42}
    E_{\mathbb{P}}\int_{T_0}^{T_1}\|u(t)\|_H^2dt\leq K_b(T)E_{\mathbb{P}}\|y_0\|_H^2,
\end{equation}
where
$$
    K_b(T):=\frac{1}{T^2}\int_0^T e^{\beta^2s}ds=
    \begin{cases}
    \frac{e^{\beta^2T}-1}{\beta^2T^2},
    &\beta>0,\\
   \frac{1}{T},
    &\beta=0.
    \end{cases}
$$
In particular, the system \eqref{yu-11-13-40} is null controllable
with cost $\sqrt{K_b(T)}$.
\end{proposition}

\begin{proof}
     Fix $y_0\in  L^2_{\mathcal{F}_{T_0}^W}(\Omega;H)$ arbitrarily. We first solve the uncontrolled equation
\begin{equation}\label{yu-11-13-44}
    d\xi=i\Delta_D\xi dt+M_b\xi dW_t,
    \;\;\xi(T_0)=y_0,
\end{equation}
 and derive an energy estimate for its solution. Since $M_b$ is bounded and $i\Delta_D$ generates
an orthogonal group, the equation
\eqref{yu-11-13-44} admits a unique
adapted mild solution $\xi$ with continuous
$H$-valued paths. We choose this continuous version,
which is progressively measurable. We next prove that
\begin{equation}\label{yu-11-13-4-b-b}
    E_{\mathbb{P}} \|\xi(t)\|_H^2\leq e^{\beta^2(t-T_0)}
    E_{\mathbb{P}} \|y_0\|_H^2\;\;\mbox{for all}\;\;t\in[T_0,T_1].
\end{equation}
    For this purpose, we introduce the interaction representation
\begin{equation}\label{yu-11-13-45}
    \eta(t)=S(-(t-T_0))\xi(t),\;\;t\in[T_0,T_1].
\end{equation}
(Here, we note that $S(\cdot)$ is a $C_0$-group.) Multiplying the mild equation for $\xi(\cdot)$ by
$S(-(t-T_0))$ gives
\begin{equation}\label{yu-11-13-46}
    \eta(t)=y_0+\int_{T_0}^t B(s)\eta(s)dW_s,\;\;t\in[T_0,T_1],
\end{equation}
    where $B(\cdot):= S(-(\cdot-T_0))M_bS(\cdot-T_0)$.
   By the orthogonality of $S(\cdot)$, we get
\begin{equation*}\label{yu-11-13-47}
    \|B(t)\|_{\mathcal L(H)}\leq\beta\;\;\mbox{and}\;\;\|\eta(t)\|_H=\|\xi(t)\|_H\;\;\mbox{for all}\;\;t\in[T_0,T_1].
\end{equation*}
  These, together with the It\^o isometry formula and the orthogonality of
the stochastic integral to
$\mathcal{F}_{T_0}^W$-measurable square-integrable
random variables, imply that
\begin{equation}\label{yu-11-13-48}
    E_{\mathbb{P}} \|\eta(t)\|_H^2=
    E_{\mathbb{P}}\|y_0\|_H^2+E_{\mathbb{P}}\int_{T_0}^t\|B(s)\eta(s)\|_H^2ds
    \leq E_{\mathbb{P}}\|y_0\|_H^2+\beta^2\int_{T_0}^t
   E_{\mathbb{P}}\|\eta(s)\|_H^2ds.
\end{equation}
   Thus, by \eqref{yu-11-13-48} and the Gronwall inequality, we can conclude that \eqref{yu-11-13-4-b-b} holds.
\par
    Define
\begin{equation}\label{yu-11-13-49}
    \rho(\cdot)=T^{-1}(T_1-\cdot)\;\;\mbox{and}\;\;
    u^*(\cdot)=-T^{-1}\xi(\cdot)\;\;\mbox{in}\;\;[T_0,T_1].
\end{equation}
   It is obvious that the process $u^*$ is adapted and progressively
measurable. By \eqref{yu-11-13-4-b-b}, we have
\begin{equation*}\label{yu-11-13-50}
    E_{\mathbb{P}}\int_{T_0}^{T_1}\|u^*(t)\|_H^2dt=
    \frac{1}{T^2}\int_{T_0}^{T_1}E_{\mathbb{P}}\|\xi(t)\|_H^2dt\leq
    \frac{1}{T^2}
    \int_0^T e^{\beta^2s}ds
    \mathbb E_{\mathbb{P}}\|y_0\|_H^2.
\end{equation*}
Thus $u^*$ is in $L^2_{\mathfrak{P}_{\mathbb{P}}^{W}}((T_0,T_1)\times\Omega;H)$ and satisfies
\eqref{yu-11-13-42}.

\par
    We now show that
\begin{equation}\label{yu-11-13-51}
    y(T_1;u^*,y_0)=0\;\;\mathbb{P}\mbox{-a.s. in}\;\;H.
\end{equation}
    For this purpose, we first let $\zeta(\cdot):=\rho(\cdot)\eta(\cdot)$.
    Since $\rho$ is deterministic and continuously
    differentiable, by the product rule and \eqref{yu-11-13-46}, we get
$$
    d\zeta(t)=-T^{-1}\eta(t)dt+B(t)\zeta(t)\,dW_t.
$$
    Moreover, by \eqref{yu-11-13-45} and \eqref{yu-11-13-49}, we have
$$
    -T^{-1}\eta(t)=S(-(t-T_0))u^*(t).
$$
Consequently,
\begin{equation*}\label{yu-11-13-52}
    \zeta(t)=y_0+\int_{T_0}^tS(-(s-T_0))u^*(s)ds+\int_{T_0}^tB(s)\zeta(s)dW_s.
\end{equation*}
Multiplying this identity by $S(t-T_0)$, we have
\begin{equation}\label{yu-11-13-53}
    y(\cdot;u^*,y_0)=S(\cdot-T_0)\zeta(\cdot)\;\;\mbox{in}\;\;L^2_{\mathfrak{P}_{\mathbb{P}}^W}(\Omega;C([T_0,T_1];H)).
\end{equation}
   By the definition of $\rho(\cdot)$, we know that $\rho(T_1)=0$. Thus,  $S(T_1-T_0)\zeta(T_1)=0$, $\mathbb{P}$-a.s.
   This, together with \eqref{yu-11-13-53}, implies that \eqref{yu-11-13-51} holds.
   This completes the proof.
\end{proof}
\begin{remark}
     The usual stochastic exponential transformation does not reduce this system to a Schr\"odinger equation with deterministic coefficients.
     Indeed, set
     $$E(t,x)=\exp\left(b(x)(W_t-W_{T_0})-\frac12b(x)^2(t-T_0)\right),
    \;\;
    \phi=\ln E.$$
     It is clear that $dE=bE\,dW_t$. Thus, by applying the It\^{o} product formula
to $w:=E^{-1}y$, we get
\begin{equation}\label{yu-11-14-1}
    \partial_t w=i\Delta w+2i\nabla\phi\cdot\nabla w+i\bigl(\Delta\phi+|\nabla\phi|^2\bigr)w+E^{-1}u.
\end{equation}
    Here, $\nabla\phi=\bigl(W_t-W_{T_0}-(t-T_0)b(x)\bigr)\nabla b(x)$.
    (For mild solutions, the identity \eqref{yu-11-14-1} is understood in the distributional sense on $(T_0,T_1)\times G$.)
    Because $G$ is connected and $b$ is nonconstant,
    $\nabla b$ does not vanish identically. Thus, for $t>T_0$, the coefficient $2i\nabla\phi$ retains a nontrivial dependence on the Brownian
    increment. The transformation therefore removes the explicit stochastic integral but leaves random coefficients in the equation.
\end{remark}
    We next verify that system \eqref{yu-11-13-40} fits into the framework of Theorem \ref{yu-theorem-9-8-1}. As in Section 6.4.1, we realize the scalar Brownian motion as the $Q$-Wiener process $W_t e_1$ and identify $\mathcal{L}_2(K_Q;H)$ with $H$ via $Z\mapsto Ze_1$. Under this identification, the operators are
$$
    A=-i\Delta_D,\;\; D(A)=H_0^1(G;\mathbb{C})\cap H^2(G;\mathbb{C}),\;\; B=-M_b,\;\; C=I,\;\; D=0.
$$
The operator \(A\) generates a strongly continuous group of orthogonal operators on the real Hilbert space \(H\), and \(B\), \(C\), and \(D\) are bounded. Thus, the tuple
    $(A,B,C,D)$ satisfies all assumptions of Theorem \ref{yu-theorem-9-8-1}. The associated backward observation system   is
\begin{equation}\label{yu-11-14-2}
\begin{cases}
dz=(i\Delta_D z-M_bZ)dt+ZdW_t,
& t\in[T_0,T_1],\\
z(T_1)=z_T\in L^2_{\mathcal F_{T_1}^W}(\Omega;H).
\end{cases}
\end{equation}
The observation is $z$ itself.
\begin{theorem}\label{thm-schrodinger-cost-invariance}
Let $T>0$, and let $K_b(T)$ be defined in
Proposition \ref{yu-prop-11-13-1}. The following statements hold:
\begin{enumerate}
  \item [$(i)$] For every filtered probability space
    $\mathfrak{P}_{\mathbb{P}}^W$, every $T_0\geq0$, and every terminal datum $z_T\in L^2_{\mathcal{F}_{T_0+T}^W}(\Omega;H)$, the solution $(z,Z)$ of
    \eqref{yu-11-14-2} with
$T_1=T_0+T$ satisfies
\begin{equation}\label{yu-11-14-3}
    E_{\mathbb{P}}\|z(T_0)\|_H^2
    \leq
    K_b(T)
    E_{\mathbb{P}}\int_{T_0}^{T_0+T}\|z(t)\|_H^2dt.
\end{equation}
Moreover,
\begin{equation}\label{yu-11-14-4}
    \mathcal{C}_{con}^{\mathfrak{P}_{\mathbb{P}}^W}(T_0,T)
    \leq \sqrt{K_b(T)}\;\;\mbox{and}\;\;
    \mathcal{C}_{obs}^{\mathfrak{P}_{\mathbb{P}}^W}(T_0,T)
    \leq K_b(T).
\end{equation}
  \item [$(ii)$] For any two filtered probability spaces
$\mathfrak{P}$ and $\widetilde{\mathfrak{P}}$ and any
$T_0,S_0\geq0$, one has
\begin{equation}\label{yu-11-14-5}
    \mathcal{C}_{con}^{\mathfrak P}(T_0,T)
    =
    \mathcal{C}_{con}^{\widetilde{\mathfrak P}}
    (S_0,T)\;\;
\mbox{and}\;\;
    \mathcal{C}_{obs}^{\mathfrak P}(T_0,T)
    =
    \mathcal{C}_{obs}^{\widetilde{\mathfrak P}}
    (S_0,T).
\end{equation}
\end{enumerate}
    Here, $\mathcal{C}_{obs}^{\mathfrak{P}_{\mathbb{P}}^W}(\cdot,\cdot)$ and $\mathcal{C}_{con}^{\mathfrak{P}_{\mathbb{P}}^W}(\cdot,\cdot)$ are defined
    by \eqref{yu-11-12-20} and \eqref{yu-11-12-21}, respectively.
\end{theorem}

\begin{proof}
               We first prove $(i)$. Proposition \ref{yu-prop-11-13-1} establishes null controllability with cost $\sqrt{K_b(T)}$ on every filtered probability space and over every time interval of length $T$. By Lemma \ref{yu-lemma-9-15-1}, the associated backward system is exactly observable with observability constant $K_b(T)$. This proves \eqref{yu-11-14-3} and \eqref{yu-11-14-4}.

For $(ii)$, Theorem \ref{yu-theorem-9-8-1} shows that the set of admissible observability constants is independent of the filtered probability space and the initial time. Taking infima yields the second equality in \eqref{yu-11-14-5}. The first equality follows from
$\mathcal{C}_{con}^{\mathfrak{P}}(T_0,T)=\sqrt{\mathcal{C}_{obs}^{\mathfrak{P}}(T_0,T)}$.
This completes the proof.
\end{proof}

\end{document}